\documentclass[11pt,a4paper]{article}
\usepackage[a4paper,margin=23.5mm]{geometry}
\usepackage[T1]{fontenc}
\usepackage[utf8]{inputenc}
\usepackage{lmodern}
\usepackage{amsmath,amssymb,amsthm,mathtools,esint}
\usepackage{needspace,enumitem,microtype,cite,xurl}
\usepackage{tikz}
\usetikzlibrary{arrows.meta,positioning}
\definecolor{PathInk}{HTML}{155378}
\definecolor{GuideInk}{HTML}{44576A}
\definecolor{BallInk}{HTML}{B65C23}
\definecolor{PaperInk}{HTML}{161A20}
\usepackage{caption}
\usepackage[unicode,hidelinks,hyperfootnotes=false]{hyperref}
\usepackage{bookmark}
\setlist[enumerate]{label=\textup{(\roman*)},leftmargin=2.1em,itemsep=2pt,topsep=3pt}
\numberwithin{equation}{section}
\newtheorem{theorem}{Theorem}[section]
\newtheorem{mainthm}[theorem]{Theorem}
\AddToHook{env/mainthm/before}{\Needspace{8\baselineskip}}
\makeatletter
\newcommand{\resultmark}[1]{%
  \bookmark[level=2,dest=\@currentHref]{Theorem \thetheorem\space #1}\ignorespaces}
\makeatother
\newtheorem{lemma}[theorem]{Lemma}
\newtheorem{proposition}[theorem]{Proposition}
\AddToHook{env/theorem/before}{\Needspace{5\baselineskip}}
\AddToHook{env/lemma/before}{\Needspace{5\baselineskip}}
\AddToHook{env/proposition/before}{\Needspace{5\baselineskip}}
\allowdisplaybreaks[1]
\usepackage{fancyhdr}
\makeatletter
\renewcommand\section{\@startsection{section}{1}{\z@}%
 {-3.2ex plus .65ex minus .2ex}{1.65ex plus .2ex}%
 {\normalfont\large\bfseries\color{PaperInk}}}
\renewcommand\subsection{\@startsection{subsection}{2}{\z@}%
 {-2.7ex plus .5ex minus .2ex}{1.1ex plus .2ex}%
 {\normalfont\normalsize\bfseries\color{PaperInk}}}
\renewcommand{\@seccntformat}[1]{\csname the#1\endcsname\enspace}
\makeatother
\fancypagestyle{paper}{%
  \fancyhf{}
  \fancyhead[R]{\footnotesize\color{PaperInk}\textit{Bi-Lipschitz distortion and finite metric criteria}}
  \fancyfoot[C]{\small\thepage}
  \renewcommand{\headrulewidth}{.32pt}
  \renewcommand{\headrule}{\hbox to\headwidth{\color{GuideInk!52}\leaders\hrule height \headrulewidth\hfill}}}
\AddToHook{env/proof/before}{\Needspace{3\baselineskip}}
\AddToHook{env/thebibliography/begin}{\small}
\makeatletter
\renewcommand{\@maketitle}{%
  \newpage\null\vskip .65em%
  \begin{center}
    {\fontsize{18}{23}\selectfont\bfseries\color{PaperInk}\@title\par}
    \vskip 1.3em
    {\large\lineskip .5em%
      \begin{tabular}[t]{c}\@author\end{tabular}\par}
  \end{center}
  \par\vskip .95em}
\makeatother
\newtheorem{corollary}[theorem]{Corollary}
\theoremstyle{definition}
\newtheorem{definition}[theorem]{Definition}
\AddToHook{env/corollary/before}{\Needspace{5\baselineskip}}
\AddToHook{env/definition/before}{\Needspace{4\baselineskip}}
\renewenvironment{abstract}{%
  \par\small\begin{list}{}{\leftmargin=1.3em\rightmargin=1.3em
    \topsep=2pt\parsep=0pt\itemsep=0pt}\item\relax
  \noindent\textbf{Abstract.}\enspace\ignorespaces
}{\par\end{list}\vspace{.55em}}
\newenvironment{frontmatterinfo}{%
  \begin{small}\begin{list}{}{\leftmargin=1.3em\rightmargin=1.3em
    \topsep=0pt\parsep=0pt\itemsep=0pt}\item\relax
}{\par\end{list}\end{small}}

\newcommand{\Lip}{\operatorname{Lip}}
\newcommand{\len}{\operatorname{len}}
\newcommand{\dist}{\operatorname{dist}}
\newcommand{\diam}{\operatorname{diam}}
\newcommand{\supp}{\operatorname{supp}}
\newcommand{\R}{\mathbb R}
\newcommand{\HH}{\mathcal H}
\newcommand{\LL}{\mathcal L}
\newcommand{\eps}{\varepsilon}
\newcommand{\step}[1]{\par\smallskip\Needspace{3\baselineskip}\noindent\textbf{#1}\enspace\ignorespaces}
\newcommand{\Div}{\operatorname{div}}
\newcommand{\dd}{\,d}
\newcommand{\tn}{\mathsf{T}}
\newcommand{\B}{B_\Gamma}
\newcommand{\av}{\bar\nu}
\newtheoremstyle{namedresult}{.65\baselineskip}{.5\baselineskip}
  {\itshape}{}{\bfseries}{.}{.55em}
  {\thmname{#1}\thmnumber{ #2}\thmnote{.\enspace #3}}
\theoremstyle{namedresult}
\newtheorem{namedprop}[theorem]{Proposition}
\newtheorem{namedcor}[theorem]{Corollary}
\AddToHook{env/namedprop/before}{\Needspace{10\baselineskip}}
\AddToHook{env/namedcor/before}{\Needspace{13\baselineskip}}
\newcommand{\proofstage}[1]{\par\addvspace{.65\baselineskip}\Needspace{4\baselineskip}%
 \noindent\textbf{#1}\par\nobreak\smallskip\noindent\ignorespaces}
\hypersetup{bookmarksnumbered=true,pdftitle={Bi-Lipschitz distortion and finite metric criteria for chord-arc hypersurfaces}}
\title{Bi-Lipschitz distortion and finite metric criteria\\for chord-arc hypersurfaces}
\author{Ti Ren Huang$^{1,\ast}$, Bian Yao Kai $^2$\\[0.6em]
\small $^1$School of Science, Zhejiang Sci-Tech University, Hangzhou 310018, China\\
\small $^2$School of Mathematical Sciences, East China Normal University, Shanghai 200241, China\\[0.3em]
\footnotesize E-mail: \href{mailto:htiren@zstu.edu.cn}{htiren@zstu.edu.cn};
\href{mailto:bianyaokai0322@163.com}{bianyaokai0322@163.com}.}
\date{}

\begin{document}

\maketitle
\begingroup
\renewcommand{\thefootnote}{\ensuremath{\ast}}
\footnotetext{Corresponding author: Ti Ren Huang}
\endgroup

\begin{abstract}
We show that a small BMO seminorm of the unit normal does not
guarantee a uniform bi-Lipschitz parametrization of a smooth
hypersurface. This gives negative answers to Question~1.9 of
Semmes (1993) and Question~7 of Heinonen and Semmes (1997).
For every $n\ge2$ and $\delta>0$, we construct smooth hypersurfaces
$\Sigma_m\subset\R^{n+1}$ whose chord-arc constant and BMO
seminorm of the unit normal are independent of $m$ and less
than $\delta$. Each $\Sigma_m$ is bi-Lipschitz equivalent to
$\R^n$, but the optimal two-sided constant grows like $m^{1/4}$
as the number $m$ of corrugation layers tends to infinity.
We further prove that every $N$-point subset of a smooth
chord-arc hypersurface with sufficiently small constant $\gamma$
embeds into $\R^n$ with relative distance error at most
$C_n\gamma^2\log N$. The exponent of $\gamma$ is sharp even
for $N=n+2$.
\end{abstract}

\begin{frontmatterinfo}
\noindent\textbf{Keywords.}\enspace Chord-arc hypersurfaces, bi-Lipschitz distortion, finite metrics, quasisymmetry.
\par\smallskip
\noindent\textbf{MSC (2020):}  \enspace Primary 30L05. Secondary 30L10, 28A75.
\par\end{frontmatterinfo}

\section{Introduction}\label{sec:introduction}

A chord-arc hypersurface with small constant lies close to a plane
at every point and scale. The approximating plane may vary with
the point and the scale. We ask whether the
dimension and the chord-arc constant alone give a uniform bound for
the bi-Lipschitz constant of a global parametrization. We show that
the answer is negative in every dimension $n\ge2$, even for smooth
hypersurfaces that agree with a plane outside a fixed compact set.

Semmes~\cite[Question~1.9]{Semmes93} asked whether a sufficiently
small BMO seminorm of the unit normal guarantees a bi-Lipschitz
parametrization by $\R^n$, with both the smallness threshold and
the bi-Lipschitz bound depending only on $n$.
Heinonen and Semmes~\cite[Question~7]{HS97} asked whether
smooth chord-arc hypersurfaces with small constant admit bi-Lipschitz
parametrizations with bounds depending only on their geometric
parameters. As David, Pankka and Tyson~\cite{DPT26}
note, Semmes conjectured a negative answer to Question~7.

Throughout the paper, we fix $n\ge2$ and let $\Gamma\subset\R^{n+1}$
be a smooth, connected, properly embedded hypersurface without boundary.
We assume that $\Gamma\cup\{\infty\}$ is a smooth closed embedded
hypersurface in $S^{n+1}$. Unless otherwise stated, we equip $\Gamma$
with the chord distance $d(p,q)=|p-q|$. Since the embedding is proper,
$\Gamma$ is closed in $\R^{n+1}$ and hence complete in this metric.

Let $\HH^n$ denote $n$-dimensional Hausdorff measure on $\R^{n+1}$,
normalized to agree with Lebesgue measure on each affine $n$-plane.
We write $\sigma=\HH^n|_{\Gamma}$ for its restriction to $\Gamma$.
Fix a continuous unit normal $\nu$ on $\Gamma$. For $p\in\Gamma$ and
$R>0$, write $B_\Gamma(p,R)=\Gamma\cap B(p,R)$ and
$\bar\nu_{p,R}=\fint_{B_\Gamma(p,R)}\nu\,d\sigma$, where $B(p,R)$
is the open Euclidean ball.
Following Semmes~\cite{Semmes91I,Semmes91II}, we define the chord-arc
constant $\gamma(\Gamma)$ as the least $\gamma\ge0$ such that
for all $p\in\Gamma$ and $R>0$,
\begin{align}
 \fint_{B_\Gamma(p,R)}|\nu-\bar\nu_{p,R}|\,d\sigma
 &\le\gamma,\label{eq:normal-oscillation}\\
 \sup_{z\in B_\Gamma(p,R)}|\langle z-p,\bar\nu_{p,R}\rangle|
 &\le\gamma R.\label{eq:chord-flatness}
\end{align}
Taking the supremum in \eqref{eq:normal-oscillation} over all
surface balls gives the BMO seminorm $\mathcal N(\Gamma)=\|\nu\|_{\mathrm{BMO}(\Gamma)}$.
Thus $\mathcal N(\Gamma)\le\gamma(\Gamma)$. Semmes~\cite{Semmes91BMO}
proved the reverse estimate $\gamma(\Gamma)\le C_n\mathcal N(\Gamma)$
for small $\mathcal N(\Gamma)$.

Semmes~\cite{Semmes91I} also showed that $\gamma(\Gamma)$ is small
if and only if the surface area ratios and the ratios of intrinsic
to chord distances are uniformly close to one. Blatt~\cite{Blatt09} extended this
geometric characterization to submanifolds of arbitrary codimension.

For small $\gamma(\Gamma)$, Semmes~\cite{Semmes91II} obtained $L^p$
estimates for the differentials of a parametrization and its inverse,
with $p\to\infty$ as $\gamma(\Gamma)\to0$. When $n=2$, he also
obtained quasisymmetric parametrizations in the sense of Tukia and
V\"ais\"al\"a~\cite{TV80}. In the setting of metric spheres,
Bonk and Kleiner~\cite{BK02} proved that an Ahlfors $2$-regular
metric $2$-sphere is quasisymmetrically equivalent to the standard
sphere if and only if it is linearly locally contractible.

In dimension two, Semmes~\cite{Semmes93} related
Question~1.9 to the problem of determining when a strong $A_\infty$
weight is comparable to the Jacobian of a quasiconformal mapping.
For background on strong $A_\infty$ weights and related obstructions
to parametrization, see~\cite{DS90,Semmes96Good,Semmes96Nonexist,Laakso02}.

An embedding is $H$-bi-Lipschitz if it and its inverse on the image
are $H$-Lipschitz. For a metric space $X$, we write $D(X)$ for the
optimal two-sided constant of a bi-Lipschitz homeomorphism of $X$
onto $\R^n$. Thus
\begin{align}
 D(X)&=\inf_f\max\{\Lip(f),\Lip(f^{-1})\},\label{eq:optimal-bilipschitz-constant}\\
 D(X)^2&=\inf_f\Lip(f)\Lip(f^{-1}),\label{eq:balanced-distortion}
\end{align}
where $f$ ranges over bi-Lipschitz homeomorphisms of $X$ onto $\R^n$
and $\inf\varnothing=\infty$. To see why $D(X)^2$ equals the optimal
product distortion, observe that scaling $f$ by
$\sqrt{\Lip(f^{-1})/\Lip(f)}$ equalizes the two constants and
preserves their product.

We use $c_n$ and $C_n$ for positive constants depending only on $n$.
Their values may change from line to line. We write $A\asymp_n B$ if $c_n B\le A\le C_n B$.

Set $\Pi=\R^n\times\{0\}$ and $\mathcal K_n=[-1,2]^n\times[-1,1]$.
In the construction below, $m$ denotes the number of layers of
localized corrugations and $\eps$ controls the change in the induced
metric at each layer.

\begin{mainthm}\label{thm:main-obstruction}%
\resultmark{Uniform parametrization and fourth-root growth}
For each $n\ge2$, there exist $\eps_n,c_n,C_n>0$ with the following properties.
\begin{enumerate}[leftmargin=2.35em,itemsep=4pt]
\item For every $0<\eps\le\eps_n$ there is a sequence of smooth
hypersurfaces $\Gamma_{\eps,m}\subset\R^{n+1}$, $m\ge1$, such that
\begin{gather}
 \gamma(\Gamma_{\eps,m})\le C_n\eps,\label{eq:main-small-chordarc}\\
 c_n(1+m\eps^2)^{1/4}\le D(\Gamma_{\eps,m})
 \le C_n(1+m\eps^2)^{1/4}.\label{eq:main-sharp-growth}
\end{gather}
\item For every $\gamma_0>0$ there exist $0<\eps\le\eps_n$,
$0<\alpha_*\le\gamma_*<\gamma_0$ and a sequence of smooth hypersurfaces
$\widetilde\Gamma_m\subset\R^{n+1}$, $m\ge1$, such that
\begin{gather}
 \mathcal N(\widetilde\Gamma_m)=\alpha_*,\qquad
 \gamma(\widetilde\Gamma_m)=\gamma_*,\label{eq:exact-common-chordarc-constant}\\
 c_n(1+m\eps^2)^{1/4}\le D(\widetilde\Gamma_m)
 \le C_n(1+m\eps^2)^{1/4}.\label{eq:normalized-optimal-distortion-growth}
\end{gather}
\end{enumerate}
In both cases the hypersurfaces are diffeomorphic to $\R^n$, coincide
with $\Pi$ outside $\mathcal K_n$ and admit quasisymmetric parametrizations
by $\R^n$ with a common control function depending only on $n$.
\end{mainthm}

For fixed $\eps>0$ as in part~\textup{(i)}, the BMO seminorms are
bounded by $C_n\eps$ for all $m$, while the optimal bi-Lipschitz
constants tend to infinity. Since $\eps$ can be arbitrarily small,
this answers Semmes's Question~1.9 in the negative. Part~\textup{(ii)}
shows that the same divergence occurs with both the BMO seminorm
and the chord-arc constant fixed. This gives a negative answer to
Question~7 of Heinonen and Semmes. Each hypersurface in the sequence
is itself bi-Lipschitz equivalent to $\R^n$.

The lower bound in \eqref{eq:main-sharp-growth} must hold for every
bi-Lipschitz parametrization. We construct a smooth embedding
$F_m:\R^n\to\R^{n+1}$ by adding localized corrugations near
a nested sequence of perforated grids. On the set retained at the
last stage, each layer adds approximately $\eps^2 I$ to the induced
metric tensor. The supports shrink fast enough to keep
the mean oscillation of the normal small. Given a competing map
$f:\Gamma_{\eps,m}\to\R^n$ with bi-Lipschitz constant
$H\le(1+m\eps^2)^{1/4}$, we adapt a detour argument of
Bishop~\cite{Bishop07} to construct a short polygonal path whose
preimage under $f\circ F_m$ stays in the retained set. Comparing
lengths gives $\sqrt{1+m\eps^2}\le C_n H^2$, which accounts for the
fourth root in \eqref{eq:main-sharp-growth}.

By Lemma~\ref{lem:compact}, if $D(\Gamma)>H\ge1$, then some finite
set $E\subset\Gamma$ admits no $H$-bi-Lipschitz embedding into
$\R^n$. To bound the size of such a set from below, we estimate
how accurately the pairwise distances among $N$ points of $\Gamma$
can be realized in $\R^n$.

\begin{mainthm}\label{th:size}%
\resultmark{Almost Euclidean realizations of finite sets}
For each $n\ge2$, there exist constants $\gamma_n,C_n>0$ with the
following property. Let $\gamma=\gamma(\Gamma)\le\gamma_n$ and let
$E\subset\Gamma$ consist of $N\ge2$ points. Set $\theta=C_n\gamma^2\log N$.
If $\theta<1$, there is an embedding $g:E\to\R^n$ such that
\begin{equation}\label{eq:main-finite}
 (1-\theta)|x-y|\le |g(x)-g(y)|\le(1+\theta)|x-y|
 \qquad(x,y\in E).
\end{equation}
The estimate is independent of the ratio of the largest to the smallest
nonzero distance in $E$.
\end{mainthm}

The two factors in the error estimate arise at different stages
of the proof. By transporting orthonormal frames across scales,
we assign to each oriented pair $(x,y)$ a vector in $\R^n$ of length
$|x-y|$. The sum of these vectors around any triangle of diameter $R$
has norm at most $C_n\gamma^2 R$. A recursive subdivision of cycles into triangles
introduces the factor $\log N$. The dual formula in
Theorem~\ref{th:dual} then gives \eqref{eq:main-finite}.

Fix $H>1$. If $\theta\le (H^2-1)/(H^2+1)$, then
rescaling the map in \eqref{eq:main-finite} by $1/\sqrt{1-\theta^2}$
gives an $H$-bi-Lipschitz embedding. It follows that for $0<\gamma\le\gamma_n$,
every finite set $E\subset\Gamma$ that admits no $H$-bi-Lipschitz
embedding into $\R^n$ satisfies the lower bound of
Corollary~\ref{cor:witness},
\[
 |E|>\exp\left(\frac{c_{n,H}}{\gamma^2}\right),
 \qquad c_{n,H}=\frac{H^2-1}{C_n(H^2+1)}.
\]

Any $n+1$ points of $\Gamma$ lie in an affine $n$-plane and hence
embed isometrically into $\R^n$. Proposition~\ref{prop:quadratic}
shows that the exponent of $\gamma$ in \eqref{eq:main-finite} is
sharp even for $n+2$ points. Our argument leaves open whether
the factor $\log N$ is optimal.

For fixed $n$, $H$ and $\tau$, it suffices to test a linear number
of pairs in each finite set $E$, at the cost of a factor $1+\tau$
in the bi-Lipschitz bound.
We write $xy\in G$ when $x$ and $y$ are adjacent in $G$.

\begin{mainthm}\label{th:sparse-test}%
\resultmark{A sparse test for uniform parametrization}
Fix $H\ge1$ and $0<\tau\le1$. To each finite set $E\subset\Gamma$
with $|E|\ge2$ one can assign a graph $G_{H,\tau}(E)$ on $E$
using only the chord distances in $E$. Each graph has at most
$(32H^2/\tau+5)^{n+1}|E|$ edges. The resulting family of graphs
has the following properties.
If $D(\Gamma)\le H$, every such $E$ admits a map $g_E:E\to\R^n$ satisfying
\begin{equation}\label{eq:edge-test}
 H^{-1}|x-y|\le |g_E(x)-g_E(y)|\le H|x-y|
 \qquad(xy\in G_{H,\tau}(E)).
\end{equation}
Conversely, if every such $E$ admits a map satisfying \eqref{eq:edge-test},
then $D(\Gamma)\le(1+\tau)H$. The maps on different sets need not agree.
\end{mainthm}

For each fixed $H>1$, the cardinalities of the test sets in
Theorem~\ref{th:sparse-test} cannot be bounded in advance.
Indeed, for any integer $N\ge2$, the global constant $D(\Gamma)$
can be arbitrarily large even when every subset of at most $N$
points admits an $H$-bi-Lipschitz embedding into $\R^n$.

The next theorem shows that this remains true when surface area
ratios are uniformly close to one and intrinsic distances are
uniformly close to chord distances.

Let $d_\Gamma(p,q)$ be the infimum of the lengths of rectifiable
curves in $\Gamma$ joining $p$ to $q$. Write $D_{\mathrm{in}}(\Gamma)$
for the constant in \eqref{eq:optimal-bilipschitz-constant} with this
intrinsic distance and $\omega_n$ for the volume of the Euclidean unit
$n$-ball.

\begin{mainthm}\label{th:separation}%
\resultmark{Global distortion beyond any fixed number of points}
Given an integer $N\ge2$ and $0<\delta<1$, one can choose $\eps>0$ in
Theorem~\ref{thm:main-obstruction}\textup{(i)} independently of $m$ so
that every $\Gamma=\Gamma_{\eps,m}$ satisfies $\gamma(\Gamma)\le\delta$ and
\begin{equation}\label{eq:near-geometry}
 \left|\frac{\sigma(B_\Gamma(p,r))}{\omega_n r^n}-1\right|\le\delta,
 \qquad |p-q|\le d_\Gamma(p,q)\le(1+\delta)|p-q|
\end{equation}
for all $p,q\in\Gamma$ and $r>0$. Each $E\subset\Gamma$ with
$2\le|E|\le N$ admits a map $g:E\to\R^n$ with
\begin{equation}\label{eq:two-distances}
 (1-\delta)d_\Gamma(x,y)\le |g(x)-g(y)|\le(1+\delta)|x-y|
 \qquad(x,y\in E).
\end{equation}
For this choice of $\eps$,
\[
 D_{\mathrm{in}}(\Gamma_{\eps,m})\asymp_n D(\Gamma_{\eps,m})
 \asymp_n (1+m\eps^2)^{1/4}\longrightarrow\infty
 \qquad(m\to\infty).
\]
\end{mainthm}

Since $|x-y|\le d_\Gamma(x,y)$, the same map in
\eqref{eq:two-distances} approximates both distances with relative
error at most $\delta$.

We finally ask whether a bi-Lipschitz constant close to one controls
the accumulation of normal oscillations across scales. In the theory
of approximation by planes~\cite{Reifenberg60,DS91,DS93,DavidToro99},
several sufficient conditions for bi-Lipschitz parametrization
involve square summability across scales~\cite{Toro95,DavidToro12}.
For Ahlfors regular rectifiable sets satisfying a tangential
Poincar\'e inequality, Merhej~\cite{Merhej17} proved local containment
in a bi-Lipschitz image of a plane under a uniform smallness
assumption on the square integral of the $L^2$ mean oscillation
of the unit normal.

Even when $\gamma(\Gamma)$ is arbitrarily small and $D(\Gamma)$
is arbitrarily close to one, the corresponding square integral
for the $L^1$ mean oscillation can be arbitrarily large at a single
center.

\begin{mainthm}\label{th:normal-integral}%
\resultmark{Normal oscillation at a single center}
For every $0<\delta<1$ and $M>0$ there is a smooth graph $\Sigma$ through
the origin, equal to $\Pi$ outside a fixed ball, such that
$\gamma(\Sigma)\le\delta$, $D(\Sigma)\le1+\delta$, and
\begin{equation}\label{eq:center-integral}
 M<\int_0^1
 \left(\fint_{B_\Sigma(0,r)}|\nu-\bar\nu_{0,r}|\,d\sigma\right)^2
 \frac{dr}{r}<\infty.
\end{equation}
\end{mainthm}

In Section~\ref{sec:geometric-realization} we construct the
hypersurfaces and estimate their chord-arc constants.
Section~\ref{sec:controlled-detours} gives the lower bound for
the optimal bi-Lipschitz constant and completes the proof of
Theorem~\ref{thm:main-obstruction}. In Section~\ref{sec:size}
we prove Theorem~\ref{th:size} and establish the sharpness of the
exponent of $\gamma$. Section~\ref{sec:metric} gives finite metric
criteria and the proof of Theorem~\ref{th:sparse-test}.
Section~\ref{sec:geometric-refinements} contains the proofs of
Theorems~\ref{th:separation} and~\ref{th:normal-integral}.

\section{Localized corrugations and chord-arc control}\label{sec:geometric-realization}

In this section we construct the embeddings used in the proof of
Theorem~\ref{thm:main-obstruction}\textup{(i)}. We first introduce
a family of perforated grids and then use them to localize successive
corrugations of the plane $\Pi$. The main result,
Proposition~\ref{prop:geometric-realization}, gives estimates for
the induced metrics as well as chord-arc and quasisymmetry bounds
that are independent of the number of layers.

We write $\LL^n$ for Lebesgue measure on $\R^n$.
All matrix norms are Euclidean operator norms.

\subsection{Perforated grids and small support neighborhoods}\label{subsec:grid-construction}

At generation $k$ we remove a fraction comparable to $k^{-1}$ of the
volume of each parent cube. The relative cost of avoiding the new
holes, under the hypotheses of Lemma~\ref{lem:controlled-detour}, is
at most a constant times $4^{-k}+k^{-1-1/n}$ for all sufficiently
large $k$. Thus the retained volume tends to zero, while the relative
increases in path length are summable.

Set $\ell_0=1$ and define, for $k\ge1$,
\begin{equation}\label{eq:grid-parameters}
 M_k=2^k,\qquad
 N_k=2\lceil k^{1/n}\rceil+1,\qquad
 \ell_k=\frac{\ell_{k-1}}{7M_kN_k}.
\end{equation}
Here $N_k\ge3$ is odd and $\ell_{k-1}/\ell_k$ is an even integer
at least $42$. Starting with $\mathcal Q_0=\{[0,1]^n\}$, we define
the families $\mathcal Q_k$ of retained cubes inductively.

Let $Q=a+[0,L]^n\in\mathcal Q_{k-1}$, where $L=\ell_{k-1}$.
Subdivide $Q$ into closed cubes of side $\ell_k$ and partition its
concentric subcube
\begin{equation}\label{eq:central-cube}
 Q'=a+\left[\frac{3L}{7},\frac{4L}{7}\right]^n
\end{equation}
into $M_k^n$ closed blocks of side $L/(7M_k)=N_k\ell_k$.
Since $3L/7=3M_kN_k\ell_k$, each block is a union of $N_k^n$
fine cubes. As $N_k$ is odd, each block has a unique central fine
cube. We remove its interior and retain its boundary.

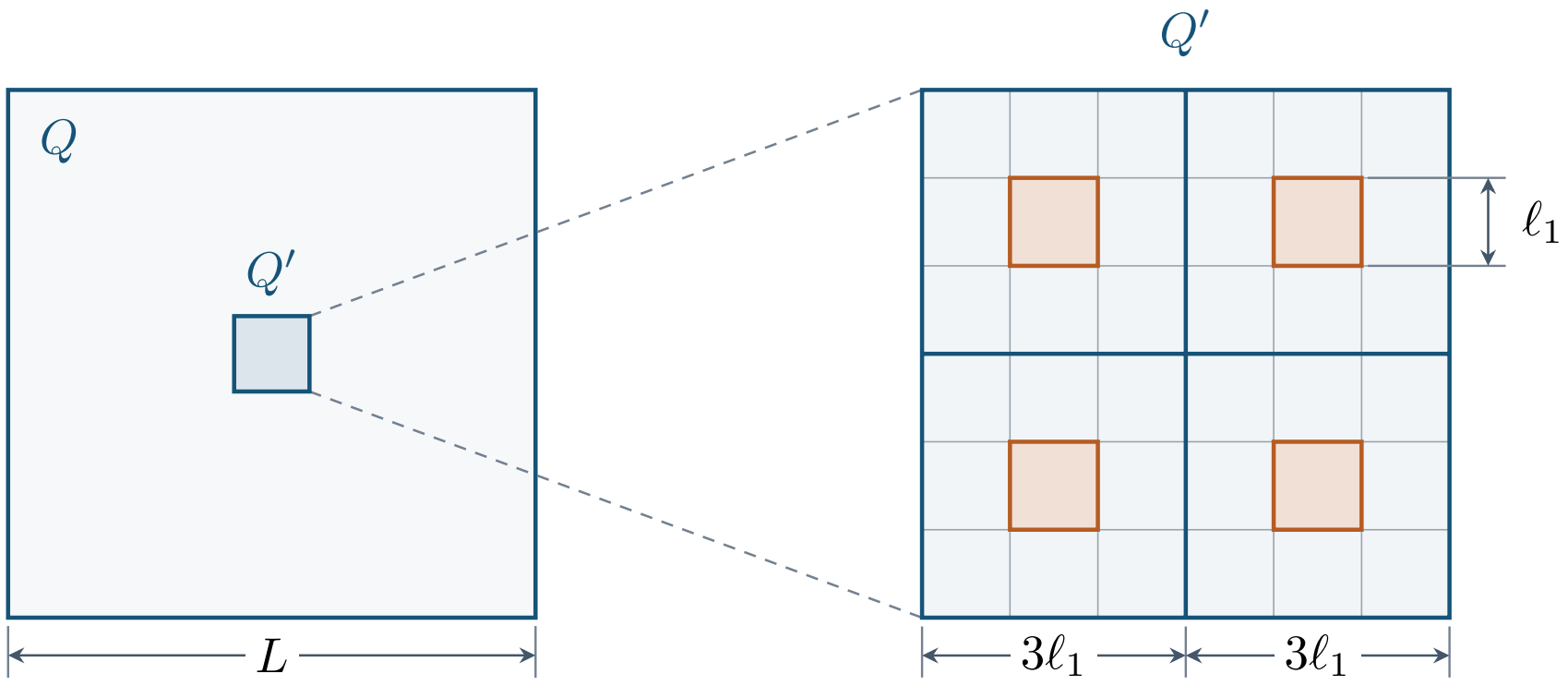
\begin{figure}[!htb]
\centering
\begin{tikzpicture}[x=1cm,y=1cm,font=\small,
  boxedge/.style={draw=PathInk,line width=.85pt},
  ruleline/.style={draw=GuideInk!75,line width=.45pt},
  zoom/.style={draw=GuideInk!75,dash pattern=on 2.5pt off 2pt,line width=.48pt},
  measure/.style={draw=GuideInk,line width=.48pt,{Stealth[length=3.3pt,width=3.2pt]}-{Stealth[length=3.3pt,width=3.2pt]}}]
 \draw[boxedge,fill=PathInk!4] (0,0) rectangle (3.78,3.78);
 \node[PathInk,anchor=north west] at (.09,3.7) {$Q$};
 \draw[zoom] (2.16,2.16)--(6.55,3.78);
 \draw[zoom] (2.16,1.62)--(6.55,0);
 \draw[boxedge,fill=PathInk!15] (1.62,1.62) rectangle (2.16,2.16);
 \node[PathInk,above] at (1.89,2.17) {$Q'$};
 \draw[ruleline] (0,-.06)--(0,-.43) (3.78,-.06)--(3.78,-.43);
 \draw[measure] (0,-.27)--node[fill=white,inner sep=2pt] {$L$} (3.78,-.27);
 \begin{scope}[shift={(6.55,0)},x=.63cm,y=.63cm]
  \fill[PathInk!6] (0,0) rectangle (6,6);
  \draw[step=.63cm,line width=.3pt,draw=GuideInk!55] (0,0) grid (6,6);
  \draw[boxedge] (0,0) rectangle (6,6) (0,3)--(6,3) (3,0)--(3,6);
  \foreach \i in {1,4} \foreach \j in {1,4}{
    \draw[draw=BallInk,fill=BallInk!19,line width=.85pt] (\i,\j) rectangle ++(1,1);
  }
  \foreach \i in {0,3,6} \draw[ruleline] (\i,-.10)--(\i,-.68);
  \draw[measure] (0,-.43)--node[fill=white,inner sep=2pt] {$3\ell_1$} (3,-.43);
  \draw[measure] (3,-.43)--node[fill=white,inner sep=2pt] {$3\ell_1$} (6,-.43);
  \draw[ruleline] (5.07,4)--(6.64,4) (5.07,5)--(6.64,5);
  \draw[measure] (6.44,4)--(6.44,5) node[midway,right=3pt] {$\ell_1$};
  \node[PathInk,above=3pt] at (3,6) {$Q'$};
 \end{scope}
\end{tikzpicture}
\caption{First generation in the plane. The central square $Q'$ has side $L/7$ and is shown enlarged on the right. Each of its four blocks loses the interior of one shaded square of side $\ell_1=L/42$.}
\label{fig:grid}
\end{figure}

The block indexed by $r\in\{0,\ldots,M_k-1\}^n$ has center
\[
 z_{Q,r}=a+\frac{3L}{7}(1,\ldots,1)
       +\frac{L}{7M_k}\left(r+\frac12(1,\ldots,1)\right).
\]
The corresponding hole is $z_{Q,r}+(-\ell_k/2,\ell_k/2)^n$.
We let $\mathcal Q_k$ consist of all fine cubes in the subdivisions
of the parents $Q\in\mathcal Q_{k-1}$ except for these central fine
cubes. For $k\ge0$, write
\[
 E_k=\bigcup_{Q\in\mathcal Q_k}Q,\qquad
 Y_k=\bigcup_{Q\in\mathcal Q_k}\partial Q,\qquad
 E_\infty=\bigcap_{k=0}^{\infty}E_k.
\]
The cubes in $\mathcal Q_k$ have pairwise disjoint interiors, and
the compact sets $E_k$ decrease with $k$. Figure~\ref{fig:grid}
illustrates the first subdivision for $n=2$.

For distinct blocks in the same parent cube,
\begin{equation}\label{eq:hole-separation}
 |z_{Q,r}-z_{Q,s}|\ge N_k\ell_k\qquad(r\ne s).
\end{equation}
Each central fine cube lies at distance $(N_k-1)\ell_k/2\ge\ell_k$
from the boundary of its block. Hence the closures of distinct holes
in $Q$ are at least $(N_k-1)\ell_k$ apart, and each lies at distance
at least $3L/7$ from $\partial Q$. Each face of a deleted cube is
shared with a retained neighbor. In particular,
\[
 E_k=E_{k-1}\setminus
 \bigcup_{Q\in\mathcal Q_{k-1}}
 \ \bigcup_{r\in\{0,\ldots,M_k-1\}^n}
 \left(z_{Q,r}+(-\ell_k/2,\ell_k/2)^n\right).
\]

\begin{proposition}\label{prop:grid-measure}
For every $k\ge1$,
\begin{equation}\label{eq:retained-volume}
 \LL^n(E_k)=\prod_{j=1}^{k}\left(1-7^{-n}N_j^{-n}\right).
\end{equation}
In particular, $\LL^n(E_\infty)=0$. Moreover,
\begin{equation}\label{eq:summable-grid-errors}
 \sum_{k=1}^{\infty}\left(M_k^{-2}+N_k^{-(n+1)}\right)<\infty.
\end{equation}
\end{proposition}

\begin{proof}
Each parent cube loses the fraction
$M_k^n(\ell_k/\ell_{k-1})^n=7^{-n}N_k^{-n}$ of its volume.
Since distinct parents overlap only on null sets, iteration gives
\eqref{eq:retained-volume}. By \eqref{eq:grid-parameters},
\begin{equation}\label{eq:Nk-comparison}
 2k^{1/n}\le N_k\le5k^{1/n}\qquad(k\ge1).
\end{equation}
Thus $N_k^{-n}\ge5^{-n}k^{-1}$, and
\[
 \log\LL^n(E_k)
 \le-7^{-n}\sum_{j=1}^k N_j^{-n}\longrightarrow-\infty.
\]
Continuity of measure from above gives $\LL^n(E_\infty)=0$.
Finally, $M_k^{-2}=4^{-k}$ and
$N_k^{-(n+1)}\le 2^{-(n+1)}k^{-1-1/n}$, which proves
\eqref{eq:summable-grid-errors}.
\end{proof}

\begin{lemma}\label{lem:retained-boundaries}
For each $k\ge0$ and $Q\in\mathcal Q_k$, $Y_{k+1}$ contains the
boundaries of all fine cubes in the subdivision of $Q$, including
those whose interiors are removed.
In particular,
\begin{equation}\label{eq:persistent-boundaries}
 Y_k\subset Y_{k+1}\subset E_\infty.
\end{equation}
Moreover,
\begin{equation}\label{eq:distance-to-limit-grid}
 \dist(x,E_\infty)\le\frac{\ell_k}{2}\qquad(x\in E_k).
\end{equation}
\end{lemma}

\begin{proof}
The boundary of each retained fine cube lies in $Y_{k+1}$ by
definition. Every face of a deleted cube belongs to the boundary
of a retained fine cube. This proves the first assertion and, since
the fine faces cover $\partial Q$, gives $Y_k\subset Y_{k+1}$.
For each $j\ge k$ we have $Y_k\subset Y_j\subset E_j$, so the
nesting of the $E_j$ gives $Y_k\subset E_\infty$ for every $k$.
Finally, any $x\in E_k$ belongs to a cube of $\mathcal Q_k$ and
lies within $\ell_k/2$ of its boundary.
\end{proof}

For $A\subset\R^n$ and $t>0$, let
\[
 A^{(t)}=\{x\in\R^n:\dist(x,A)<t\}.
\]
By taking $\kappa$ sufficiently large, we can choose a smooth cutoff
equal to one on $E_\kappa$ and supported in a neighborhood of
$E_\infty$ of arbitrarily small volume.

\begin{lemma}\label{lem:grid-neighborhood-volume}
For every $k\ge0$ and $t>0$,
\begin{equation}\label{eq:grid-neighborhood-volume}
 \LL^n\bigl(E_\infty^{(t)}\bigr)
 \le\LL^n\bigl(E_k^{(t)}\bigr)
 \le\left(1+\frac{2t}{\ell_k}\right)^n\LL^n(E_k).
\end{equation}
Given $\eps>0$, an integer $j\ge1$, and $\rho\in(0,\infty]$,
every sufficiently large integer $\kappa$ satisfies
\begin{equation}\label{eq:admissible-grid-scale}
 \sqrt n\,\ell_{\kappa}<\rho,\qquad
 (2+j)^{n/2}\LL^n\bigl(E_\infty^{(4\sqrt n\,\ell_{\kappa})}\bigr)
 \le\eps^2 2^{-j}\min\{1,\rho\}^n.
\end{equation}
For each such $\kappa$ there is a function
$\theta\in C_c^\infty(\R^n)$ satisfying
\begin{equation}\label{eq:grid-cutoff}
 \begin{gathered}
 0\le\theta\le1,\qquad
 \supp\theta\Subset E_\infty^{(4\sqrt n\,\ell_{\kappa})},\\
 \theta(x)=1\quad\text{if }\dist(x,E_\infty)\le2\sqrt n\,\ell_{\kappa}.
 \end{gathered}
\end{equation}
In particular, $\theta=1$ on $E_\kappa$.
\end{lemma}

\begin{proof}
The first inequality in \eqref{eq:grid-neighborhood-volume} follows
from $E_\infty\subset E_k$. Enlarging each cube in $\mathcal Q_k$
by $t$ in every coordinate direction covers $E_k^{(t)}$. Hence
\[
 \LL^n\bigl(E_k^{(t)}\bigr)
 \le\#\mathcal Q_k\,(\ell_k+2t)^n
 =\left(1+\frac{2t}{\ell_k}\right)^n\LL^n(E_k).
\]
Taking $t=4\sqrt n\,\ell_k$ and using
Proposition~\ref{prop:grid-measure}, we get
\[
 \LL^n\bigl(E_\infty^{(4\sqrt n\,\ell_k)}\bigr)
 \le(1+8\sqrt n)^n\LL^n(E_k)\longrightarrow0.
\]
Since $\ell_k\to0$, this proves \eqref{eq:admissible-grid-scale},
also when $\rho=\infty$. A smooth cutoff equal to one on the compact
set $\{x:\dist(x,E_\infty)\le2\sqrt n\,\ell_\kappa\}$ and supported
in $E_\infty^{(4\sqrt n\,\ell_\kappa)}$ gives \eqref{eq:grid-cutoff}.
The last assertion follows from \eqref{eq:distance-to-limit-grid}.
\end{proof}

\subsection{The construction and its estimates}\label{subsec:construction}

We index grid generations by $k$ and layers of corrugations by $j$.
We denote by $\kappa_j$ the grid generation used at layer $j$.

\begin{proposition}\label{prop:geometric-realization}
For every $n\ge2$ there are constants $\eps_n>0$ and $C_n\ge6$
depending only on $n$ with the following property.
For each $0<\eps\le\eps_n$ and each integer $k_0\ge0$ there exist
integers
\[
 k_0=\kappa_0<\kappa_1<\kappa_2<\cdots
\]
and smooth proper embeddings $F_m:\R^n\to\R^{n+1}$, $m\ge0$, with
$F_0(x)=(x,0)$. Writing $\Gamma_m=F_m(\R^n)$, we have the following
estimates for every $m\ge0$.
\begin{enumerate}[label=\textup{(\roman*)},leftmargin=2.4em]
\item For all $x,y\in\R^n$,
\begin{equation}\label{eq:realization-global-distances}
 \frac12|x-y|
 \le |F_m(x)-F_m(y)|
 \le \sqrt{1+(m+1)\eps^2}\,|x-y|.
\end{equation}
Moreover,
\begin{equation}\label{eq:realization-common-exterior}
 \Gamma_m\setminus\mathcal K_n=\Pi\setminus\mathcal K_n.
\end{equation}
\item For every $x\in E_{\kappa_m}$,
\begin{equation}\label{eq:realization-retained-metric}
 \bigl\|(DF_m(x))^TDF_m(x)-(1+m\eps^2)I\bigr\|
 \le\eps^2.
\end{equation}
\item The chord-arc constant satisfies
\begin{equation}\label{eq:realization-small-chordarc}
 \gamma(\Gamma_m)\le C_n\eps.
\end{equation}
\item The maps $F_m:\R^n\to\Gamma_m$ are quasisymmetric with a
common control function
\[
 \eta_n(0)=0,\qquad
 \eta_n(t)=C_n\max\{t^{\log_2(3/2)},t^{\log_2 3}\}
 \quad(t>0).
\]
That is, for every triple of distinct points $x,y,z\in\R^n$,
\begin{equation}\label{eq:realization-quasisymmetry}
 \frac{|F_m(x)-F_m(y)|}{|F_m(x)-F_m(z)|}
 \le
 \eta_n\!\left(\frac{|x-y|}{|x-z|}\right).
\end{equation}
\end{enumerate}
\end{proposition}

We prove parts~\textup{(i)--(iii)} of
Proposition~\ref{prop:geometric-realization} at the end of
Section~\ref{subsec:parameter-affine-comparison} and part~\textup{(iv)}
in Section~\ref{subsec:uniform-quasisymmetry}.
In Section~\ref{sec:proof-main-obstruction}, for each $m\ge1$ we
choose $k_0$ depending on $n,\eps,m$ and take $\Gamma_{\eps,m}$
to be the resulting $\Gamma_m$. Part~\textup{(i)} and
\eqref{eq:balanced-distortion} give the upper bound in
\eqref{eq:main-sharp-growth}. For the lower bound we construct
a path whose lift stays in $E_{\kappa_m}$, where part~\textup{(ii)}
applies.

\Needspace{8\baselineskip}
\subsection{A localized perturbation in codimension one}\label{subsec:single-corrugation}

A localized Nash--Kuiper corrugation~\cite{Nash54,Kuiper55I,Kuiper55II}
adds a rank-one term to the induced metric up to an arbitrarily
small error.
The frequency may depend on the immersion and the amplitude
function. The bound for the change in the differential must be
uniform over all the immersions arising in the iteration.

\begin{lemma}\label{lem:single-corrugation}
There exist absolute constants $\eps_*>0$ and $C>0$ with the
following property. Let $U:\R^n\to\R^{n+1}$ be a smooth immersion
such that the least singular value of $DU(x)$ satisfies
\[
 \sigma_{\min}(DU(x))\ge\frac12\qquad(x\in\R^n).
\]
Let $0<\eps\le\eps_*$, let $a\in C_c^\infty(\R^n)$ satisfy
$0\le a\le\eps$, and fix a coordinate vector $e_i$. For every
$\xi>0$ there is a smooth map $V:\R^n\to\R^{n+1}$ such that
$\supp(V-U)\subseteq\supp a$ and
\[
 \begin{gathered}
 \|V-U\|_\infty\le\xi,\qquad
 \|DV-DU\|_\infty\le C\eps,\\
 \bigl\|(DV)^TDV-(DU)^TDU-a^2e_ie_i^T\bigr\|_\infty\le\xi.
 \end{gathered}
\]
In particular, the bound for $\|DV-DU\|_\infty$ is independent of
$\|DU\|_\infty$, the higher derivatives of $U$ and the derivatives
of $a$.
\end{lemma}

\begin{proof}
If $a\equiv0$, take $V=U$. Otherwise, set
\[
 G=(DU)^TDU,\qquad T=DU\,G^{-1}e_i,\qquad
 \ell=|T|,\qquad \tau=\frac{T}{\ell}.
\]
Since $G\ge\frac14 I$ and $(DU)^TT=e_i$, we have
\[
 \ell^2=\langle G^{-1}e_i,e_i\rangle,\qquad 0<\ell\le2.
\]
Let $N$ be the smooth unit normal along $U$ determined by the
ordered columns of $DU$. Then
\begin{equation}\label{eq:corrugation-duality}
 \langle\tau,\partial_jU\rangle=\frac{\delta_{ij}}{\ell},
 \qquad \langle N,\partial_jU\rangle=0.
\end{equation}
We use the smooth profile $\Psi=(\Psi_1,\Psi_2)$ of Conti,
De Lellis and Sz\'ekelyhidi~\cite[Lemma~2]{CDLS12}. It is $2\pi$-periodic in $t$
and, for some $s_*>0$, satisfies
\begin{equation}\label{eq:corrugation-periodic-normalization}
 (1+\partial_t\Psi_1)^2+(\partial_t\Psi_2)^2=1+s^2,
 \qquad |\partial_t\Psi(s,t)|\le Cs
\end{equation}
for $0\le s\le s_*$ and $t\in\R$. Choose $\eps_*>0$ so that $2\eps_*<s_*$.
With $s=a(x)\ell(x)$, define
\[
 v(x,t)=\frac{\partial_t\Psi_1(s,t)\,\tau(x)
                  +\partial_t\Psi_2(s,t)\,N(x)}{\ell(x)}.
\]
Periodicity of $\Psi$ and orthonormality of $\tau,N$ give
\begin{align}
 &\int_0^{2\pi}v(x,t)\,dt=0,\label{eq:corrugation-zero-mean}\\
 &|v(x,t)|=\ell(x)^{-1}|\partial_t\Psi(s,t)|
 \le C\frac{s}{\ell(x)}=Ca(x).\label{eq:corrugation-vector-bound}
\end{align}
Thus the bound for $v$ requires no uniform lower bound on $\ell$.
By \eqref{eq:corrugation-duality}, adding $v$ to the $i$th column
of $DU$ leaves all mixed inner products unchanged. The change in
the squared length of that column is
\[
 2\langle\partial_i U,v\rangle+|v|^2
 =\frac{2\partial_t\Psi_1+|\partial_t\Psi|^2}{\ell^2}
 =\frac{s^2}{\ell^2}=a^2,
\]
where we used \eqref{eq:corrugation-periodic-normalization}.
Consequently,
\begin{equation}\label{eq:corrugation-exact-metric}
 (DU+v e_i^T)^T(DU+v e_i^T)=G+a^2e_ie_i^T.
\end{equation}
By \eqref{eq:corrugation-zero-mean}, the primitive
\[
 W(x,t)=\int_0^t v(x,\theta)\,d\theta
\]
is $2\pi$-periodic in $t$. It vanishes for $x\notin\supp a$
by \eqref{eq:corrugation-vector-bound}. Since $\ell$ is positive
and continuous, it has a positive minimum on $\supp a$ for this
fixed immersion. Hence $W$ and $D_xW$ are bounded by smoothness,
periodicity and compactness of $\supp a$.

For $\omega>0$ put $V(x)=U(x)+\omega^{-1}W(x,\omega x_i)$.
Then $\supp(V-U)\subseteq\supp a$ and
\begin{equation}\label{eq:corrugation-differential}
 DV=DU+v(x,\omega x_i)e_i^T+R_\omega,\qquad
 R_\omega=\omega^{-1}D_xW(x,\omega x_i).
\end{equation}
Expanding the product and using \eqref{eq:corrugation-exact-metric}
and \eqref{eq:corrugation-vector-bound}, we obtain
\begin{equation}\label{eq:corrugation-error-bound}
 \bigl\|(DV)^TDV-G-a^2e_ie_i^T\bigr\|_\infty
 \le 2\bigl(\|DU\|_{L^\infty(\supp a)}+C\eps\bigr)
       \|R_\omega\|_\infty+\|R_\omega\|_\infty^2.
\end{equation}
Only the restriction of $DU$ to $\supp a$ enters this estimate
because $R_\omega$ vanishes outside $\supp a$. As $\omega\to\infty$,
both $\omega^{-1}\|W\|_\infty$ and $\|R_\omega\|_\infty$ tend to zero.
Choose $\omega$ so large that $\|V-U\|_\infty\le\xi$, the right-hand
side of \eqref{eq:corrugation-error-bound} is at most $\xi$, and
$\|R_\omega\|_\infty\le\eps$. Then
\[
 \|DV-DU\|_\infty
 \le\|v\|_\infty+\|R_\omega\|_\infty
 \le(C+1)\eps,
\]
which proves the lemma after enlarging the absolute constant.
\end{proof}

\subsection{Iteration and accumulation of the induced metric}\label{subsec:inductive-corrugation}

At each layer we apply Lemma~\ref{lem:single-corrugation}
successively in the $n$ coordinate directions with a common
amplitude function $a$. The leading terms in the metric
increments then sum to $a^2 I$.

\begin{proposition}\label{prop:induction}
Fix $0<\eps\le\min\{\eps_*,1/2\}$ and an integer $k_0\ge0$. Set
\[
 F_0(x)=(x,0),\qquad \kappa_0=k_0,\qquad \rho_0=\infty.
\]
There exist integers $\kappa_0<\kappa_1<\cdots$ and, for each $j\ge1$,
a smooth immersion $F_j:\R^n\to\R^{n+1}$, a cutoff
$\theta_j\in C_c^\infty(\R^n)$ and a radius $\rho_j>0$ such that
the following properties hold.
\begin{enumerate}
\item For $j\ge1$, let $V_j=E_\infty^{(4\sqrt n\,\ell_{\kappa_j})}$.
Then
\begin{equation}\label{eq:layer-support-choice}
 \sqrt n\,\ell_{\kappa_j}<\rho_{j-1},\qquad
 (2+j)^{n/2}\LL^n(V_j)
 \le\eps^2 2^{-j}\min\{1,\rho_{j-1}\}^n.
\end{equation}
At the first layer we also have
\begin{equation}\label{eq:first-layer-compact-support}
 4\sqrt n\,\ell_{\kappa_1}<\frac14.
\end{equation}
For each $j\ge1$, we have $0\le\theta_j\le1$,
$\supp(F_j-F_{j-1})\subseteq\supp\theta_j\Subset V_j$ and
$\theta_j=1$ on $E_{\kappa_j}\cup\overline{V_{j+1}}$.

\item For every $j\ge1$,
\begin{equation}\label{eq:layer-displacement-derivative}
 \|F_j-F_{j-1}\|_\infty\le\eps\,2^{-j}\ell_{\kappa_j},
 \qquad \|DF_j-DF_{j-1}\|_\infty\le C_n\eps.
\end{equation}
With
\[
 w_0=1,\qquad w_j(x)=1+\eps^2\sum_{p=1}^j\theta_p(x)^2,
\]
the metric satisfies
\begin{equation}\label{eq:layer-global-metric}
 \bigl\|(DF_j)^TDF_j-w_jI\bigr\|_\infty
 \le\eps^2\sum_{p=1}^j2^{-p}\le\eps^2.
\end{equation}

\item For every $j\ge1$,
\[
 0<\rho_j\le\min\{2^{-j},\ell_{\kappa_j},\rho_{j-1}/2\}
\]
and
\begin{equation}\label{eq:layer-derivative-modulus}
 |x-y|\le\rho_j
 \quad\Longrightarrow\quad
 \|DF_j(x)-DF_j(y)\|\le\eps.
\end{equation}

\item Write $J_m=\sqrt{\det((DF_m)^TDF_m)}$. For all integers
$0\le j<m$,
\begin{equation}\label{eq:tail-displacement}
 \|F_m-F_j\|_\infty\le\eps\,2^{-j}\ell_{\kappa_{j+1}},
\end{equation}
\begin{equation}\label{eq:tail-area}
 \int_{V_{j+1}}J_m\,dx\le\eps^2\,2^{-j}\min\{1,\rho_j\}^n.
\end{equation}
\end{enumerate}
\end{proposition}

\begin{proof}
Suppose that $F_{j-1}$, $\kappa_{j-1}$ and $\rho_{j-1}$ have been
chosen. By Lemma~\ref{lem:grid-neighborhood-volume} with
$\rho=\rho_{j-1}$, we may choose $\kappa_j>\kappa_{j-1}$ so large
that \eqref{eq:layer-support-choice} holds and, when $j=1$, so does
\eqref{eq:first-layer-compact-support}. Take $\theta_j$ as in
\eqref{eq:grid-cutoff} with $\kappa=\kappa_j$. In particular,
$\theta_j=1$ on $E_{\kappa_j}$. For any later choice of
$\kappa_{j+1}>\kappa_j$, we have
$\ell_{\kappa_{j+1}}\le\ell_{\kappa_j}/42$, so
\begin{equation}\label{eq:nested-supports}
 \overline{V_{j+1}}
 \subset\{x:\dist(x,E_\infty)\le2\sqrt n\,\ell_{\kappa_j}\}
 \subset V_j.
\end{equation}
Thus the cutoff already chosen satisfies $\theta_j=1$ on
$\overline{V_{j+1}}$ for every admissible choice of $\kappa_{j+1}$.

Set $U_0=F_{j-1}$ and
\[
 \xi_j=\frac{2^{-j}}{n}\min\{\eps^2,\eps\ell_{\kappa_j}\}.
\]
For $i=1,\ldots,n$, we construct $U_i$ from $U_{i-1}$ by applying
Lemma~\ref{lem:single-corrugation} in the direction $e_i$ with
amplitude $\eps\theta_j$ and tolerance $\xi_j$. The frequency at
step $i$ may depend on $U_{i-1}$. The metric increment is
\[
 (DU_i)^TDU_i-(DU_{i-1})^TDU_{i-1}
 =\eps^2\theta_j^2 e_ie_i^T+R_{j,i},
 \qquad \|R_{j,i}\|_\infty\le\xi_j.
\]
To verify the hypothesis on the least singular value at every
step, suppose that the first $i$ steps have been performed, where
$0\le i\le n$. By \eqref{eq:layer-global-metric} at layer $j-1$
and positivity of the principal increments,
\[
 (DU_i)^TDU_i
 \ge\left(1-\eps^2\sum_{p=1}^{j-1}2^{-p}-i\xi_j\right)I
 \ge(1-\eps^2)I.
\]
For $j=1$ the initial metric is exactly $I$. Hence
$\sigma_{\min}(DU_i)\ge\sqrt{1-\eps^2}>1/2$. This justifies the
next application when $i<n$ and shows that $F_j=U_n$ is an immersion.

Every change is supported in $\supp\theta_j$. Summing the estimates
of Lemma~\ref{lem:single-corrugation} gives
\eqref{eq:layer-displacement-derivative}, since
$n\xi_j\le\eps\,2^{-j}\ell_{\kappa_j}$. Also, $\sum_{i=1}^n e_ie_i^T=I$
gives
\[
 \bigl\|(DF_j)^TDF_j-(DF_{j-1})^TDF_{j-1}
          -\eps^2\theta_j^2I\bigr\|_\infty
 \le n\xi_j\le\eps^2\,2^{-j}.
\]
Adding this error to that at layer $j-1$ proves
\eqref{eq:layer-global-metric} by induction. Since $DF_j$ is constant
outside a compact set, it is uniformly continuous. We can now choose
$\rho_j$ as in part~\textup{(iii)} before passing to layer $j+1$.

Since $1\le w_j\le 1+j\eps^2$, \eqref{eq:layer-global-metric}
implies, for every $j\ge0$,
\begin{equation}\label{eq:layer-singular-value-bounds}
 \begin{gathered}
 \sigma_{\min}(DF_j)\ge\sqrt{1-\eps^2},\qquad
 \|DF_j\|\le\sqrt{1+(j+1)\eps^2},\\
 (1-\eps^2)^{n/2}\le J_j\le(2+j)^{n/2}.
 \end{gathered}
\end{equation}
It remains to bound the contribution of all layers after $j$.
For $0\le j<m$, \eqref{eq:layer-displacement-derivative} yields
\[
 \|F_m-F_j\|_\infty
 \le\eps\sum_{p=j+1}^m2^{-p}\ell_{\kappa_p}
 \le\eps\,2^{-j}\ell_{\kappa_{j+1}},
\]
proving \eqref{eq:tail-displacement}. For the area estimate, use
\eqref{eq:nested-supports} to decompose $V_{j+1}$ into disjoint sets,
\[
 V_{j+1}=
 \bigcup_{p=j+1}^{m-1}(V_p\setminus V_{p+1})\ \cup V_m.
\]
For $j<p<m$, the difference $F_m-F_p$ is supported in a compact
subset of $V_{p+1}$. Hence $F_m=F_p$, $DF_m=DF_p$ and $J_m=J_p$
on $V_p\setminus V_{p+1}$, including the points of $\partial V_{p+1}$.
Applying \eqref{eq:layer-singular-value-bounds} on these sets and
on $V_m$, and then \eqref{eq:layer-support-choice}, gives
\[
 \begin{aligned}
 \int_{V_{j+1}}J_m\,dx
 &\le\sum_{p=j+1}^m(2+p)^{n/2}\LL^n(V_p)\\
 &\le\eps^2\sum_{p=j+1}^m2^{-p}\min\{1,\rho_{p-1}\}^n\le\eps^2\,2^{-j}\min\{1,\rho_j\}^n.
 \end{aligned}
\]
Here $\rho_{p-1}\le\rho_j$ for $p\ge j+1$. In particular, $j=0$
gives $\int_{V_1}J_m\,dx\le\eps^2$ for every $m\ge1$.
\end{proof}

\subsection{Affine approximation and chord-arc estimates}\label{subsec:parameter-affine-comparison}

We use an affine approximation at every scale to prove the lower
bound in \eqref{eq:realization-global-distances} for the maps $F_m$
of Proposition~\ref{prop:induction}. Combining this approximation
with the area estimate \eqref{eq:tail-area} gives the chord-arc
bound in \eqref{eq:realization-small-chordarc}.

\begin{lemma}\label{lem:parameter-affine-comparison}
Fix $m\ge1$, $x\in\R^n$ and $r>0$. If $r\ge\rho_m$, let
$j\in\{1,\ldots,m\}$ be the unique index with
$\rho_j\le r<\rho_{j-1}$. If $0<r<\rho_m$, put $j=m+1$.
Set
\[
 A=DF_{j-1}(x),\qquad s=\sqrt{w_{j-1}(x)},\qquad i=\min\{j,m\}.
\]
Then $s\ge1$ and
\begin{equation}\label{eq:affine-similarity-norm}
 \|A^TA-s^2I\|\le\eps^2,\qquad
 \bigl||Av|-s|v|\bigr|\le\eps^2|v|\quad(v\in\R^n).
\end{equation}
For every $y\in\overline B(x,r)$,
\begin{equation}\label{eq:current-layer-affine-derivative}
 \|DF_{j-1}(y)-A\|\le\eps,\qquad \|DF_i(y)-A\|\le C_n\eps,
\end{equation}
\begin{equation}\label{eq:parameter-affine-estimate}
 |F_m(y)-F_m(x)-A(y-x)|\le C_n\eps r.
\end{equation}
In particular, if $|y-x|=r$, then
\begin{equation}\label{eq:parameter-sphere-comparison}
 (s-C_n\eps)r\le |F_m(y)-F_m(x)|\le(s+C_n\eps)r.
\end{equation}
\end{lemma}

\begin{proof}
The first bound in \eqref{eq:affine-similarity-norm} follows from
\eqref{eq:layer-global-metric} at layer $j-1$, with $A^TA=I$ and
$s=1$ when $j=1$. For $v\ne0$,
\[
 \bigl||Av|-s|v|\bigr|
 =\frac{|\langle (A^TA-s^2I)v,v\rangle|}{|Av|+s|v|}
 \le\frac{\eps^2}{s}|v|\le\eps^2|v|.
\]
Since $r<\rho_{j-1}$, \eqref{eq:layer-derivative-modulus} gives
the first inequality in \eqref{eq:current-layer-affine-derivative}
when $j>1$. For $j=1$ it follows from the constancy of $DF_0$.
If $i=j$, the second inequality follows by adding the derivative
increment in \eqref{eq:layer-displacement-derivative}. If $j=m+1$,
then $i=j-1$ and the first inequality suffices.

Integrating $DF_i-A$ along the segment from $x$ to $y$ gives
\[
 |F_m(y)-F_m(x)-A(y-x)|
 \le C_n\eps |y-x|+2\|F_m-F_i\|_\infty.
\]
The last term vanishes if $i=m$. Otherwise $i=j<m$ and, by
\eqref{eq:tail-displacement} and \eqref{eq:layer-support-choice},
\[
 \|F_m-F_i\|_\infty
 \le\eps\,2^{-j}\ell_{\kappa_{j+1}}
 \le\eps\,2^{-j}\rho_j\le\eps r.
\]
This proves \eqref{eq:parameter-affine-estimate}. Combining it with
\eqref{eq:affine-similarity-norm} for $|y-x|=r$ gives
\eqref{eq:parameter-sphere-comparison}.
\end{proof}

\begin{corollary}\label{cor:embedding}
There exists $\eps_n\in(0,\min\{\eps_*,1/2\}]$, depending only on
$n$, such that for $0<\eps\le\eps_n$ all maps $F_m$ of
Proposition~\ref{prop:induction} are smooth proper embeddings
satisfying \eqref{eq:realization-global-distances} and
\eqref{eq:realization-common-exterior}.
\end{corollary}

\begin{proof}
The assertions are immediate for $m=0$. For $m\ge1$, choose
$\eps_n$ so small that $C_n\eps_n\le1/2$ in
\eqref{eq:parameter-sphere-comparison}. Given $x\ne y$, take
$r=|x-y|$. Since $s\ge1$, we obtain
\[
 |F_m(x)-F_m(y)|\ge\tfrac12|x-y|.
\]
Integrating the upper bound for $\|DF_m\|$ in
\eqref{eq:layer-singular-value-bounds} along $[x,y]$ gives the
other inequality in \eqref{eq:realization-global-distances}.
The lower bound implies injectivity and continuity of the inverse
on the image. It also implies properness, since
$|F_m(x)-F_m(0)|\ge|x|/2$. As $F_m$ is an immersion, it is a
smooth proper embedding.

By \eqref{eq:first-layer-compact-support} and
\eqref{eq:tail-displacement},
\[
 V_1\subset(-1/4,5/4)^n,\qquad
 \|F_m-F_0\|_\infty\le\eps\ell_{\kappa_1}<1/4.
\]
Thus both $F_m(V_1)$ and $F_0(V_1)$ lie in
$(-1/2,3/2)^n\times(-1/4,1/4)\subset\mathcal K_n$.
Since $F_m=F_0$ off $V_1$, their images agree outside
$\mathcal K_n$, as asserted in \eqref{eq:realization-common-exterior}.
\end{proof}

From now on we take $0<\eps\le\eps_n$, decreasing $\eps_n$ as needed
by amounts depending only on $n$. Fix $m\ge1$. Let $\nu_m$ be the
unit normal to $\Gamma_m$ determined by the ordered columns of
$DF_m$, and write $\sigma_m=\HH^n|_{\Gamma_m}$.

To apply Lemma~\ref{lem:parameter-affine-comparison} to a surface
ball centered at $p=F_m(x)$ of radius $R>0$, put
\begin{equation}\label{eq:ambient-preimage-radius}
 r=\max\{|y-x|:F_m(y)\in\overline B(p,R)\}.
\end{equation}
The maximum exists by properness and is positive by continuity.

\begin{lemma}\label{lem:ambient}
Let $j,A,s$ be as in Lemma~\ref{lem:parameter-affine-comparison}
at $(x,r)$, and let $N_A$ be the unit normal determined by the
ordered columns of $A$. Then
\begin{equation}\label{eq:ambient-parameter-radius-comparison}
 (s-C_n\eps)r\le R\le(s+C_n\eps)r,
\end{equation}
\begin{equation}\label{eq:ambient-ball-preimage-inclusions}
 B(x,r/2)\subset F_m^{-1}(B(p,R))\subset\overline B(x,r),
\end{equation}
and
\begin{equation}\label{eq:ambient-reference-plane-height}
 |\langle F_m(y)-p,N_A\rangle|\le C_n\eps r
 \qquad(|y-x|\le r).
\end{equation}
Put $U=V_{j+1}$ if $j<m$ and $U=\varnothing$ otherwise.
For every $y\in\overline B(x,r)\setminus U$,
\begin{equation}\label{eq:normal-reference-comparison}
 \|DF_m(y)-A\|\le C_n\eps,\qquad
 |\nu_m(F_m(y))-N_A|\le C_n\eps/s.
\end{equation}
Moreover,
\begin{equation}\label{eq:exception-area}
 \sigma_m(F_m(U))\le\eps^2r^n,\qquad
 \sigma_m(B_{\Gamma_m}(p,R))\ge c_nr^n.
\end{equation}
\end{lemma}

\begin{proof}
Choose $y_*$ attaining the maximum in
\eqref{eq:ambient-preimage-radius}. If $F_m(y_*)\in B(p,R)$,
then for all sufficiently small $h>0$ the point
$x+(1+h)(y_*-x)$ would also map into $B(p,R)$, contradicting
maximality. Thus $|F_m(y_*)-p|=R$, and
\eqref{eq:parameter-sphere-comparison} at $y_*$ gives
\eqref{eq:ambient-parameter-radius-comparison}.

For $|y-x|\le r/2$, \eqref{eq:parameter-affine-estimate} and
\eqref{eq:affine-similarity-norm} give
\[
 |F_m(y)-p|\le\frac{s+\eps^2}{2}r+C_n\eps r<R,
\]
where the last inequality follows from
\eqref{eq:ambient-parameter-radius-comparison} and $s\ge1$ for
sufficiently small $\eps_n$. The outer inclusion in
\eqref{eq:ambient-ball-preimage-inclusions} follows from the
definition of $r$. Since $A(y-x)$ is orthogonal to $N_A$,
\eqref{eq:parameter-affine-estimate} also gives
\eqref{eq:ambient-reference-plane-height}.

If $j<m$, the nested supports in \eqref{eq:nested-supports} and
part~\textup{(i)} of Proposition~\ref{prop:induction} imply that
$F_m-F_j$ is supported in a compact subset of $V_{j+1}$.
Thus $DF_m=DF_j$ off $U$, including on $\partial U$. If $j\ge m$,
then $i=m$ in Lemma~\ref{lem:parameter-affine-comparison}.
In both cases, \eqref{eq:current-layer-affine-derivative} gives
$\|DF_m(y)-A\|\le C_n\eps$ on $\overline B(x,r)\setminus U$.

For a matrix $B$ with columns $B_1,\ldots,B_n$ in $\R^{n+1}$, write
$\mathcal W(B)=\star(B_1\wedge\cdots\wedge B_n)$, where $\star$
is the Euclidean Hodge star. By \eqref{eq:affine-similarity-norm},
all singular values of $A/s$ lie in $[1/2,2]$. Hence
$|\mathcal W(A/s)|\ge2^{-n}$ and, on the same set,
$\|DF_m(y)/s\|\le3$ for sufficiently small $\eps_n$.
Changing one column at a time and using multilinearity, we obtain
\[
 |\mathcal W(DF_m(y)/s)-\mathcal W(A/s)|
 \le C_n\frac{\|DF_m(y)-A\|}{s}.
\]
For nonzero vectors $u,v$ we have
\[
 \left|\frac{u}{|u|}-\frac{v}{|v|}\right|
 \le\frac{2|u-v|}{|v|}.
\]
Applying this inequality with
$u=\mathcal W(DF_m(y)/s)$ and $v=\mathcal W(A/s)$ gives the normal
estimate in \eqref{eq:normal-reference-comparison}.

If $j<m$, the area formula, \eqref{eq:tail-area} and $\rho_j\le r$
give
\[
 \sigma_m(F_m(U))=\int_{V_{j+1}}J_m\,dy
 \le\eps^2\,2^{-j}\rho_j^n\le\eps^2r^n.
\]
For $j\ge m$ the set $U$ is empty. Finally,
\eqref{eq:ambient-ball-preimage-inclusions} and
\eqref{eq:layer-singular-value-bounds} yield
\[
 \sigma_m(B_{\Gamma_m}(p,R))
 \ge\int_{B(x,r/2)}J_m\,dy
 \ge(1-\eps^2)^{n/2}\LL^n(B(x,r/2))\ge c_nr^n.
\]
This proves \eqref{eq:exception-area}.
\end{proof}

\begin{proof}[Proof of parts \textup{(i)--(iii)} of Proposition~\ref{prop:geometric-realization}]
Take the maps constructed in Proposition~\ref{prop:induction}.
For $m=0$ all three assertions hold for the standard inclusion.
Let $m\ge1$. Corollary~\ref{cor:embedding} gives \textup{(i)}.
Since $E_{\kappa_m}\subset E_{\kappa_j}$ for $1\le j\le m$,
all the cutoffs $\theta_1,\ldots,\theta_m$ equal one on
$E_{\kappa_m}$. Thus $w_m=1+m\eps^2$ there, and
\eqref{eq:layer-global-metric} gives \textup{(ii)}.

For \textup{(iii)}, fix $p=F_m(x)$ and $R>0$ and use the notation
of Lemma~\ref{lem:ambient}. By \eqref{eq:exception-area},
\[
 \frac{\sigma_m(B_{\Gamma_m}(p,R)\cap F_m(U))}
      {\sigma_m(B_{\Gamma_m}(p,R))}
 \le C_n\eps^2.
\]
On this intersection $|\nu_m-N_A|\le2$. On the rest of the surface
ball we use \eqref{eq:ambient-ball-preimage-inclusions} and
\eqref{eq:normal-reference-comparison}. It follows that
\[
 |\bar\nu_{p,R}-N_A|
 \le\fint_{B_{\Gamma_m}(p,R)}|\nu_m-N_A|\,d\sigma_m
 \le C_n\frac{\eps}{s}+2C_n\eps^2\le C_n\eps.
\]
Consequently,
\begin{equation}\label{eq:ambient-normal-oscillation}
 \fint_{B_{\Gamma_m}(p,R)}|\nu_m-\bar\nu_{p,R}|\,d\sigma_m
 \le2\fint_{B_{\Gamma_m}(p,R)}|\nu_m-N_A|\,d\sigma_m
 \le C_n\eps.
\end{equation}
By \eqref{eq:ambient-parameter-radius-comparison}, $r\le2R$.
For $z\in B_{\Gamma_m}(p,R)$, the height estimate
\eqref{eq:ambient-reference-plane-height} therefore gives
\begin{equation}\label{eq:ambient-mean-normal-flatness}
 \begin{aligned}
 |\langle z-p,\bar\nu_{p,R}\rangle|
 &\le|\langle z-p,N_A\rangle|
       +|z-p|\,|\bar\nu_{p,R}-N_A|\\
 &\le C_n\eps r+C_n\eps R\le C_n\eps R.
 \end{aligned}
\end{equation}
Together, \eqref{eq:ambient-normal-oscillation} and
\eqref{eq:ambient-mean-normal-flatness} prove
\eqref{eq:realization-small-chordarc} uniformly in $m$.
\end{proof}

\Needspace{8\baselineskip}
\subsection{Uniform quasisymmetry}\label{subsec:uniform-quasisymmetry}

\begin{proof}[Proof of part \textup{(iv)} of Proposition~\ref{prop:geometric-realization}]
The assertion holds for $m=0$ since $F_0$ is an isometry and
$\eta_n(t)\ge t$ for $t\ge0$. Fix $m\ge1$ and $x,z\in\R^n$ with
$r=|z-x|>0$. For every $y\in\overline B(x,r)$ we use the same
affine approximation at $(x,r)$ for both $y$ and $z$. By
\eqref{eq:affine-similarity-norm},
\eqref{eq:parameter-affine-estimate} and
\eqref{eq:parameter-sphere-comparison},
\begin{equation}\label{eq:weak-quasisymmetry}
 \frac{|F_m(y)-F_m(x)|}{|F_m(z)-F_m(x)|}
 \le\frac{s+C_n\eps}{s-C_n\eps}\le2.
\end{equation}
When $|y-x|=r/2$, the same estimates give
\[
 \frac{s/2-C_n\eps}{s+C_n\eps}
 \le\frac{|F_m(y)-F_m(x)|}{|F_m(z)-F_m(x)|}
 \le\frac{s/2+C_n\eps}{s-C_n\eps}.
\]
Choose $\eps_n$ so small that $C_n\eps_n\le1/10$ in both
comparisons. Since $s\ge1$, this justifies the last inequality
in \eqref{eq:weak-quasisymmetry}. For $|y-x|=r/2$ the lower bound
is at least $4/11>1/3$ and the upper bound is at most $2/3$. Thus
\begin{equation}\label{eq:dyadic-radius-ratio}
 \frac13\le\frac{|F_m(y)-F_m(x)|}{|F_m(z)-F_m(x)|}
 \le\frac23.
\end{equation}
Now take distinct $x,y,z$ and put $t=|y-x|/|z-x|$. If $0<t\le1$,
choose an integer $a\ge0$ such that $2^{-a-1}<t\le2^{-a}$.
Set $z_i=x+2^{-i}(z-x)$ for $0\le i\le a$. Apply
\eqref{eq:weak-quasisymmetry} to $y,z_a$ and the upper bound in
\eqref{eq:dyadic-radius-ratio} to each successive pair $z_i,z_{i-1}$.
This gives
\[
 \frac{|F_m(y)-F_m(x)|}{|F_m(z)-F_m(x)|}
 \le2\left(\frac23\right)^a\le3t^{\log_2(3/2)}.
\]
If $t>1$, choose an integer $a\ge0$ such that $2^a\le t<2^{a+1}$
and set $z_i=x+2^i(z-x)$ for $0\le i\le a+1$. The lower bound
in \eqref{eq:dyadic-radius-ratio} shows that each doubling of the
radius increases the image distance from $F_m(x)$ by at most a
factor of three. Applying \eqref{eq:weak-quasisymmetry} to $y,z_{a+1}$
and iterating this bound yields
\[
 \frac{|F_m(y)-F_m(x)|}{|F_m(z)-F_m(x)|}
 \le2\cdot3^{a+1}\le6t^{\log_2 3}.
\]
Taking $C_n\ge6$ large enough to satisfy part~\textup{(iii)} as well,
we obtain \eqref{eq:realization-quasisymmetry}.
\end{proof}

\section{Detours and failure of uniform bi-Lipschitz bounds}\label{sec:controlled-detours}

In this section we prove Theorem~\ref{thm:main-obstruction}.
For part~\textup{(i)}, we adapt the planar detour argument of
Bishop~\cite[Lemma~2.2]{Bishop07} to dimension $n$. Given a
bi-Lipschitz homeomorphism $f:\Gamma_m\to\R^n$ with a prescribed
bound on its bi-Lipschitz constant, we construct a short polygonal
path $\alpha$ in $\R^n$ such that
$\beta=(f\circ F_m)^{-1}\circ\alpha$ stays in $E_{\kappa_m}$.
We estimate the length of $f^{-1}\circ\alpha=F_m\circ\beta$
from below using \eqref{eq:realization-retained-metric} along
$\beta$ and from above using the Lipschitz bound for $f^{-1}$.
This gives the lower bound in \eqref{eq:main-sharp-growth}.
For part~\textup{(ii)}, we insert
a fixed smooth graph away from the corrugations to make both
geometric constants in \eqref{eq:exact-common-chordarc-constant}
independent of $m$.

\Needspace{8\baselineskip}
\subsection{Grid estimates for the path construction}\label{subsec:grid-scale-comparison}

For each parent cube $Q$ we choose an intermediate cube $Q^*$
between $Q'$ and $Q$. The image of its boundary will provide
endpoints for the portions of the path replaced at generation $k$.

\begin{lemma}\label{lem:aligned-inner-cube}
Let $k\ge1$, let $Q\in\mathcal Q_{k-1}$ have side length
$L=\ell_{k-1}$, and let $Q'$ be as in \eqref{eq:central-cube}.
Let $Q^*$ be the closed cube concentric with $Q$, with faces
parallel to those of $Q$ and half-side length $2L/7$. Then
\[
 Q'\subset\operatorname{int}Q^*,\qquad \partial Q^*\subset Y_k,
\]
and
\begin{equation}\label{eq:inner-cube-clearance}
 \dist(Q',\partial Q^*)=\dist(Q^*,\partial Q)=\frac{3L}{14}.
\end{equation}
\end{lemma}

\begin{proof}
Since $L/\ell_k=7M_kN_k$ is even, the center of $Q$ is a vertex
of the fine grid. Also, $2L/7=2M_kN_k\ell_k$, so each face of
$Q^*$ is a union of fine grid faces. Lemma~\ref{lem:retained-boundaries}
gives $\partial Q^*\subset Y_k$. The half-side lengths of $Q'$,
$Q^*$ and $Q$ are $L/14$, $2L/7$ and $L/2$, respectively, which
gives the inclusion and \eqref{eq:inner-cube-clearance}.
\end{proof}

For the initial path we need a cube in $E_k$ whose center and entire
boundary belong to $Y_k$.

\begin{lemma}\label{lem:corner-grid-cells}
For every $k\ge1$, the cube $[0,2\ell_k]^n$ is the union of exactly $2^n$
retained cubes of generation $k$. In particular,
\begin{equation}\label{eq:corner-grid-boundaries}
 (\ell_k,\ldots,\ell_k)\in Y_k,
 \qquad
 \partial[0,2\ell_k]^n\subset Y_k.
\end{equation}
If $v=(\ell_k,\ldots,\ell_k)$ and $y\in\partial[0,2\ell_k]^n$, then
\begin{equation}\label{eq:corner-endpoint-distance}
 \ell_k\le|v-y|\le\sqrt n\,\ell_k.
\end{equation}
\end{lemma}

\begin{proof}
At every subdivision the corner cube containing the origin lies outside the
central region of its parent and is retained. Induction gives
$[0,\ell_{k-1}]^n\in\mathcal Q_{k-1}$. When this parent is subdivided at
generation $k$, the bound $\ell_{k-1}/\ell_k\ge42$ gives
\[
 2\ell_k\le\frac{\ell_{k-1}}{21}
 <\frac{3\ell_{k-1}}{7}.
\]
Thus $[0,2\ell_k]^n$ is disjoint from the central cube $Q'$ of this parent.
The $2^n$ fine cubes
\[
 \prod_{i=1}^{n}[r_i\ell_k,(r_i+1)\ell_k],
 \qquad(r_1,\ldots,r_n)\in\{0,1\}^n,
\]
are all retained. Their common vertex $v$ and the outer boundary of their
union belong to $Y_k$, proving \eqref{eq:corner-grid-boundaries}.
Finally, for $y\in\partial[0,2\ell_k]^n$, every coordinate of $y-v$ has
absolute value at most $\ell_k$, and at least one has absolute value exactly
$\ell_k$. This yields \eqref{eq:corner-endpoint-distance}.
\end{proof}

We next estimate distances under the maps $F_m$ constructed in
Proposition~\ref{prop:induction}. On each $Q\in\mathcal Q_{k-1}$,
the layers with $\kappa_j<k$ have $\theta_j=1$ throughout $Q$.
The remaining layers together move each point by at most
$\eps\ell_k$. For $x,y\in Q$ with $|x-y|\ge\ell_k$, these layers
therefore change the distance between the images of $x$ and $y$
by at most $2\eps|x-y|$.

\begin{lemma}\label{lem:grid-scale-comparison}
Fix $m\ge1$, $k\ge1$ and $Q\in\mathcal Q_{k-1}$. For
$0<\eps\le\eps_n$, with $\eps_n$ sufficiently small depending
only on $n$, set
\begin{equation}\label{eq:grid-scale-factor}
 j_*=\#\{j\in\{1,\ldots,m\}:\kappa_j<k\},
 \qquad S_{m,k}=\sqrt{1+j_*\eps^2}.
\end{equation}
Then, for all $x,y\in Q$,
\begin{equation}\label{eq:grid-metric-comparison}
 \bigl||F_m(x)-F_m(y)|-S_{m,k}|x-y|\bigr|
 \le C_n\eps|x-y|+2\eps\ell_k.
\end{equation}
If $f:\Gamma_m\to\R^n$ is an $H$-bi-Lipschitz homeomorphism with $H\ge1$ and
$h=f\circ F_m$, then
\begin{equation}\label{eq:grid-composed-upper}
 |h(x)-h(y)|
 \le4H S_{m,k}(|x-y|+\ell_k)
 \qquad(x,y\in Q),
\end{equation}
and
\begin{equation}\label{eq:grid-composed-lower}
 |h(x)-h(y)|
 \ge\frac{S_{m,k}}{4H}|x-y|
 \qquad(x,y\in Q,\ |x-y|\ge\ell_k).
\end{equation}
\end{lemma}

\begin{proof}
If $j_*>0$, then $Q\subset E_{k-1}\subset E_{\kappa_j}$ for $1\le j\le j_*$, so
$w_{j_*}=S_{m,k}^2$ on $Q$. Moreover,
\[
 \operatorname{diam}Q
 =\sqrt n\,\ell_{k-1}
 \le\sqrt n\,\ell_{\kappa_{j_*}}
 <\rho_{j_*-1}.
\]
For $j_*>1$, \eqref{eq:layer-derivative-modulus} bounds the
oscillation of $DF_{j_*-1}$ on $Q$ by $\eps$. For $j_*=1$, $DF_0$
is constant. Adding the derivative increment at both endpoints
using \eqref{eq:layer-displacement-derivative}, we get
\[
 \sup_{x,y\in Q}\|DF_{j_*}(x)-DF_{j_*}(y)\|\le C_n\eps.
\]
Integration along $[x,y]\subset Q$ therefore gives
\[
 |F_{j_*}(y)-F_{j_*}(x)-DF_{j_*}(x)(y-x)|\le C_n\eps|y-x|.
\]
By \eqref{eq:layer-global-metric} and $w_{j_*}=S_{m,k}^2\ge1$ on $Q$,
\[
 \bigl||DF_{j_*}(x)\xi|-S_{m,k}|\xi|\bigr|\le\eps^2|\xi|
 \qquad(\xi\in\R^n).
\]
Combining the last two inequalities yields
\begin{equation}\label{eq:grid-completed-layers-comparison}
 \bigl||F_{j_*}(x)-F_{j_*}(y)|-S_{m,k}|x-y|\bigr|
 \le C_n\eps|x-y|.
\end{equation}
For $j_*=0$, the map $F_{j_*}=F_0$ is a linear isometric embedding, and
\eqref{eq:grid-completed-layers-comparison} holds as well.

If $j_*<m$, the definition of $j_*$ gives $\kappa_{j_*+1}\ge k$, and
\eqref{eq:tail-displacement} implies
\[
 \|F_m-F_{j_*}\|_\infty
 \le\eps\,2^{-j_*}\ell_{\kappa_{j_*+1}}
 \le\eps\ell_k.
\]
When $j_*=m$, the tail term vanishes. Applying this estimate at both endpoints
and using \eqref{eq:grid-completed-layers-comparison} proves
\eqref{eq:grid-metric-comparison}.

Since $S_{m,k}\ge1$, equation \eqref{eq:grid-metric-comparison} implies, for
$\eps_n$ sufficiently small,
\[
 |F_m(x)-F_m(y)|
 \le4S_{m,k}(|x-y|+\ell_k).
\]
If $|x-y|\ge\ell_k$, the additive error can also be absorbed into the
distance term, giving
\[
 |F_m(x)-F_m(y)|
 \ge(S_{m,k}-C_n\eps-2\eps)|x-y|
 \ge\frac14S_{m,k}|x-y|.
\]
The bi-Lipschitz bounds for $f$ now yield \eqref{eq:grid-composed-upper} and
\eqref{eq:grid-composed-lower}.
\end{proof}

We fix $\eps_n\le 1/2$ small enough for both
Proposition~\ref{prop:geometric-realization} and
Lemma~\ref{lem:grid-scale-comparison}. This choice depends only
on $n$ and is independent of the initial generation $k_0$.

\Needspace{8\baselineskip}
\subsection{A single-generation detour}\label{subsec:detour-hypotheses}

Let $h:\R^n\to\R^n$ be a homeomorphism and fix $0<c\le C$.
We give a detour construction that requires a lower bound on
image distances only for pairs separated by at least one mesh size.

At generation $k\ge1$, suppose that there exists $S_k>0$ such that
for every $Q\in\mathcal Q_{k-1}$ and all $x,y\in Q$,
\begin{equation}\label{eq:detour-coarse-upper}
 |h(x)-h(y)|\le CS_k\bigl(|x-y|+\ell_k\bigr),
\end{equation}
and, whenever $|x-y|\ge\ell_k$,
\begin{equation}\label{eq:detour-coarse-lower}
 |h(x)-h(y)|\ge cS_k|x-y|.
\end{equation}
The constants $c$ and $C$ are independent of $k$, but $S_k$ may vary with $k$.

\begin{definition}\label{def:usable-polyline}
A finite polygonal path $\alpha$ is admissible at generation $k$
if its image lies in $h(E_k)$ and all its vertices, including
its endpoints, belong to $h(Y_k)$. We use the same symbol for a
path and its image. Self-intersections are allowed, and
$\len(\alpha)$ is the sum of the lengths of its successive edges,
counted with multiplicity.
\end{definition}

\begin{lemma}\label{lem:controlled-detour}
There exist an integer $k_*\ge1$ and a constant $C_*>0$, depending
only on $n,c,C$, with the following property. If $k\ge k_*$ and
$h$ satisfies \eqref{eq:detour-coarse-upper} and
\eqref{eq:detour-coarse-lower} on each $Q\in\mathcal Q_{k-1}$, then
every admissible polygonal path $\alpha$ at generation $k-1$ can be
replaced by an admissible polygonal path $\widetilde\alpha$ at
generation $k$ with the same endpoints and
\begin{equation}\label{eq:single-generation-detour}
 \len(\widetilde\alpha)
 \le\left[1+C_*\left(M_k^{-2}+N_k^{-(n+1)}\right)\right]
       \len(\alpha).
\end{equation}
The path $\widetilde\alpha$ is obtained by replacing finitely many
subsegments of $\alpha$ with pairwise disjoint interiors in the
path parameter. For each such subsegment $I$, there is a cube
$Q\in\mathcal Q_{k-1}$ such that both $I$ and its replacement lie
in $h(\operatorname{int}Q)$.
\end{lemma}

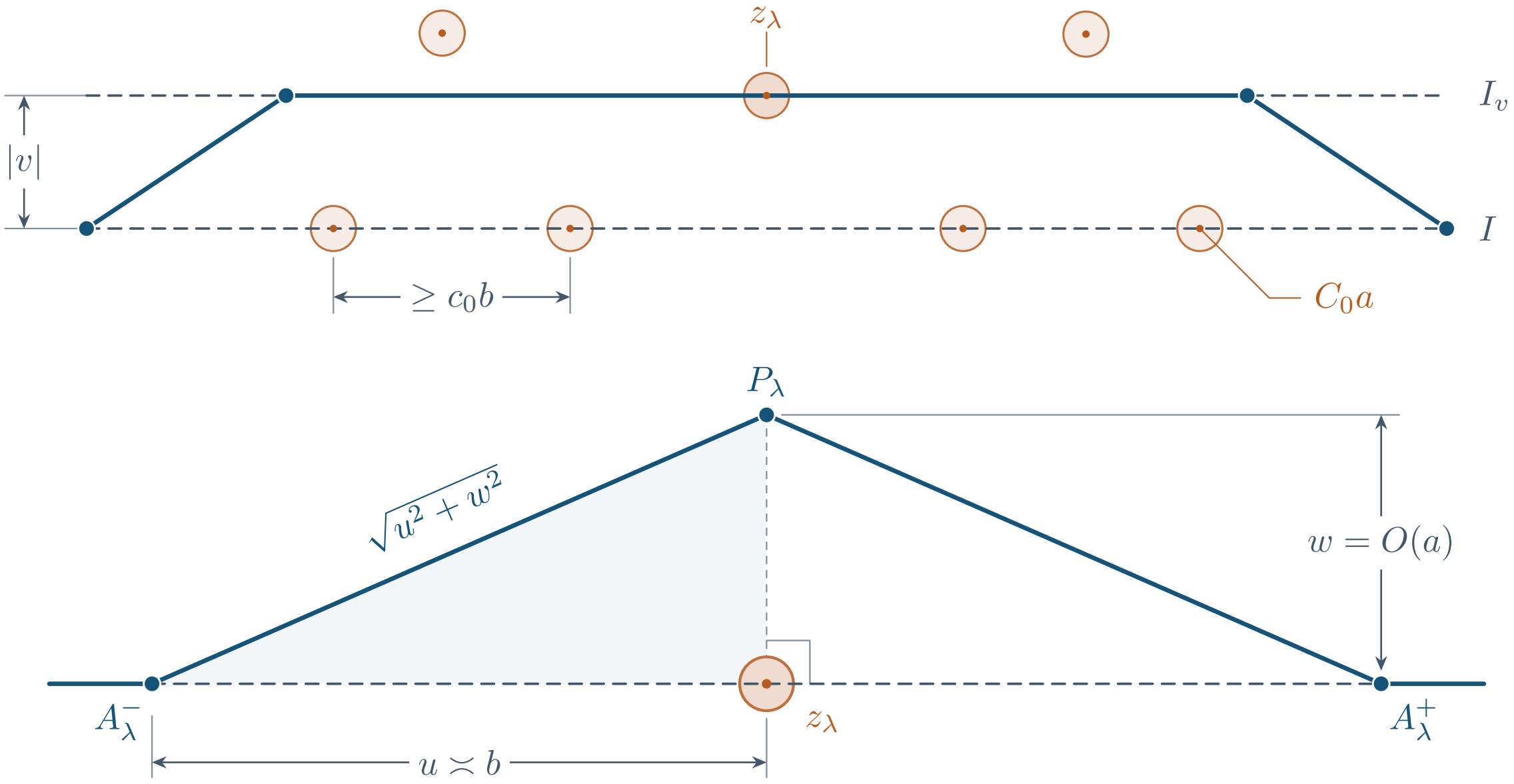
\begin{figure}[!htb]
\centering
\begin{tikzpicture}[
  x=1cm,y=1cm,font=\small, line cap=round,line join=round,
  route/.style={draw=PathInk,line width=1.25pt},
  original/.style={draw=GuideInk,line width=.7pt,dash pattern=on 3.6pt off 2.6pt},
  guide/.style={draw=GuideInk!66,line width=.43pt},
  projection/.style={guide,dash pattern=on 2pt off 2pt},
  size/.style={draw=GuideInk,line width=.5pt,
     {Stealth[length=4.1pt,width=3.4pt]}-{Stealth[length=4.1pt,width=3.4pt]}},
  obstacle/.style={fill=BallInk!12,draw=BallInk!88,line width=.58pt},
  point/.style={circle,fill=PathInk,draw=white,inner sep=0pt,minimum size=4.7pt,line width=.55pt},
  measure/.style={fill=white,text=GuideInk,inner sep=2.5pt},
  vertexlabel/.style={text=PathInk,inner sep=2pt}
]
\coordinate (L) at (1.05,0);
\coordinate (R) at (14.55,0);
\coordinate (T) at (3.03,1.32);
\coordinate (S) at (12.57,1.32);
\draw[guide] (.24,0)--(L) (.24,1.32)--(1.05,1.32);
\draw[size] (.43,0)--(.43,1.32) node[midway,measure] {$|v|$};
\foreach \x/\y in {3.5/0,5.85/0,9.75/0,12.1/0,4.58/1.94,10.97/1.93} {
  \draw[obstacle] (\x,\y) circle[radius=.224];
}
\draw[obstacle,fill=BallInk!22] (7.8,1.32) circle[radius=.224];
\draw[original] (L)--(R) node[right=5pt,text=GuideInk] {$I$};
\draw[original] (1.05,1.32)--(14.55,1.32) node[right=5pt,text=GuideInk] {$I_v$};
\draw[route] (L)--(T)--(S)--(R);
\foreach \v in {L,T,S,R} \node[point] at (\v) {};
\foreach \x/\y in {3.5/0,5.85/0,9.75/0,12.1/0,4.58/1.94,10.97/1.93,7.8/1.32}
  \fill[BallInk] (\x,\y) circle[radius=1.05pt];
\draw[BallInk,thin] (7.8,1.61)--(7.8,1.95);
\node[above,text=BallInk,inner sep=1pt] at (7.8,1.95) {$z_\lambda$};
\foreach \x in {3.5,5.85} \draw[guide] (\x,-.29)--(\x,-.84);
\draw[size] (3.5,-.68)--(5.85,-.68) node[midway,measure] {$\ge c_0 b$};
\draw[BallInk,thin] (12.10,0)--(12.26,-.16)--(12.79,-.69)--(13.1,-.69)
     node[anchor=west,text=BallInk] {$C_0 a$};
\begin{scope}[yshift=-4.52cm]
 \coordinate (A) at (1.7,0);
 \coordinate (B) at (13.9,0);
 \coordinate (P) at (7.8,2.67);
 \coordinate (Z) at (7.8,0);
 \fill[PathInk!5] (A)--(P)--(Z)--cycle;
 \draw[projection] (P)--(Z);
 \draw[guide] (7.80,.43)--(8.23,.43)--(8.23,0);
 \draw[obstacle,fill=BallInk!22,line width=.8pt] (Z) circle[radius=.267];
 \draw[original] (A)--(B);
 \draw[route] (.68,0)--(A)--(P)--(B)--(14.92,0);
 \path (A)--(P) node[pos=.49,sloped,above=4pt,text=PathInk]
       {$\sqrt{u^2+w^2}$};
 \foreach \v in {A,B,P} \node[point] at (\v) {};
 \node[vertexlabel,above=3pt] at (P) {$P_\lambda$};
 \node[vertexlabel,below left=2pt and 0pt] at (A) {$A_\lambda^-$};
 \node[vertexlabel,below right=2pt and 0pt] at (B) {$A_\lambda^+$};
 \fill[BallInk] (Z) circle[radius=1.35pt];
 \node[below right=4pt and 7pt,text=BallInk] at (Z) {$z_\lambda$};
 \draw[guide] (1.7,-.32)--(1.7,-.93) (7.8,-.345)--(7.8,-.93);
 \draw[size] (1.7,-.78)--(7.8,-.78) node[midway,measure] {$u\asymp b$};
 \draw[guide] (7.95,2.67)--(14.08,2.67);
 \draw[size] (13.9,.13)--(13.9,2.67) node[midway,measure] {$w=O(a)$};
\end{scope}
\end{tikzpicture}
\caption{Above, the segment $I$ meets four obstacle balls. Its translate
$I_v$ meets only the ball centered at $z_\lambda$. Below, two edges
with vertices $A_\lambda^-,P_\lambda,A_\lambda^+\in h(Y_k)$ avoid
this ball. The drawing shows the special case $z_\lambda\in I_v$.
The first edge contributes an excess length of
$\sqrt{u^2+w^2}-u\le w^2/(2u)$. The diagrams are not to scale.}\label{fig:detour}
\end{figure}

To see the origin of the exponent $n+1$, normalize lengths by
$S_k\ell_{k-1}$ and put $b=1/(7M_k)$ and $a=b/N_k$.
In each parent cube the images of the holes lie in balls of
radius $O(a)$ whose centers are separated by at least a constant
times $b$. Averaging over transverse translations of size at most
$b$ bounds the number of balls met by a suitable translate.
A detour with transverse displacement $O(a)$ over an axial distance
comparable to $b$ costs $O(a^2/b)$ in excess length
(Figure~\ref{fig:detour}). Up to constants depending only on $n,c,C$,
the two estimates give
\[
 \underbrace{\frac1b\left(\frac ab\right)^{n-1}}_{\text{number of hits}}
 \quad\cdot\quad \underbrace{\frac{a^2}{b}}_{\text{excess per hit}}
 =\left(\frac ab\right)^{n+1}=N_k^{-(n+1)}.
\]
Connecting the translated segment to the original endpoints costs
$O(b^2)=O(M_k^{-2})$. For $n=2$ the term $N_k^{-(n+1)}$ reduces to
the cubic term in Bishop's planar estimate~\cite[Lemma~2.2]{Bishop07}.

\begin{proof}
In this proof $K$ denotes a constant depending only on $n,c,C$ and may vary from line to line.

\proofstage{Localization and normalization}
Write $L=\ell_{k-1}$. Since $Y_{k-1}\subset Y_k$, a constant path
is already admissible at generation $k$. We treat the nondegenerate
edges separately, counting each traversal with its multiplicity.

For each $Q\in\mathcal Q_{k-1}$, take $Q^*$ as in
Lemma~\ref{lem:aligned-inner-cube}. On each edge of $\alpha$,
select the components of its intersection with
$h(\operatorname{int}Q^*)$ that meet $h(Q')$. Let $I$ be the
closure of one such component and write $\operatorname{end}(I)$
for the set of its two endpoints.

Every original vertex lies in $h(Y_{k-1})$, which is disjoint
from $h(Q^*)$ since $Q^*\subset\operatorname{int}Q$. Thus
$I\subset h(Q^*)$ and
$\operatorname{end}(I)\subset h(\partial Q^*)\subset h(Y_k)$.
By \eqref{eq:inner-cube-clearance}, the two relevant separations in
the parameter domain are $3L/14>\ell_k$. Applying
\eqref{eq:detour-coarse-lower} gives
\begin{equation}\label{eq:processing-interval-clearance}
 \dist\bigl(I,h(\partial Q)\bigr)\ge\frac{3c}{14}S_kL,\qquad
 \dist\bigl(\operatorname{end}(I),h(Q')\bigr)\ge\frac{3c}{14}S_kL.
\end{equation}
Since $I$ meets $h(Q')$, its length is at least the distance
from either endpoint to $h(Q')$. This observation and
\eqref{eq:detour-coarse-upper} give the bounds
\begin{equation}\label{eq:processing-interval-length}
 \frac c6S_kL\le |I|\le C(\sqrt n+1)S_kL.
\end{equation}
The selected components have disjoint interiors along each edge,
since the images of the interiors of distinct parent cubes are
disjoint. Their total length, counted in the path parameter, is at
most $\len(\alpha)$. The lower bound in
\eqref{eq:processing-interval-length} therefore implies that only
finitely many intervals are selected.

Each new hole lies in the corresponding $Q'$. The part of the
original path outside the selected intervals thus avoids the
images of all new holes and will be left unchanged.

Fix one selected interval $I$. Translate and rotate the target space, and
rescale it by $(S_kL)^{-1}$, so that
\[
 I=[0,l]\times\{0\}\subset\R\times\R^{n-1},
 \qquad
 b=\frac1{7M_k},\qquad
 a=\frac{b}{N_k}=\frac{\ell_k}{L}.
\]
We continue to denote the normalized homeomorphism by $h$. Set
\[
 c_0=\min\{c,1\},\qquad
 C_0=\max\{1,C(\sqrt n+1)\},\qquad
 d=\frac{c_0}{120},\qquad
 \tau=\frac{c_0}{40}.
\]
Estimates~\eqref{eq:processing-interval-clearance}--\eqref{eq:processing-interval-length}
become
\begin{equation}\label{eq:normalized-interval-clearance}
 \begin{gathered}
 20d\le l\le C_0,\qquad
 \dist\bigl(I,h(\partial Q)\bigr)\ge20d,\\
 \dist\bigl(\operatorname{end}(I),h(Q')\bigr)\ge20d.
 \end{gathered}
\end{equation}
Since $h$ is a homeomorphism, the boundary of $h(\operatorname{int}Q)$ is
$h(\partial Q)$. Thus the open $20d$-neighborhood of $I$ is contained in
$h(\operatorname{int}Q)$.

By \eqref{eq:detour-coarse-upper}, the image of every cube in the full fine
subdivision of $Q$ has diameter at most $C_0a$. This applies both to
retained cubes and to the central cubes whose interiors are removed. Denote
the open holes removed from $Q$ at this generation by $H_\lambda\subset Q'$,
and let $z_\lambda$ be the image of the center of $H_\lambda$, where
$\lambda$ ranges over a finite index set.
Equations~\eqref{eq:hole-separation} and \eqref{eq:detour-coarse-lower} give
\[
 h(\overline{H_\lambda})
 \subset\overline B(z_\lambda,C_0a),
 \qquad
 |z_\lambda-z_\mu|\ge c_0b\quad(\lambda\ne\mu).
\]

By Lemma~\ref{lem:retained-boundaries}, $Y_k$ contains every face
of the full fine grid in $Q$. Hence any segment of length greater
than $C_0a$ in $h(\operatorname{int}Q)$ meets $h(Y_k)$. Otherwise,
its preimage would be connected and disjoint from all fine grid
faces, hence contained in the interior of a single fine cube.
This would contradict the diameter bound for the image of that
cube. Similarly, for each $w\in h(Q)$, a fine cube containing
$h^{-1}(w)$ has a boundary point whose image $P\in h(Y_k)$ satisfies
\begin{equation}\label{eq:grid-point-proximity}
 |P-w|\le C_0a.
\end{equation}
Since $b\to0$ and $a/b=N_k^{-1}\to0$, we may choose $k_*$ in terms of
$n,c,C$ alone so that, for every $k\ge k_*$,
\begin{equation}\label{eq:detour-scale-smallness}
 (2+c_0)b<d,\qquad
 1000C_0a\le\tau b.
\end{equation}
\proofstage{Choice of a transverse translation}
We choose a parallel translate of $I$ by averaging over the
$(n-1)$ transverse coordinates.
\step{Claim 1.}There exists $v\in B^{n-1}(0,b)$ such that
$I_v=[0,l]\times\{v\}$ meets at most $Kb^{-1}(a/b)^{n-1}$ of the balls
$\overline B(z_\lambda,C_0a)$.

We first restrict attention to the centers within distance $2b$ of $I$. Set
\[
 \mathcal J_0
 =\{\lambda:\dist(z_\lambda,I)\le2b\}.
\]
The open balls of radius $c_0b/3$ centered at these points are pairwise
disjoint and lie in the $(2+c_0/3)b$-neighborhood of $I$. Comparing volumes
and using $l\le C_0$, we obtain
\begin{equation}\label{eq:candidate-hole-count}
 \#\mathcal J_0
 \le K\frac{lb^{n-1}+b^n}{b^n}
 \le\frac Kb.
\end{equation}
Write $z_\lambda=(t_\lambda,z_\lambda')$. By
\eqref{eq:normalized-interval-clearance}, every $\lambda\in\mathcal J_0$
satisfies
\begin{equation}\label{eq:candidate-axial-clearance}
 4d<t_\lambda<l-4d.
\end{equation}
Indeed, $\dist(z_\lambda,I)\le2b$ gives $|z_\lambda'|\le2b$
and $-2b\le t_\lambda\le l+2b$. If $t_\lambda\le4d$, then
$|z_\lambda|\le4d+2b<5d$, contrary to
$z_\lambda\in h(Q')$ and \eqref{eq:normalized-interval-clearance}.
The same argument applies at the right endpoint.

Choose $v$ uniformly with respect to normalized Lebesgue measure on
$B^{n-1}(0,b)$ and write
\[
 I_v=[0,l]\times\{v\},\qquad
 \mathcal J(v)
 =\{\lambda:\dist(z_\lambda,I_v)\le C_0a\}.
\]
If $\lambda\in\mathcal J(v)$, then
$\dist(z_\lambda,I)\le |v|+C_0a<2b$ by
\eqref{eq:detour-scale-smallness}. Thus $\mathcal J(v)\subset
\mathcal J_0$. For each $\lambda\in\mathcal J_0$, a hit requires
$|v-z_\lambda'|\le C_0a$, so
\[
 \mathbb P\{\lambda\in\mathcal J(v)\}
 \le C_0^{n-1}\left(\frac ab\right)^{n-1}.
\]
Summing over $\mathcal J_0$ and using
\eqref{eq:candidate-hole-count}, we obtain
\[
 \mathbb E\,\#\mathcal J(v)
 \le \#\mathcal J_0\,C_0^{n-1}\left(\frac ab\right)^{n-1}
 \le \frac Kb\left(\frac ab\right)^{n-1}.
\]
There is therefore a choice of $v$ such that
\begin{equation}\label{eq:averaged-hit-count}
 \#\mathcal J(v)
 \le\frac Kb\left(\frac ab\right)^{n-1}.
\end{equation}
Fix such a $v$. The two segments
$(d,2d)\times\{v\}$ and $(l-2d,l-d)\times\{v\}$ are contained
in $h(\operatorname{int}Q)$ by \eqref{eq:normalized-interval-clearance}
and \eqref{eq:detour-scale-smallness}. Each has length $d>C_0a$.
The grid intersection property therefore provides points
$(t_-,v),(t_+,v)\in h(Y_k)$ on the respective segments. Join the
endpoints of $I$ by the polygonal path with vertices
\[
 (0,0),\quad(t_-,v),\quad(t_+,v),\quad(l,0).
\]
This path stays within distance $b$ of $I$ and hence lies in
$h(\operatorname{int}Q)$. The two end segments lie in the $3d$-neighborhoods
of the corresponding endpoints of $I$, so
\eqref{eq:normalized-interval-clearance} implies that they are disjoint from
$h(Q')$. Their excess length over their axial projections satisfies
\begin{equation}\label{eq:end-connection-cost}
 \sqrt{t_-^2+|v|^2}-t_-
  +\sqrt{(l-t_+)^2+|v|^2}-(l-t_+)
 \le\frac{|v|^2}{2t_-}
 +\frac{|v|^2}{2(l-t_+)}
 \le\frac{b^2}{d}.
\end{equation}

We now separate the portions of the middle segment that may
need to be replaced. For distinct $\lambda,\mu\in\mathcal J(v)$,
we have $|z_\lambda'-z_\mu'|\le2C_0a$. Consequently,
\[
 |t_\lambda-t_\mu|^2
 \ge c_0^2b^2-4C_0^2a^2
 \ge\frac{c_0^2b^2}{4}.
\]
Order the indices in $\mathcal J(v)$ by increasing $t_\lambda$. The intervals
$[t_\lambda-2\tau b,t_\lambda+2\tau b]$ then have pairwise disjoint
interiors, since $4\tau b=c_0b/10<c_0b/2$. By
\eqref{eq:candidate-axial-clearance} and \eqref{eq:detour-scale-smallness},
all these intervals lie in $(t_-,t_+)$.

\proofstage{Local replacement near each encountered hole}
We require all new vertices to lie in $h(Y_k)$ in order to
repeat the construction at the next generation.
\step{Claim 2.}For each $\lambda\in\mathcal J(v)$, a subsegment
of the middle segment containing $I_v\cap\overline B(z_\lambda,C_0a)$
can be replaced by two edges with vertices in $h(Y_k)$ at an excess
length of at most $Ka^2/b$. These edges lie in $h(\operatorname{int}Q)$
and avoid the images of all new holes. The replaced subsegments
have pairwise disjoint interiors.

Fix $\lambda\in\mathcal J(v)$. The intervals
\begin{equation}\label{eq:detour-anchor-intervals}
 (t_\lambda-2\tau b,t_\lambda-\tau b),
 \qquad
 (t_\lambda+\tau b,t_\lambda+2\tau b)
\end{equation}
have length $\tau b>C_0a$ and correspond to segments of the parallel line
contained in $h(\operatorname{int}Q)$. We may therefore choose
$A_\lambda^-,A_\lambda^+\in h(Y_k)$ on these segments, with first
coordinates in the respective intervals.

Since $n\ge2$, fix a transverse unit vector $e\in\R^{n-1}$. The point
$z_\lambda+(0,10C_0ae)$ lies in the $3b$-neighborhood of $I$ and hence in
$h(\operatorname{int}Q)$. By \eqref{eq:grid-point-proximity}, we can choose
$P_\lambda\in h(Y_k)$ such that
\begin{equation}\label{eq:detour-apex}
 \left|P_\lambda-z_\lambda-(0,10C_0ae)\right|\le C_0a.
\end{equation}
Replace $[A_\lambda^-,A_\lambda^+]$ by the two edges joining
$A_\lambda^-$ to $P_\lambda$ and $P_\lambda$ to $A_\lambda^+$.
The entire intersection of $I_v$ with $\overline B(z_\lambda,C_0a)$
is removed, since its first coordinates lie in
$[t_\lambda-C_0a,t_\lambda+C_0a]$ and $C_0a<\tau b$.
A subscript $1$ denotes the first coordinate and a prime denotes
the transverse coordinates. By \eqref{eq:detour-apex} and
$|v-z_\lambda'|\le C_0a$,
\begin{equation}\label{eq:detour-apex-estimates}
 \begin{gathered}
 |(P_\lambda)_1-t_\lambda|\le C_0a,
 \qquad |P_\lambda'-z_\lambda'|\ge9C_0a,
 \qquad |P_\lambda'-v|\le12C_0a,\\
 (P_\lambda)_1-(A_\lambda^-)_1\ge\frac{\tau b}{2},
 \qquad
 (A_\lambda^+)_1-(P_\lambda)_1\ge\frac{\tau b}{2}.
 \end{gathered}
\end{equation}
Both new edges avoid $\overline B(z_\lambda,C_0a)$. To verify this, let
$x=(t,x')$ be a point on either edge with $|t-t_\lambda|\le C_0a$. Then
$|t-(P_\lambda)_1|\le2C_0a$, and linear interpolation together with
\eqref{eq:detour-apex-estimates} yields
\[
 |x'-P_\lambda'|
 \le\frac{2C_0a}{\tau b/2}\,12C_0a
 =\frac{48C_0^2a^2}{\tau b}
 <C_0a.
\]
Thus $|x'-z_\lambda'|>8C_0a$. If $|t-t_\lambda|>C_0a$, the difference in the
first coordinate already places $x$ outside the ball. The entire replacement
therefore avoids this ball.

For either sign, \eqref{eq:detour-anchor-intervals} gives
$|A_\lambda^\pm-z_\lambda|\le 2\tau b+C_0a$, while
\eqref{eq:detour-apex} gives $|P_\lambda-z_\lambda|\le11C_0a$.
Both bounds are less than $c_0b/3$ by
\eqref{eq:detour-scale-smallness}. By convexity, both edges lie
in $B(z_\lambda,c_0b/3)$. This ball lies within distance
$(2+c_0/3)b<d$ of $I$, hence in $h(\operatorname{int}Q)$.
Its distance from every other center is at least $2c_0b/3>C_0a$.
Thus the replacement avoids the images of all other holes as well.

For either new edge, denote the lengths of its axial and transverse
projections by $u$ and $w$, respectively. By
\eqref{eq:detour-apex-estimates}, $u\ge\tau b/2$ and $w\le12C_0a$.
Since $(P_\lambda)_1$ lies between the first coordinates of the
two anchors, the two axial lengths sum to $|A_\lambda^--A_\lambda^+|$.
Applying $\sqrt{u^2+w^2}-u\le w^2/(2u)$ to each edge gives
\begin{equation}\label{eq:single-hole-length-cost}
 |A_\lambda^--P_\lambda|+|P_\lambda-A_\lambda^+|
 -|A_\lambda^--A_\lambda^+|
 \le 2\frac{(12C_0a)^2}{\tau b}
 =\frac{288C_0^2}{\tau}\frac{a^2}{b}.
\end{equation}

\proofstage{Summation of the length increments}
Apply Claim~2 to the disjoint subsegments corresponding to
$\lambda\in\mathcal J(v)$. The unaltered portions of the middle
segment avoid all the obstacle balls, and the two end segments
avoid $h(Q')$. The resulting path lies in $h(Q\cap E_k)$ and has
all its new vertices in $h(Y_k)$.

By \eqref{eq:averaged-hit-count} and \eqref{eq:single-hole-length-cost}, the
total excess length of the local replacements is at most
\[
 \frac Kb\left(\frac ab\right)^{n-1}\frac{a^2}{b}
 =K\left(\frac ab\right)^{n+1}
 =K N_k^{-(n+1)}.
\]
Adding \eqref{eq:end-connection-cost}, we bound the normalized length of the
new path by
\[
 l+K\left(b^2+N_k^{-(n+1)}\right).
\]
In the original coordinates $|I|=S_kL\,l$. Thus the relative
increase in length is at most $K(b^2+N_k^{-(n+1)})/l$.
Since $l\ge20d$ and $b^2=(49M_k^2)^{-1}$, the replacement
$\widetilde I$ satisfies
\begin{equation}\label{eq:interval-relative-detour}
 \len(\widetilde I)
 \le\left[1+C_*\left(M_k^{-2}+N_k^{-(n+1)}\right)\right]|I|,
\end{equation}
where $C_*$ depends only on $n,c,C$.

Replace each selected interval and leave the rest of $\alpha$
unchanged. The old vertices lie in $h(Y_k)$ by
$Y_{k-1}\subset Y_k$, and the endpoints of the selected intervals
lie in $h(\partial Q^*)\subset h(Y_k)$. Thus $\widetilde\alpha$
is admissible at generation $k$. Summing the excess lengths in
\eqref{eq:interval-relative-detour} and using
$\sum_I |I|\le\len(\alpha)$ proves \eqref{eq:single-generation-detour}.
\end{proof}

\Needspace{8\baselineskip}
\subsection{Iteration and uniformly short paths}\label{subsec:finite-detour-iteration}

\begin{corollary}\label{cor:finite-detour-iteration}
Fix $n,c,C$, and let $k_*,C_*$ be as in Lemma~\ref{lem:controlled-detour}.
Suppose that $q>k_0\ge k_*$ and that a homeomorphism $h$ satisfies
\eqref{eq:detour-coarse-upper}--\eqref{eq:detour-coarse-lower} for each
$k_0<k\le q$, with $S_k>0$ allowed to vary with the generation. Then every
admissible polygonal path $\alpha_{k_0}$ at generation $k_0$ can be replaced
by an admissible polygonal path $\alpha_q$ at generation $q$ with the same
endpoints and
\begin{equation}\label{eq:finite-detour-factor}
 \len(\alpha_q)
 \le\exp\!\left(C_*\sum_{k=k_0+1}^{q}
      \left(M_k^{-2}+N_k^{-(n+1)}\right)\right)
       \len(\alpha_{k_0}).
\end{equation}
In particular, $k_0$ can be chosen in terms of $n,c,C$ alone so that, for
every finite $q>k_0$ satisfying the hypotheses,
\begin{equation}\label{eq:finite-detour-double}
 \len(\alpha_q)\le2\len(\alpha_{k_0}).
\end{equation}
\end{corollary}

\begin{proof}
The inclusion $Y_{k-1}\subset Y_k$ ensures that the original endpoints
remain admissible. Applying Lemma~\ref{lem:controlled-detour} successively
for $k=k_0+1,\ldots,q$ gives
\[
 \len(\alpha_q)
 \le\len(\alpha_{k_0})
 \prod_{k=k_0+1}^{q}
 \left[1+C_*\left(M_k^{-2}+N_k^{-(n+1)}\right)\right].
\]
The inequality $1+t\le e^t$ gives \eqref{eq:finite-detour-factor}. To
quantify the convergence in \eqref{eq:summable-grid-errors}, use
\eqref{eq:Nk-comparison} and compare the second sum with an integral. For
$k_0\ge1$,
\[
 \sum_{k>k_0}\bigl(M_k^{-2}+N_k^{-(n+1)}\bigr)
 \le \frac{4^{-k_0}}{3}
 +2^{-(n+1)}\int_{k_0}^{\infty} t^{-1-1/n}\,dt
 =\frac{4^{-k_0}}{3}+\frac{n}{2^{n+1}}k_0^{-1/n}.
\]
Choose $k_0\ge k_*$ so that the last expression times $C_*$ is at most $\log
2$. This choice depends only on $n,c,C$ and gives
\eqref{eq:finite-detour-double} simultaneously for all $q>k_0$.
\end{proof}

We take the initial segment in the image of the corner cube
from Lemma~\ref{lem:corner-grid-cells}. Its endpoints have preimages
at distance at least $\ell_{k_0}$ from each other.

\begin{lemma}\label{lem:connection}
Given $0<c\le C$, there is an integer $k_0\ge1$, depending only on $n,c,C$,
with the following property. Let $q>k_0$ and suppose that a homeomorphism
$h\colon\R^n\to\R^n$ satisfies \eqref{eq:detour-coarse-upper} and
\eqref{eq:detour-coarse-lower} at every generation $k_0<k\le q$. Put
\[
 L=\ell_{k_0},\qquad \mathcal C=[0,2L]^n,\qquad v=(L,\ldots,L).
\]
Then there is a point $y\in\partial\mathcal C$ and a polygonal path $\alpha$
from $h(v)$ to $h(y)$ such that
\begin{equation}\label{eq:connection}
 \alpha\subset h(\mathcal C\cap E_q),\qquad
 \len(\alpha)\le2|h(v)-h(y)|.
\end{equation}
\end{lemma}

\begin{proof}
Choose $k_0\ge k_*$ as in
Corollary~\ref{cor:finite-detour-iteration} so that
\eqref{eq:finite-detour-double} holds for every $q>k_0$. By
Lemma~\ref{lem:corner-grid-cells}, $\mathcal C$ is the union of $2^n$
retained cubes at generation $k_0$, and
\begin{equation}\label{eq:finite-layer-corner-endpoints}
 v\in\operatorname{int}\mathcal C\cap Y_{k_0},
 \qquad
 \partial\mathcal C\subset Y_{k_0}.
\end{equation}
By compactness, choose $y\in\partial\mathcal C$ minimizing
$|h(v)-h(y)|$. Since $h$ is a homeomorphism,
$\partial h(\operatorname{int}\mathcal C)=h(\partial\mathcal C)$.
The half-open segment $[h(v),h(y))$ lies in
$h(\operatorname{int}\mathcal C)$, since otherwise it would meet
the boundary at a point closer to $h(v)$. Thus
$\alpha_{k_0}=[h(v),h(y)]$ lies in $h(\mathcal C)$ and is
admissible at generation $k_0$ by
\eqref{eq:finite-layer-corner-endpoints}.

By \eqref{eq:finite-detour-double}, iteration up to generation $q$ gives a
path $\alpha\subset h(E_q)$ with the same endpoints and
\[
 \len(\alpha)\le2\len(\alpha_{k_0})
 =2|h(v)-h(y)|.
\]
It remains to verify that the path stays in $h(\mathcal C)$.
Suppose this holds at generation $k-1$. If a subsegment is
modified in $h(\operatorname{int}Q)$ for some
$Q\in\mathcal Q_{k-1}$, then $\operatorname{int}Q$ meets
$\mathcal C$. The generation-$k_0$ ancestor of $Q$ must be one
of the $2^n$ cubes forming $\mathcal C$, since distinct cubes of
that generation have disjoint interiors and meet only along their
boundaries. Hence $Q\subset\mathcal C$. By
Lemma~\ref{lem:controlled-detour} the replacement stays in $h(Q)$.
Induction gives $\alpha\subset h(\mathcal C)$, and injectivity
of $h$ now yields \eqref{eq:connection}.
\end{proof}

\Needspace{8\baselineskip}
\subsection{Fourth-root growth of the optimal constant}\label{sec:proof-main-obstruction}

\begin{proof}[Proof of Theorem~\ref{thm:main-obstruction}\textup{(i)}]
The metric estimate \eqref{eq:realization-retained-metric} holds
in the coordinates of $F_m$. To obtain a lower bound for $D$, we
must choose the surface before considering any competing
parametrization. We do this using a trial bound $H_0$.
The endpoint $y$ and the path in Lemma~\ref{lem:connection} may
then depend on the competitor.

\step{Choice of the construction.}Fix $0<\eps\le\eps_n$ and an
integer $m\ge1$, with $\eps_n\le1/2$ as in
Section~\ref{subsec:grid-scale-comparison}. Put
\[
 H_0=(1+m\eps^2)^{1/4},\qquad
 c=\frac1{4H_0},\qquad C=4H_0.
\]
Choose $k_0=k_0(n,c,C)$ as in Lemma~\ref{lem:connection}. Starting at $k_0$,
carry out the first $m$ stages of Proposition~\ref{prop:induction} and set
\[
 F_{\eps,m}=F_m,\qquad \Gamma_{\eps,m}=F_m(\R^n).
\]
By Proposition~\ref{prop:geometric-realization}, $F_m$ is a smooth
proper embedding and is quasisymmetric with control function
$\eta_n$. Its image is diffeomorphic to $\R^n$, agrees with $\Pi$
outside $\mathcal K_n$ and satisfies \eqref{eq:main-small-chordarc}.
All the grid generations and the map $F_m$ are now fixed
independently of the competitor.

\step{Lower bound.}Let $f\colon\Gamma_{\eps,m}\to\R^n$ be an arbitrary
bi-Lipschitz homeomorphism and put
\[
 H=\max\{\Lip(f),\Lip(f^{-1})\},
 \qquad h=f\circ F_m.
\]
Suppose first that $H\le H_0$. With $S_{m,k}$ as in
\eqref{eq:grid-scale-factor}, Lemma~\ref{lem:grid-scale-comparison} gives,
for $k_0<k\le\kappa_m$, $Q\in\mathcal Q_{k-1}$ and $x,y\in Q$,
\[
 \begin{aligned}
 |h(x)-h(y)|&\le4H_0 S_{m,k}(|x-y|+\ell_k),\\
 |h(x)-h(y)|&\ge\frac{S_{m,k}}{4H_0}|x-y|
                  \qquad (|x-y|\ge\ell_k).
 \end{aligned}
\]
Thus Lemma~\ref{lem:connection} applies with $S_k=S_{m,k}$ and
$q=\kappa_m$. Let $L,\mathcal C,v,y$ and $\alpha$ be as in that
lemma. Since $\kappa_1>k_0$, \eqref{eq:corner-endpoint-distance}
and \eqref{eq:tail-displacement} with $j=0$ give
\[
 |v-y|\ge L,\qquad
 \|F_m-F_0\|_\infty\le\eps\ell_{\kappa_1}\le\eps L\le\eps|v-y|.
\]
For the path $\alpha\subset h(\mathcal C\cap E_{\kappa_m})$ given by
\eqref{eq:connection}, we obtain
\begin{equation}\label{eq:finite-layer-final-path}
 \begin{aligned}
 \len(\alpha)
 &\le2|h(v)-h(y)|\le2H|F_m(v)-F_m(y)|\\
 &\le2H\bigl(|v-y|+2\|F_m-F_0\|_\infty\bigr)
 \le2(1+2\eps)H|v-y|.
 \end{aligned}
\end{equation}
Parametrize $\alpha$ at constant speed on $[0,1]$ and put
$\beta=h^{-1}\circ\alpha$. Since $h^{-1}=F_m^{-1}\circ f^{-1}$,
\eqref{eq:realization-global-distances} gives
$\Lip(h^{-1})\le2H$. Hence $\beta$ is a Lipschitz curve with
\[
 \beta([0,1])\subset\mathcal C\cap E_{\kappa_m},
 \qquad\beta(0)=v,\qquad\beta(1)=y.
\]
By \eqref{eq:realization-retained-metric}, for every $x\in E_{\kappa_m}$ and
$\xi\in\R^n$,
\[
 |DF_m(x)\xi|^2
 \ge\bigl(1+(m-1)\eps^2\bigr)|\xi|^2.
\]
This estimate also holds on the boundaries of the retained cubes. The chain
rule and the length formula for Lipschitz curves yield
\[
 \begin{aligned}
 \len(f^{-1}\circ\alpha)
 &=\len(F_m\circ\beta)
  =\int_0^1|DF_m(\beta(t))\beta'(t)|\,dt\\
 &\ge\sqrt{1+(m-1)\eps^2}
           \int_0^1|\beta'(t)|\,dt\\
 &\ge\sqrt{1+(m-1)\eps^2}\,|v-y|.
 \end{aligned}
\]
On the other hand, $\Lip(f^{-1})\le H$. Combining this with
\eqref{eq:finite-layer-final-path} gives
\[
 \sqrt{1+(m-1)\eps^2}\,|v-y|
 \le H\len(\alpha)\le 2(1+2\eps)H^2|v-y|.
\]
Since $|v-y|\ge L>0$, we can cancel this factor. Using
$\eps\le1/2$, we have $2(1+2\eps)\le4$ and
$1+(m-1)\eps^2\ge(1+m\eps^2)/2$. It follows that
\[
 H\ge\frac{\bigl(1+(m-1)\eps^2\bigr)^{1/4}}{\sqrt{2(1+2\eps)}}
 \ge 2^{-5/4}(1+m\eps^2)^{1/4}.
\]
If $H>H_0$, then $H>2^{-5/4}H_0$ holds immediately. Thus every
competitor satisfies $H\ge2^{-5/4}H_0$. Taking the infimum over
$f$ gives the lower bound in \eqref{eq:main-sharp-growth}.

\step{Upper bound.}Use $F_m^{-1}$ in \eqref{eq:balanced-distortion}. By
\eqref{eq:realization-global-distances},
\[
 D(\Gamma_{\eps,m})^2
 \le\Lip(F_m^{-1})\Lip(F_m)
 \le 2\sqrt{1+(m+1)\eps^2}
 \le 2^{3/2}\sqrt{1+m\eps^2}.
\]
Taking square roots gives the upper bound in
\eqref{eq:main-sharp-growth}. In particular, after rescaling
$F_m^{-1}$ to equalize its Lipschitz constant and that of its
inverse as in \eqref{eq:balanced-distortion}, we obtain a
parametrization with two-sided constant at most
$2^{3/4}(1+m\eps^2)^{1/4}$.
\end{proof}

\subsection{Fixing both geometric constants and answering Semmes's question}\label{subsec:exact-chordarc-normalization}

Part~\textup{(i)} rules out a bi-Lipschitz bound depending only on
dimension. To keep both $\mathcal N$ and $\gamma$ fixed, we insert
the same smooth graph in a planar region of each hypersurface.
We first estimate the contribution of large balls, uniformly in the
separation of the two modified regions. This will allow us to use
one separation for all $m$ without assuming that either supremum is
attained.

For an oriented hypersurface $\Sigma$ and $p\in\Sigma$, $R>0$, put
\[
 \begin{aligned}
 \Omega_\Sigma(p,R)&=\fint_{B_\Sigma(p,R)}
           |\nu-\bar\nu_{p,R}|\,d\sigma,\\
 \Phi_\Sigma(p,R)&=\max\left\{\Omega_\Sigma(p,R),\
        \frac1R\sup_{z\in B_\Sigma(p,R)}
         |\langle z-p,\bar\nu_{p,R}\rangle|\right\}.
 \end{aligned}
\]
Taking suprema over all surface balls gives $\mathcal
N(\Sigma)=\sup\Omega_\Sigma$ and $\gamma(\Sigma)=\sup\Phi_\Sigma$.
We orient the plane $\Pi=\R^n\times\{0\}$ by the unit normal $e_{n+1}$.

\begin{lemma}\label{lem:normalization-large-balls}
Let $R_0,A>0$ and set
\[
 \mathcal{B}_1=\overline B(0,R_0),\qquad
 \mathcal{B}_2=\overline B((Te_1,0),2),\qquad T>R_0+2.
\]
Suppose that the oriented smooth hypersurface $\Sigma$ agrees with $\Pi$
outside $\mathcal{B}_1\cup \mathcal{B}_2$, has unit normal $e_{n+1}$ there,
and satisfies
\[
 |z_{n+1}|\le1\quad(z\in\Sigma),\qquad
 \HH^n\bigl(\Sigma\cap(\mathcal{B}_1\cup \mathcal{B}_2)\bigr)\le A.
\]
There exist $R_{\mathrm{large}}\ge2$, depending only on $n,R_0$, and a
constant $C$, depending only on $n,R_0,A$, such that
\[
 \Phi_\Sigma(p,R)\le\frac2R+CR^{-n}
 \qquad(p\in\Sigma,\ R\ge R_{\mathrm{large}}).
\]
These constants are independent of $T$.
\end{lemma}

\begin{proof}
Since $|p_{n+1}|\le1$ and $R\ge2$, the planar section $\Pi\cap B(p,R)$ has
radius at least $R/2$. Removing the planar sections of the two modification
balls gives
\[
 \begin{aligned}
 \sigma(B_\Sigma(p,R))
 &\ge\HH^n\bigl((\Pi\cap B(p,R))\setminus(\mathcal{B}_1\cup \mathcal{B}_2)\bigr)\\
 &\ge\omega_n(R/2)^n-\omega_n(R_0^n+2^n)
 \ge c_nR^n
 \end{aligned}
\]
provided that $R\ge R_{\mathrm{large}}$. This estimate uses only the radii
of the two balls.
Using $|\nu-e_{n+1}|\le2$ inside their union and $\nu=e_{n+1}$ outside it, we obtain
\[
 \fint_{B_\Sigma(p,R)}|\nu-e_{n+1}|\,d\sigma\le CR^{-n}.
\]
Thus $|\bar\nu_{p,R}-e_{n+1}|\le CR^{-n}$, and the mean oscillation of the
normal is also at most $CR^{-n}$. The height bound further gives, for $z\in
B_\Sigma(p,R)$,
\[
 |\langle z-p,\bar\nu_{p,R}\rangle|
 \le |z_{n+1}-p_{n+1}|+|z-p|\,|\bar\nu_{p,R}-e_{n+1}|
 \le2+CR^{1-n}.
\]
Dividing by $R$ proves the claim.
\end{proof}

\begin{proof}[Proof of Theorem~\ref{thm:main-obstruction}\textup{(ii)}]
Choose $0<\tau<\min\{1/8,\gamma_0/4\}$ and a nonconstant function
$b\in C_c^\infty(B^n(0,1))$ satisfying
\[
 \|b\|_\infty+\|\nabla b\|_\infty\le\tau.
\]
Let $G=\{(x,b(x)):x\in\R^n\}$ and set $\alpha_*=\mathcal N(G)$ and
$\gamma_*=\gamma(G)$.
Its upward unit normal is
$\nu_G=(-\nabla b,1)/\sqrt{1+|\nabla b|^2}$, so
$|\nu_G-e_{n+1}|\le|\nabla b|\le\tau$.
The mean oscillation of the normal on every surface ball in $G$ is therefore
at most $2\tau$. The vertical component of any chord of $G$ is at most
$\tau$ times its length, and the average normal lies within $\tau$ of
$e_{n+1}$. Hence the normalized height term is also at most $2\tau$.
The normal cannot be constant, since this would force $\nabla b$ to be
constant and, by compact support, $b=0$. Choose a surface ball containing
two points with different normals. By continuity, the mean oscillation on
this ball is strictly positive. Thus
\[
 0<\alpha_*\le\gamma_*\le2\tau<\gamma_0.
\]

Choose $0<\eps\le\eps_n$ so that $C_n\eps<\alpha_*/2$, where
$C_n$ is the constant in \eqref{eq:main-small-chordarc}. Write
$F_m=F_{\eps,m}$ and $\Gamma_m=F_m(\R^n)$ for the maps and
hypersurfaces of Section~\ref{sec:proof-main-obstruction}. Although
the grid generations may depend on $m$, the lower distance bound
in \eqref{eq:realization-global-distances} and the area estimate
\eqref{eq:tail-area} with $j=0$ are uniform in $m$.
Choose $R_0=4\sqrt{n+1}$, so that $\mathcal K_n\subset B(0,R_0)$, and set
$\mathcal{B}_1=\overline B(0,R_0)$. For the moment, take any $T>R_0+3$ and define
\[
 \widetilde F_m(x)=F_m(x)+b(x-Te_1)e_{n+1},\qquad
 \widetilde\Gamma_m=\widetilde F_m(\R^n).
\]
A single value of $T$ suitable for the whole family will be fixed below.
By \eqref{eq:realization-global-distances},
\begin{equation}\label{eq:normalization-chord-perturbation}
 \bigl|[\widetilde F_m(x)-\widetilde F_m(y)]
       -[F_m(x)-F_m(y)]\bigr|
 \le\tau|x-y|\le2\tau|F_m(x)-F_m(y)|.
\end{equation}
Thus $\widetilde F_m$ has the global lower distance bound $(1/2-\tau)|x-y|$.
Together with smoothness, this bound implies immersion, injectivity, and
properness. Hence $\widetilde F_m$ is a smooth proper embedding.

Write $\mathcal{B}_2=\overline B((Te_1,0),2)$ and $G_T=G+(Te_1,0)$.
The original modifications in the parameter domain are supported in
$V_1\subset(-1/4,5/4)^n$, and both the modified image points and their
original planar counterparts lie in $\mathcal{B}_1$.
Since $T>R_0+3$, we have $F_m(x)=(x,0)$ on a neighborhood of the support of
$b(x-Te_1)$. The new graph differs from the original plane only inside
$\mathcal{B}_2$.
It follows that
\begin{equation}\label{eq:normalization-local-agreement}
 \widetilde\Gamma_m\setminus \mathcal{B}_2=\Gamma_m\setminus \mathcal{B}_2,
 \qquad
 \widetilde\Gamma_m\setminus \mathcal{B}_1=G_T\setminus \mathcal{B}_1.
\end{equation}
On these regions, the unit normals determined by the parametrizations and
the area measures also agree.

We now choose the separation uniformly in $m$.
Applying \eqref{eq:tail-area} with $j=0$, we obtain
\[
 \HH^n(\Gamma_m\cap \mathcal{B}_1)
 \le\int_{V_1}J_m\,dx+\omega_nR_0^n
 \le\eps^2+\omega_nR_0^n,
\]
where $V_1$ is the first support neighborhood in the corresponding
finite-stage construction.
Inside $\mathcal{B}_2$, the area of the fixed graph is at most
$\sqrt{1+\tau^2}\,\omega_n2^n$. Hence there is a constant $A_n$, depending
only on $n$, such that
\[
 \HH^n\bigl(\widetilde\Gamma_m\cap(\mathcal{B}_1\cup \mathcal{B}_2)\bigr)\le A_n.
\]
The same bound holds for $G_T$ alone. Since
$\Gamma_m\setminus\mathcal K_n=\Pi\setminus\mathcal K_n$ and
$\mathcal K_n\subset\{|z_{n+1}|\le1\}$, the height of the original
surface is at most one in absolute value. The added graph has
height at most $\tau$ and is supported in a planar region.
Thus both $\widetilde\Gamma_m$ and $G_T$ satisfy $|z_{n+1}|\le1$.
Lemma~\ref{lem:normalization-large-balls} gives
\[
 \Phi_\Sigma(p,R)\le\frac2R+C_nR^{-n}
 \quad\text{for }\Sigma=\widetilde\Gamma_m\text{ or }G_T,
 \quad R\ge R_{\mathrm{large}},
\]
with constants independent of $m,T$. First choose $R_*\ge
R_{\mathrm{large}}$, and then fix $T$, so that
\[
 \frac2{R_*}+C_nR_*^{-n}<\alpha_*/2,
 \qquad T>R_0+3,
 \qquad\dist(\mathcal{B}_1,\mathcal{B}_2)=T-R_0-2>2R_*.
\]
These choices work simultaneously for every $m$.

We verify both equalities in \eqref{eq:exact-common-chordarc-constant} at
once. Take either of the two choices
\[
 (P_\Sigma,s_*)=(\Omega_\Sigma,\alpha_*)
 \qquad\text{or}\qquad
 (P_\Sigma,s_*)=(\Phi_\Sigma,\gamma_*).
\]
In either case $s_*=\sup P_{G_T}\ge\alpha_*$ by translation
invariance. For $R\ge R_*$, the large-ball estimate gives
$P_{\widetilde\Gamma_m}(p,R)\le\Phi_{\widetilde\Gamma_m}(p,R)
<\alpha_*/2$. If $R<R_*$, the ball $B(p,R)$ meets at most one of
$\mathcal B_1$ and $\mathcal B_2$. Hence
\eqref{eq:normalization-local-agreement} gives
\[
 P_{\widetilde\Gamma_m}(p,R)=
 \begin{cases}
 P_{\Gamma_m}(p,R)\le\gamma(\Gamma_m)<\alpha_*/2,
    & B(p,R)\cap\mathcal B_2=\varnothing,\\
 P_{G_T}(p,R)\le s_*,
    & B(p,R)\cap\mathcal B_2\ne\varnothing.
 \end{cases}
\]
Thus $\sup P_{\widetilde\Gamma_m}\le s_*$. For the reverse inequality fix
$0<\delta<\alpha_*/2$ and choose a ball centered on $G_T$ with
\[
 P_{G_T}(p,R)>s_*-\delta>\alpha_*/2 .
\]
The large-ball estimate for $G_T$ forces $R<R_*$. The ball must meet
$\mathcal B_2$, since otherwise the graph is planar there and both
oscillation and height vanish. It therefore misses $\mathcal B_1$. The
surface, normal and area measure in this ball are identical for $G_T$ and
every $\widetilde\Gamma_m$. Consequently
\[
 \sup P_{\widetilde\Gamma_m}
 \ge P_{\widetilde\Gamma_m}(p,R)=P_{G_T}(p,R)>s_*-\delta .
\]
Letting $\delta\downarrow0$ proves
\eqref{eq:exact-common-chordarc-constant}. The balls approaching the two
suprema may be different.

It remains to compare the parametrization constants.
Define $T_m:\Gamma_m\to\widetilde\Gamma_m$ by
$T_m(F_m(x))=\widetilde F_m(x)$. By
\eqref{eq:normalization-chord-perturbation},
\[
 (1-2\tau)|p-q|\le |T_m(p)-T_m(q)|\le(1+2\tau)|p-q|.
\]
Since $\tau<1/8$, both $T_m$ and its inverse have Lipschitz constants at
most $K=4/3$.
If $f:\Gamma_m\to\R^n$ is an $H$-bi-Lipschitz homeomorphism,
then $f\circ T_m^{-1}:\widetilde\Gamma_m\to\R^n$ is
$KH$-bi-Lipschitz. Conversely, for any $H$-bi-Lipschitz
homeomorphism $g:\widetilde\Gamma_m\to\R^n$, the map
$g\circ T_m:\Gamma_m\to\R^n$ is $KH$-bi-Lipschitz.
Taking infima gives
\[
 K^{-1}D(\Gamma_m)\le D(\widetilde\Gamma_m)\le K D(\Gamma_m).
\]
Together with \eqref{eq:main-sharp-growth}, this proves
\eqref{eq:normalized-optimal-distortion-growth}. Decreasing $c_n$
and increasing $C_n$ if necessary, we may use the same constants
in both parts of the theorem. Since $\widetilde F_m=T_m\circ F_m$,
the control function $K^2\eta_n$ also works in both parts.

Finally, choose a single $\lambda>0$ so small that
$\lambda(\mathcal B_1\cup\mathcal B_2)\subset\operatorname{int}
\mathcal K_n$. Replace each $\widetilde\Gamma_m$ by
$\lambda\widetilde\Gamma_m$ and its parametrization by
$\lambda\widetilde F_m$. The dilated hypersurfaces agree with $\Pi$
outside $\mathcal K_n$. The normals at corresponding points are
unchanged, the factor $\lambda^n$ cancels in surface averages, and
both the height and the radius scale by $\lambda$. Consequently
$\mathcal N$, $\gamma$ and the quasisymmetry bounds are unchanged.
For each bi-Lipschitz homeomorphism $f:\widetilde\Gamma_m\to\R^n$,
the corresponding map on the dilated surface is
$z\mapsto\lambda f(z/\lambda)$. This
correspondence preserves both Lipschitz constants and hence $D$.
\end{proof}

\Needspace{10\baselineskip}
\pdfbookmark[3]{Consequences for the questions of Semmes and Heinonen--Semmes}{answer.semmes}
\step{Consequences for the two questions.}
Let $\eta>0$ be any proposed threshold in Semmes's
Question~1.9~\cite{Semmes93}. Apply
Theorem~\ref{thm:main-obstruction}\textup{(ii)} with $\gamma_0=\eta$.
Every $\widetilde\Gamma_m$ agrees with $\Pi$ near infinity and
therefore has a smooth one-point compactification. Moreover,
\[
 \mathcal N(\widetilde\Gamma_m)=\alpha_*
 \le\gamma(\widetilde\Gamma_m)=\gamma_*<\eta,\qquad
 D(\widetilde\Gamma_m)\ge c_n(1+m\eps^2)^{1/4}\longrightarrow\infty.
\]
For any $k>0$, choose $m$ such that $D(\widetilde\Gamma_m)>1+k$.
An onto $(1+k)$-bi-Lipschitz map from $\R^n$ to
$\widetilde\Gamma_m$ would have an inverse contradicting the
definition of $D$. This answers Semmes's Question~1.9 in the negative.

Heinonen and Semmes~\cite[Question~7]{HS97} ask for a bound
on the bi-Lipschitz constant in terms of the geometric parameters
of the surface. Here the dimension, the chord-arc constant and
the BMO seminorm of the normal are all fixed, yet the optimal
constants tend to infinity. This gives a negative answer to their
quantitative question. Each member of the family is itself
bi-Lipschitz equivalent to $\R^n$.

\section{Almost Euclidean realizations of finite subsets}\label{sec:size}

In this section we prove Theorem~\ref{th:size} and show that the
exponent of $\gamma$ is sharp. We first relate global bi-Lipschitz
bounds to distance errors on finite sets and derive a dual
formula for these errors. Given $N$ points on a chord-arc
hypersurface with small constant $\gamma$, we use orthonormal
frames to assign a vector of the prescribed length to each edge.
The sum of these vectors around any triangle of diameter $R$
has norm at most $C_n\gamma^2R$. Passing from triangles to
cycles gives the factor $\log N$.

\subsection{Finite realizations and global parametrizations}\label{subsec:compact}

In this subsection and the next, $(X,d)$ is a nonempty complete
separable metric space whose underlying topological space is an
$n$-manifold without boundary. We first show that uniform bounds
on finite subsets give a global parametrization, even when the
maps on different subsets need not agree.

\begin{lemma}\label{lem:compact}
Let $0<a\le b<\infty$. If every finite subset $E\subset X$ admits a map $g_E:E\to\R^n$ satisfying
\begin{equation}\label{eq:compact}
 a\,d(x,y)\le |g_E(x)-g_E(y)|\le b\,d(x,y)\qquad(x,y\in E),
\end{equation}
then there is a homeomorphism $g$ of $X$ onto $\R^n$ with the same bounds. In particular, $D(X)^2\le b/a$.
\end{lemma}
\begin{proof}
Choose a dense sequence $(x_i)_{i\ge1}$ in $X$ and put
$E_m=\{x_1,\ldots,x_m\}$. Translate each $g_{E_m}$ so that
$g_{E_m}(x_1)=0$. For each $i$, the points $g_{E_m}(x_i)$ with
$m\ge i$ lie in the compact ball $\overline B(0,b\,d(x_1,x_i))$.
A diagonal subsequence converges at every $x_i$. The limit satisfies
\eqref{eq:compact} on the dense set and hence extends uniquely to
a map $g:X\to\R^n$ with the same bounds.

The lower bound gives injectivity and makes $g(X)$ complete, hence closed.
Invariance of domain in each chart shows that $g(X)$ is open. Since $\R^n$
is connected and $g(X)$ is nonempty, $g(X)=\R^n$. Now apply
\eqref{eq:balanced-distortion}.
\end{proof}

For a finite metric space $E$ with at least two points, let $P_n(E)$
be the infimum of $\Lip(g)\Lip(g^{-1})$ over injections $g:E\to\R^n$.
This infimum is attained. Indeed, fix $o\in E$. On the compact set
of $1$-Lipschitz maps with $g(o)=0$, the continuous function
\[
 g\longmapsto\min_{x\ne y}\frac{|g(x)-g(y)|}{d(x,y)}
\]
has a positive maximum, since any injection of $E$ into $\R^n$
can be translated and rescaled to belong to this set. Normalizing
each injection to have Lipschitz constant one shows that the
maximum equals $1/P_n(E)$.

It follows that
\begin{equation}\label{eq:finite-product}
 D(X)^2=\sup_{\substack{E\subset X\\2\le|E|<\infty}}P_n(E).
\end{equation}
Restricting a global parametrization to $E$ gives
$P_n(E)\le D(X)^2$ by \eqref{eq:balanced-distortion}. Conversely,
if the supremum in \eqref{eq:finite-product} is $P<\infty$, the
preceding normalization gives \eqref{eq:compact} with $a=1/P$
and $b=1$ on every finite subset. Lemma~\ref{lem:compact} gives
$D(X)^2\le P$. Multiplying the resulting global map by $\sqrt P$
shows that the infimum defining $D(X)$ is attained whenever it
is finite.

\Needspace{8\baselineskip}
\subsection{Relative Euclidean error and an exact dual formula}\label{sec:dual}

For a finite metric space $E$ with $|E|\ge2$ and for $X$ as
above, define
\begin{align}
 \beta_n(E)&=\inf_{g:E\to\R^n}\ \max_{\substack{x,y\in E\\x\ne y}}
    \left|\frac{|g(x)-g(y)|}{d(x,y)}-1\right|,\label{eq:rel}\\
 \beta_n(X)&=\sup_{\substack{E\subset X\\2\le|E|<\infty}}\beta_n(E).\label{eq:rel-sup}
\end{align}
The infimum in \eqref{eq:rel} is attained, since fixing $g(o)=0$
at a point $o\in E$ makes the sublevel sets of the maximum
relative error compact.

Choose an orientation for each edge of the complete graph on $E$
and put $d_e=d(x,y)$ for $e=(x,y)$. A vector flow assigns a
vector $b_e\in\R^n$ to each oriented edge. We use the convention
\[
 \Div b(x)=\sum_{e=(y,x)}b_e-\sum_{e=(x,y)}b_e.
\]

\begin{theorem}\label{th:dual}
For each finite metric space $E$ with at least two points,
\begin{equation}\label{eq:dual}
 \beta_n(E)=
 \min_{\substack{a_e\in\R^n\\|a_e|=d_e}}\
 \max_{\substack{\Div b=0\\\sum_e d_e|b_e|\le1}}
 \left|\sum_e\langle a_e,b_e\rangle\right|.
\end{equation}
For a space $X$ as in Section~\ref{subsec:compact}, we have
$\beta_n(X)=1$ if and only if $D(X)=\infty$. If $D(X)<\infty$, then
\begin{equation}\label{eq:exact}
 \beta_n(X)=\frac{D(X)^2-1}{D(X)^2+1},\qquad
 D(X)=\sqrt{\frac{1+\beta_n(X)}{1-\beta_n(X)}} .
\end{equation}
\end{theorem}
\begin{proof}
On the space of edge vectors use the norm
$\|a\|_d=\max_e|a_e|/d_e$, whose dual norm is
$\sum_e d_e|b_e|$. For $(\nabla g)_{xy}=g(y)-g(x)$, summation
over the vertices gives
\[
 \sum_e\langle(\nabla g)_e,b_e\rangle
 =\sum_{x\in E}\langle g(x),\Div b(x)\rangle.
\]
Thus the annihilator of the gradient subspace consists of the
divergence-free flows. By the Hahn--Banach theorem, the inner
maximum in \eqref{eq:dual} equals $\min_g\|a-\nabla g\|_d$.
We can minimize jointly over $g$ and the vectors $a_e$. For
fixed $g$ the choices of $a_e$ are independent, and the distance
from $(\nabla g)_e$ to the sphere of radius $d_e$ is
$\bigl||(\nabla g)_e|-d_e\bigr|$. Hence
\[
 \min_{|a_e|=d_e}\min_g\|a-\nabla g\|_d
 =\min_g\max_e\frac{\bigl||(\nabla g)_e|-d_e\bigr|}{d_e}
 =\beta_n(E).
\]
Reversing an edge changes the signs of both vectors and leaves the pairing unchanged.

For an injection $g:E\to\R^n$, let $u$ and $v$ be the minimum
and maximum of $|g(x)-g(y)|/d(x,y)$ over distinct $x,y\in E$.
The optimal rescaling for the relative error balances the two
extreme errors, giving
\[
 \min_{\lambda>0}\max\{1-\lambda u,\lambda v-1\}
 =\frac{v-u}{v+u},\qquad
 \lambda_{\mathrm{opt}}=\frac2{u+v}.
\]
This minimum is strictly less than one, whereas a noninjective
map has error at least one. Since $v/u=\Lip(g)\Lip(g^{-1})$,
minimizing over injections yields
\[
 \beta_n(E)=\frac{P_n(E)-1}{P_n(E)+1}.
\]
The function $t\mapsto(t-1)/(t+1)$ is increasing and continuous
on $[1,\infty)$ and tends to one at infinity. Taking suprema
and using \eqref{eq:finite-product} proves both assertions about $X$.
\end{proof}

For a two-sided Lipschitz bound, the appropriate scaling balances
the Lipschitz constants of the map and its inverse. If $g$ attains
$P_n(E)$ and has extreme distance ratios $u$ and $v$, multiplying
$g$ by $1/\sqrt{uv}$ changes these ratios to $1/\sqrt{P_n(E)}$
and $\sqrt{P_n(E)}$.
Thus, for every $H\ge1$,
\begin{equation}\label{eq:detect}
 \beta_n(E)\le\frac{H^2-1}{H^2+1}
 \quad\Longleftrightarrow\quad P_n(E)\le H^2.
\end{equation}
Either condition is equivalent to the existence of an
$H$-bi-Lipschitz embedding of $E$ into $\R^n$.

\subsection{Averaged normals and area comparison}\label{subsec:normals}

Let $\gamma=\gamma(\Gamma)\le\gamma_n$. We will choose $\gamma_n$
sufficiently small depending only on $n$. For a finite set
$E\subset\Gamma$ with $N=|E|\ge2$, we prove
\begin{equation}\label{eq:size}
 \beta_n(E)\le C_n\gamma^2\log N.
\end{equation}

Here $\log$ denotes the natural logarithm. Since the infimum in
\eqref{eq:rel} is attained, this estimate suffices to prove
Theorem~\ref{th:size}.

To apply \eqref{eq:dual}, we choose the direction of each edge
at the scale of its length. We first construct unit normals that
vary in a controlled way with both the center and the radius of a
surface ball.

\begin{lemma}\label{lem:normal}
For every $x\in\Gamma$ and $r>0$, we have
$\sigma(\B(x,r))\asymp_n r^n$. There are unit vectors
$u(x,r)\in\R^{n+1}$ such that, for all $x,y\in\Gamma$ and $r>0$
with $|x-y|\le r$,
\begin{align}
& |u(x,r)-\av_{x,r}|+|u(x,r)-u(x,2r)|\le C_n\gamma,\label{eq:normal1}\\
& |u(x,r)-u(y,r)|\le C_n\gamma\,|x-y|/r,\label{eq:normal2}\\
 &|\langle y-x,u(x,r)\rangle|\le C_n\gamma r.\label{eq:normal3}
\end{align}
\end{lemma}

\begin{proof}
Since $|\nu|=1$, \eqref{eq:normal-oscillation} gives
$|\av_{x,r}|\ge1-\gamma$. The Jordan--Brouwer separation theorem
applied to $\Gamma\cup\{\infty\}$ gives two complementary
components. For a radius $r$ at which $\partial B(x,r)$ meets
$\Gamma$ transversely, apply the divergence theorem on the
intersection of either component with $B(x,r)$ to the constant
vector $\av_{x,r}/|\av_{x,r}|$. The absolute flux through the
spherical part is bounded by its area. Thus, with
$s_n=\HH^n(S^n)$,
\[
 (1-\gamma)\sigma(\B(x,r))\le
 \left|\int_{\B(x,r)}\nu\dd\sigma\right|\le s_n r^n.
\]
By Sard's theorem we can approach any $r>0$ from below by such
radii. Continuity from below gives the upper bound for every
open ball.

For the lower bound, fix $x$ and put $m_r=\av_{x,r}/|\av_{x,r}|$.
By \eqref{eq:chord-flatness}, the two caps
\[
 \{z\in B(x,r):\ \pm\langle z-x,m_r\rangle>r/8\}
\]
are disjoint from $\Gamma$ if $\gamma/(1-\gamma)<1/8$. For all
sufficiently small $r$, the points $x\pm(r/2)m_r$ lie on opposite
sides of $\Gamma$ by smoothness and the convergence $m_r\to\nu(x)$.

Suppose that these points lie on opposite sides at radius $r$.
Each cap is connected, so for every $w\perp m_r$ with $|w|<r/2$
the segment joining $x+w-(r/2)m_r$ to $x+w+(r/2)m_r$ meets
$\Gamma$ inside $B(x,r)$. Orthogonal projection onto $x+m_r^\perp$
therefore gives
\[
 \sigma(\B(x,r))\ge\omega_n(r/2)^n,\qquad
 \omega_n=\LL^n(B^n(0,1)).
\]
At such a radius the upper bound at $2r$ and the lower bound at $r$ imply
\[
 |\av_{x,r}-\av_{x,2r}|
 \le \frac{\sigma(\B(x,2r))}{\sigma(\B(x,r))}\,\gamma\le C_n\gamma.
\]
For $\gamma_n$ sufficiently small, this implies
$\langle m_r,m_{2r}\rangle>1/2$. In particular,
\[
 \big\langle (r/2)m_r,m_{2r}\big\rangle>r/4=(2r)/8 .
\]
Thus $x\pm(r/2)m_r$ lie in the corresponding caps at radius $2r$.
By connectedness of these caps, $x\pm r m_{2r}$ are on opposite
sides as well. Starting at $2^{-k}r$ for sufficiently large $k$
and doubling proves the lower bound at every radius.

Choose a Lipschitz cutoff $0\le\phi\le1$, equal to $1$ on $[0,1/2]$ and $0$
on $[1,\infty)$, with Lipschitz constant $2$. Put
\[
 \phi_x(z)=\phi(|z-x|/r),\quad M_x=\int_\Gamma\phi_x\dd\sigma,\quad
 b_x=M_x^{-1}\int_\Gamma\phi_x\nu\dd\sigma,\quad
 u(x,r)=b_x/|b_x|.
\]
The area bounds give $M_x\asymp_n r^n$. Moreover,
\[
 |b_x-\av_{x,r}|
 \le M_x^{-1}\int_{\B(x,r)}|\nu-\av_{x,r}|\dd\sigma
 \le C_n\gamma.
\]
Hence $|b_x|\ge1-C_n\gamma\ge1/2$, so $u(x,r)$ is well defined
and $|u(x,r)-\av_{x,r}|\le C_n\gamma$. The comparison of the
averages at radii $r$ and $2r$ now gives \eqref{eq:normal1}.
For $|x-y|\le r$, using \eqref{eq:chord-flatness} at radius $2r$
also covers the case $|x-y|=r$. Indeed,
\[
 |\langle y-x,u(x,r)\rangle|
 \le 2\gamma r+r\,|u(x,r)-\av_{x,2r}|\le C_n\gamma r,
\]
which proves \eqref{eq:normal3}.

To prove \eqref{eq:normal2}, put $h=|x-y|\le r$ and
$b=\av_{x,2r}$. Both cutoffs vanish outside $\B(x,2r)$, and
$|\phi_x-\phi_y|\le2h/r$. Subtracting $b$ from both weighted
averages gives
\[
 \begin{aligned}
 |M_x-M_y|&\le C_n(h/r)r^n,\\
 |b_x-b_y|&\le
 \frac{2h}{rM_x}\int_{\B(x,2r)}|\nu-b|\dd\sigma
 +\frac{|M_x-M_y|}{M_x}\,|b_y-b|
 \le C_n\gamma h/r .
 \end{aligned}
\]
Here $|b_y-b|\le M_y^{-1}\int_{\B(x,2r)}|\nu-b|\dd\sigma
\le C_n\gamma$. Normalizing $b_x$ and $b_y$ proves
\eqref{eq:normal2}.
\end{proof}

\Needspace{8\baselineskip}
\subsection{Transport of orthonormal frames}\label{subsec:frames}

Fix $E\subset\Gamma$ with $2\le N=|E|<\infty$ and choose $o\in E$.
Set $r_0=2\diam E$ and $r_i=2^{-i}r_0$. For every $x\in E$ let
\[
 u_0(x)=u(o,r_0),\qquad u_i(x)=u(x,r_i)\quad(i\ge1).
\]
The common initial normal allows us to start with the same
orthonormal frame at every point. By Lemma~\ref{lem:normal},
for $i\ge1$ we have
\begin{equation}\label{eq:increments}
 |u_i(x)-u_{i-1}(x)|\le C_n\gamma,\qquad
 |u_i(x)-u_i(z)|\le C_n\gamma\,|x-z|/r_i
 \quad (|x-z|\le r_i).
\end{equation}
The first bound holds for every $x\in E$. For $i=1$, it follows
by comparing $u(x,r_1)$ with $u(x,r_0)$ and then with $u(o,r_0)$
using \eqref{eq:normal1} and \eqref{eq:normal2}.

Let $P_0$ be the $n\times(n+1)$ matrix whose rows form a chosen
orthonormal basis of $u(o,r_0)^\perp$. Set $P_0(x)=P_0$ for all
$x\in E$. For $i\ge1$, write $a=u_{i-1}(x)$, $b=u_i(x)$ and define
\begin{equation}\label{eq:frame}
 w_i(x)=\frac{P_{i-1}(x)(b-a)}{1+\langle a,b\rangle},
 \qquad P_i(x)=P_{i-1}(x)-w_i(x)(a+b)^\tn .
\end{equation}
For $\gamma_n$ sufficiently small, $1+\langle a,b\rangle\ge1$
by \eqref{eq:increments}. Suppress the argument $x$. Assuming
$P_{i-1}a=0$ and $P_{i-1}P_{i-1}^\tn=I_n$, we obtain
\[
 P_{i-1}b=P_{i-1}(a+b)=(1+\langle a,b\rangle)w_i.
\]
Thus $P_i b=0$. In the expansion of $P_iP_i^\tn$ the cross terms
cancel the quadratic term because $|a+b|^2=2(1+\langle a,b\rangle)$.
The rows of $P_i$ therefore form an orthonormal basis of $b^\perp$.
By induction, for $i\ge1$ and $v\in\R^{n+1}$,
\begin{equation}\label{eq:isometry}
 P_i u_i=0,\qquad P_iP_i^\tn=I_n,\qquad
 |P_iv|^2=|v|^2-|\langle u_i,v\rangle|^2,\qquad |w_i|\le C_n\gamma.
\end{equation}

\begin{lemma}\label{lem:frame}
For every $i\ge1$ and $x,z\in E$ with $h=|x-z|\le r_i$,
\begin{equation}\label{eq:framebound}
 \|P_i(x)-P_i(z)\|+|w_i(x)-w_i(z)|\le C_n\gamma h/r_i.
\end{equation}
\end{lemma}

\begin{proof}
Write $M_j=\|P_j(x)-P_j(z)\|$. For $1\le j\le i$ set
\[
 \Delta_j=u_j-u_{j-1},\qquad
 s_j=u_{j-1}+u_j,\qquad
 d_j=1+\langle u_{j-1},u_j\rangle .
\]
Since $h\le r_j$, \eqref{eq:increments} gives
\[
 |\Delta_j(x)-\Delta_j(z)|+|s_j(x)-s_j(z)|+|d_j(x)-d_j(z)|
 \le C_n\gamma h/r_j.
\]
Since $w_j=P_{j-1}\Delta_j/d_j$, the term containing the
difference of the frames is bounded by
$M_{j-1}|\Delta_j(x)|/d_j(x)\le C_n\gamma M_{j-1}$.
The other terms are bounded by $C_n\gamma h/r_j$ because
$d_j\ge1$ and $\|P_{j-1}\|=1$. Comparing the updates
$P_j=P_{j-1}-w_js_j^\tn$ at $x$ and $z$ now gives
\[
 \begin{aligned}
& |w_j(x)-w_j(z)|\le C_n\gamma M_{j-1}+C_n\gamma h/r_j,\\
 &M_j\le (1+C_n\gamma)M_{j-1}+C_n\gamma h/r_j .
 \end{aligned}
\]
Choose $\gamma_n$ so that $1+C_n\gamma_n\le3/2$. Since $M_0=0$ and $r_j=2^{i-j}r_i$, iteration gives
\[
 M_i\le C_n\gamma\frac{h}{r_i}\sum_{j=1}^i(3/4)^{i-j}
 \le 4C_n\gamma\frac{h}{r_i}.
\]
Applying the same bound to $M_{i-1}$ and using $M_0=0$ when
$i=1$ gives the asserted estimate for $w_i$ as well.
\end{proof}

\Needspace{8\baselineskip}
\subsection{The quadratic closing error on triangles}\label{subsec:triangles}

Choose one orientation $x\to y$ for each unordered pair of
distinct points in $E$. Write $v=y-x$, $\ell=|v|$, and let
$k\ge1$ be the unique index with $r_k/2<\ell\le r_k$.
By \eqref{eq:normal3} and \eqref{eq:increments},
\begin{equation}\label{eq:vertical}
 |\langle u_i(x),v\rangle|\le C_n\gamma(1+k-i)\ell
 \qquad(0\le i\le k).
\end{equation}
Indeed, the estimate at $k$ uses $r_k<2\ell$, and the earlier scales follow
by summing normal increments. Define the antisymmetric edge vectors
\begin{equation}\label{eq:edges}
 a_{xy}=\ell\,\frac{P_k(x)v}{|P_k(x)v|},\qquad a_{yx}=-a_{xy},\qquad a_{xx}=0 .
\end{equation}
By \eqref{eq:isometry} and \eqref{eq:vertical} at $i=k$, $|P_k(x)v|\ge\ell/2$ for small $\gamma$, and
\begin{equation}\label{eq:normalize}
 |a_{xy}-P_k(x)v|=
 \frac{|\langle u_k(x),v\rangle|^2}{\ell+|P_k(x)v|}
 \le C_n\gamma^2\ell .
\end{equation}

To compare edges of different lengths, we transport them to a
common frame. Each change of frame in \eqref{eq:frame} contributes
a factor of order $\gamma$ through $w_i$ and another through the
normal component of the chord in \eqref{eq:vertical}.

\begin{lemma}\label{lem:triangle}
For $x,y,z\in E$, let $R=\diam\{x,y,z\}$. Then
\begin{equation}\label{eq:triangle}
 |a_{xy}+a_{yz}+a_{zx}|\le C_n\gamma^2 R.
\end{equation}
\end{lemma}

\begin{proof}
The case $R=0$ is immediate. Fix a vertex $p$ of the triangle
and choose $j\ge1$ with $r_j/2<R\le r_j$. We compare each nonzero
edge in its chosen orientation with its image under $P_j(p)$.
For an edge $v=y-x$ as above, $k\ge j$. Write $s_i=u_{i-1}+u_i$.
Summing \eqref{eq:frame} at $x$ and using \eqref{eq:isometry}
and \eqref{eq:vertical} gives
\begin{equation}\label{eq:scale}
 |(P_k(x)-P_j(x))v|
 \le C_n\gamma^2\ell\sum_{i=j+1}^{k}(2+k-i)
 \le C_n\gamma^2\ell(1+k-j)^2 .
\end{equation}
It remains to compare frames at different vertices at scale $r_j$.
The operator norm bound \eqref{eq:framebound} alone gives only
one factor of $\gamma$. To retain the second factor, apply the
difference of the updates directly to $v$. For $1\le i\le j$,
\[
 \begin{aligned}
 &\big[(P_i(x)-P_{i-1}(x))-(P_i(p)-P_{i-1}(p))\big]v\\
 &\qquad\quad=-(w_i(x)-w_i(p))\langle s_i(x),v\rangle
        -w_i(p)\langle s_i(x)-s_i(p),v\rangle .
 \end{aligned}
\]
Put $h=|x-p|\le R\le r_j$. By \eqref{eq:framebound} and
\eqref{eq:vertical}, the first term has norm at most
$C_n\gamma^2\ell(2+k-i)h/r_i$. By \eqref{eq:isometry} and
\eqref{eq:increments}, the second has norm at most
$C_n\gamma^2\ell h/r_i$. Since $h/r_i\le2^{i-j}$, we use
\[
 \sum_{i=1}^j(2+k-i)2^{i-j}
 =\sum_{a=0}^{j-1}(2+k-j+a)2^{-a}
 \le 2(2+k-j)+2.
\]
The initial frames coincide. Summing the updates therefore gives
\[
 |(P_j(x)-P_j(p))v|\le C_n\gamma^2\ell(1+k-j).
\]
Together with \eqref{eq:normalize} and \eqref{eq:scale}, this yields
\begin{equation}\label{eq:common}
 |a_{xy}-P_j(p)(y-x)|\le C_n\gamma^2\ell(1+k-j)^2
 \le C_n\gamma^2R .
\end{equation}
Indeed, $\ell\le r_k=2^{j-k}r_j<2^{1+j-k}R$, and
$\sup_{s\ge0}2^{-s}(1+s)^2<\infty$. This bound is uniform in
the length of the shortest edge. By antisymmetry,
\eqref{eq:common} holds in either orientation. Summing around
the triangle proves \eqref{eq:triangle}, since
\[
 P_j(p)\big((y-x)+(z-y)+(x-z)\big)=0.\qedhere
\]
\end{proof}

\Needspace{8\baselineskip}
\subsection{From triangles to cycles and flows}\label{subsec:flows}

\begin{proof}[Proof of Theorem~\ref{th:size}]
Consider a chain $v_0,\ldots,v_m$ of points in $E$, where
$m\ge1$, and let $L=\sum_{i=0}^{m-1}|v_{i+1}-v_i|$. Split each
subchain $v_i,\ldots,v_j$ with $j-i\ge2$ at
$s=\lfloor(i+j)/2\rfloor$ and continue until only single edges
remain. Lemma~\ref{lem:triangle} gives
\[
 |a_{v_i v_s}+a_{v_s v_j}-a_{v_i v_j}|
 \le C_n\gamma^2\sum_{\ell=i}^{j-1}|v_{\ell+1}-v_\ell|.
\]
Indeed, the diameter of the triangle is at most the length of
the subchain. At each level of the subdivision the subchains use
disjoint sets of edge indices, so their lengths sum to at most
$L$. After at most $\lceil\log_2 m\rceil$ levels, each subchain
has only one edge. Summing the errors and canceling the
intermediate terms gives
\begin{equation}\label{eq:polygon}
 \left|\sum_{i=0}^{m-1}a_{v_i v_{i+1}}-a_{v_0v_m}\right|
 \le C_n\gamma^2 L\,\lceil\log_2m\rceil .
\end{equation}
For a simple directed cycle we have $v_m=v_0$ and $m\le N$, so
the endpoint term in \eqref{eq:polygon} vanishes.

Let $b$ be a divergence-free vector flow and fix a coordinate $j$.
For this coordinate alone, reverse every edge with $b_{e,j}<0$
and assign each edge weight $|b_{e,j}|$. The resulting scalar flow
is nonnegative and has zero divergence. Following positive edges
until a vertex first repeats gives a simple directed cycle.
Subtract the smallest weight on the cycle from all its edges.
This preserves balance and removes at least one positive edge.
Iteration yields a decomposition into positive multiples of
simple directed cycles, with weighted total length
$\sum_e d_e|b_{e,j}|$.

Since reversing an edge changes the sign of $a_e$, applying
\eqref{eq:polygon} to these cycles and summing over $j$ gives
\[
 \begin{aligned}
 \left|\sum_e\langle a_e,b_e\rangle\right|
 &\le C_n\gamma^2\lceil\log_2 N\rceil
                   \sum_e d_e\sum_{j=1}^n|b_{e,j}|\\
 &\le C_n\gamma^2\log N\sum_e d_e|b_e|.
 \end{aligned}
\]
Here we used $\sum_{j=1}^n|b_{e,j}|\le\sqrt n\,|b_e|$ and
$\lceil\log_2 N\rceil\le2\log N/\log 2$. The edge vectors in
\eqref{eq:edges} have the prescribed lengths, so \eqref{eq:dual}
gives \eqref{eq:size}. When $\theta=C_n\gamma^2\log N<1$, a
minimizer in \eqref{eq:rel} satisfies \eqref{eq:main-finite}.
The lower bound there is positive for distinct points, so the
minimizer is injective.
\end{proof}

\Needspace{8\baselineskip}
\subsection{The number of points needed to detect distortion}\label{subsec:witness}

\begin{corollary}\label{cor:witness}
Let $H>1$ and $0<\gamma=\gamma(\Gamma)\le\gamma_n$.
If $D(\Gamma)>H$, then some finite set $E\subset\Gamma$ admits
no $H$-bi-Lipschitz embedding into $\R^n$. Every such set satisfies
\begin{equation}\label{eq:witness}
 |E|>\exp\left(\frac{H^2-1}{C_n(H^2+1)\gamma(\Gamma)^2}\right).
\end{equation}
Here $C_n$ is the constant in \eqref{eq:size}.
\end{corollary}
\begin{proof}
Existence follows from Lemma~\ref{lem:compact} with $a=H^{-1}$
and $b=H$. For every such $E$, \eqref{eq:detect} and
\eqref{eq:size} give
\[
 \frac{H^2-1}{H^2+1}<\beta_n(E)\le C_n\gamma^2\log |E|.
\]
Solving for $|E|$ gives \eqref{eq:witness}.
\end{proof}

\step{No uniform upper bound.}The minimum cardinality in
Corollary~\ref{cor:witness} can be arbitrarily large even when
both geometric constants are fixed. More precisely, for every
$H>1$ and $\gamma_0>0$ there are
$0<\alpha_*\le\gamma_*<\min\{\gamma_0,\gamma_n\}$ such that for
each integer $N\ge2$ there is a smooth hypersurface $\Sigma$ with
\[
 \mathcal N(\Sigma)=\alpha_*,\qquad \gamma(\Sigma)=\gamma_*,
 \qquad D(\Sigma)>H,
\]
on which every subset of at most $N$ points admits an
$H$-bi-Lipschitz embedding into $\R^n$.

In the proof of Theorem~\ref{thm:main-obstruction}\textup{(ii)},
choose
\[
 0<\tau<\min\left\{\frac18,\frac{\gamma_0}{4},
                  \frac{\gamma_n}{4},\frac{H-1}{2H}\right\},
 \qquad K=(1-2\tau)^{-1}<H .
\]
Fix the graph $G$ there, so that $\alpha_*=\mathcal N(G)$ and
$\gamma_*=\gamma(G)$ are independent of $N$. We work before
the final dilation, which preserves all the constants in question.

Given $N$, choose $\eps$ sufficiently small that
$\gamma(\Gamma_{\eps,m})<\alpha_*/2$ for every $m$ and
\[
 C_n\gamma(\Gamma_{\eps,m})^2\log N
 \le \frac{(H/K)^2-1}{(H/K)^2+1}
 \qquad(m\ge1).
\]
This is possible by \eqref{eq:main-small-chordarc}. The separation
argument in Section~\ref{subsec:exact-chordarc-normalization} gives
both prescribed constants on the modified surfaces
$\widetilde\Gamma_m$. By \eqref{eq:normalization-chord-perturbation}
and $1+2\tau\le K$, the maps
$T_m:\Gamma_{\eps,m}\to\widetilde\Gamma_m$ are $K$-bi-Lipschitz.

For $E\subset\widetilde\Gamma_m$ with $2\le|E|\le N$, the set
$T_m^{-1}(E)$ admits an $(H/K)$-bi-Lipschitz embedding by
\eqref{eq:size} and \eqref{eq:detect}. Composing it with
$T_m^{-1}|_E$ gives the required embedding of $E$. Finally,
by \eqref{eq:main-sharp-growth} we can choose $m$ so large that
$D(\Gamma_{\eps,m})>KH$. Taking $\Sigma=\widetilde\Gamma_m$ gives
$D(\Sigma)\ge K^{-1}D(\Gamma_{\eps,m})>H$.

\Needspace{8\baselineskip}
\subsection{A regular simplex on a smooth graph}\label{subsec:quadratic}

\begin{namedprop}[Optimality of the quadratic dependence]\label{prop:quadratic}
For every $n\ge2$ there exist $c_n,C_n,t_n>0$ such that for every $0<t\le
t_n$ there are a smooth graph $\Sigma_t\subset\R^{n+1}$ and a subset
$E_t\subset\Sigma_t$ of $n+2$ points satisfying
\begin{equation}\label{eq:quadratic}
 \gamma(\Sigma_t)\le C_nt,\qquad \beta_n(E_t)\ge c_nt^2.
\end{equation}
The graphs coincide with $\Pi$ outside a fixed compact set. Consequently
the factor $\gamma^2$ in \eqref{eq:size} cannot be replaced by
$o(\gamma^2)$ even for $N=n+2$.
\end{namedprop}
\begin{proof}
Let $v_1,\ldots,v_{n+1}$ be the vertices of a regular simplex
in $\R^n$ centered at the origin with circumradius one. Thus
$\langle v_i,v_j\rangle=-1/n$ for $i\ne j$. Choose a fixed
$\psi\in C_c^\infty(B^n(0,1/2))$ with $\psi(0)=1$ and let
$\Sigma_t$ be the graph of $t\psi$ for $0<t\le1/\sqrt n$.
Its upward unit normal differs from $e_{n+1}$ by at most $C_nt$,
and the vertical component of each chord is at most $C_nt$ times
its length. Equations~\eqref{eq:normal-oscillation} and
\eqref{eq:chord-flatness} give $\gamma(\Sigma_t)\le C_nt$.
Since the normal is continuous and nonconstant,
$\gamma(\Sigma_t)>0$. Set
\[
 E_t=\{(0,t),(v_1,0),\ldots,(v_{n+1},0)\}\subset\Sigma_t .
\]
Index these points by $0,1,\ldots,n+1$ in the displayed order
and denote their distances by $d_{ij}$. The Gram matrix of the
vectors $(v_i,-t)$ based at $(0,t)$ is
\[
 G=\bigl(\langle v_i,v_j\rangle+t^2\bigr)_{i,j=1}^{n+1}
  =\frac{n+1}{n}I_{n+1}
   +\left(t^2-\frac1n\right)\mathbf 1\mathbf 1^\tn ,
 \qquad \mathbf 1=(1,\ldots,1)^\tn .
\]
Its eigenvalues are $(n+1)t^2$ on the span of $\mathbf 1$ and
$(n+1)/n$ on its orthogonal complement. Let $g:E_t\to\R^n$
attain $\delta=\beta_n(E_t)<1$, as established in
Section~\ref{sec:dual}. Write $d'_{ij}$ for the distances between
the images and $G'$ for the Gram matrix based at $g(0,t)$.
The $n+1$ image vectors lie in $\R^n$, so $G'$ is singular.
Since $d_{ij}\le2$, we have
\[
 |(d'_{ij})^2-d_{ij}^2|\le(2\delta+\delta^2)d_{ij}^2\le12\delta .
\]
By polarization, $2G_{ij}=d_{0i}^2+d_{0j}^2-d_{ij}^2$, with the
same identity for $G'$. Thus each entry changes by at most
$18\delta$, and $\|G-G'\|\le18(n+1)\delta$. For a unit vector
$\xi\in\ker G'$, the bound $t^2\le1/n$ gives
\[
 (n+1)t^2\le\langle G\xi,\xi\rangle
 =\langle(G-G')\xi,\xi\rangle
 \le\|G-G'\|\le18(n+1)\delta.
\]

Hence $\beta_n(E_t)\ge t^2/18$, proving \eqref{eq:quadratic}
with $c_n=1/18$ and $t_n=1/\sqrt n$. Since
$0<\gamma(\Sigma_t)\le C_nt$, an error bound of order
$o(\gamma^2)$ for $N=n+2$ would give $\beta_n(E_t)=o(t^2)$,
a contradiction.
\end{proof}

Proposition~\ref{prop:quadratic} establishes the sharpness of the
exponent of $\gamma$. Our argument does not determine whether
the factor $\log N$ in \eqref{eq:size} is optimal. A related
question is whether the lower bound in \eqref{eq:witness} can
be attained up to a constant in the exponent. For fixed $H>1$,
do there exist hypersurfaces with arbitrarily small
$\gamma(\Gamma)>0$ that contain a set of at most
$\exp(C_{n,H}/\gamma(\Gamma)^2)$ points admitting no
$H$-bi-Lipschitz embedding into $\R^n$?

\section{Finite metric criteria and sparse tests}\label{sec:metric}

We first characterize the optimal distortion of an embedding into
$\ell_\infty^n$ by cyclic inequalities on finite subsets. We then
prove Theorem~\ref{th:sparse-test} by constructing a graph on each
finite set for which bounds on the edges imply bounds on all pairs.
Combining the two arguments gives a criterion involving only edge
lengths and cycles in these graphs. Throughout this section, $(X,d)$
satisfies the assumptions of Section~\ref{subsec:compact}.

\Needspace{8\baselineskip}
\subsection{Cyclic inequalities and Lipschitz coordinates}\label{sec:cycle}

An isometric embedding of a finite metric space into $\ell_\infty^n$
amounts to a choice of $n$ real-valued $1$-Lipschitz functions such
that each distance is attained by at least one coordinate
\cite{PSZ}. To allow distortion $K$, we require only that some
coordinate separate each pair by at least $1/K$ times its distance.
The following lemma treats a single coordinate. When $Y$ is finite
and $w=d$, it recovers the cyclic criterion of Gordon and
Petrov~\cite[Theorem~3]{GP}, with the opposite orientation convention.

\begin{lemma}\label{lem:potential}
Let $(Y,d)$ be a nonempty metric space, let $\mathcal A$ be a set
of ordered pairs of distinct points of $Y$, and let
$w:\mathcal A\to[0,\infty)$. There exists a $1$-Lipschitz function
$u:Y\to\R$ satisfying
\[
 u(q)-u(p)\ge w(p,q)\qquad ((p,q)\in\mathcal A)
\]
if and only if
\begin{equation}\label{eq:reward}
 \sum_{i=1}^k w(p_i,q_i)\le\sum_{i=1}^k d(q_i,p_{i+1}),
 \qquad p_{k+1}=p_1,
\end{equation}
for every finite list $(p_1,q_1),\ldots,(p_k,q_k)$ in $\mathcal A$,
with repetitions allowed. If $Y$ is finite, it suffices to test
$1\le k\le |Y|$.
\end{lemma}

\begin{proof}
If $u$ exists, cyclic reindexing gives
\[
 \sum_{i=1}^k w(p_i,q_i)
 \le\sum_{i=1}^k\bigl(u(q_i)-u(p_i)\bigr)
 =\sum_{i=1}^k\bigl(u(q_i)-u(p_{i+1})\bigr)
 \le\sum_{i=1}^k d(q_i,p_{i+1}).
\]

Conversely, allow a step $x\to y$ of weight $-d(x,y)$ for every
ordered pair, and an additional step of weight $w(p,q)$ for every
$(p,q)\in\mathcal A$. Suppose a closed walk uses the additional
steps $(p_i,q_i)$, $1\le i\le k$, in cyclic order. By the triangle
inequality, the intervening steps from $q_i$ to $p_{i+1}$ have
total weight at most $-d(q_i,p_{i+1})$. Thus \eqref{eq:reward}
makes the weight of the walk nonpositive. This is immediate if
there are no additional steps. When $Y$ is finite, any positive
closed walk would contain a positive simple cycle, which uses at
most $|Y|$ steps. This proves the stated restriction on $k$.

Fix $o\in Y$ and let $u(x)$ be the supremum of the weights of all
finite walks from $o$ to $x$. The direct step gives the lower bound
below, and appending the return step $x\to o$ gives the upper bound.
\[
 -d(o,x)\le u(x)\le d(o,x).
\]
Appending a step $x\to y$ of weight $a$ gives $u(y)\ge u(x)+a$.
The steps of weight $-d(x,y)$ in both directions make $u$
$1$-Lipschitz, and the additional steps give the prescribed
increments.
\end{proof}

For a finite metric space $E$ with $|E|\ge2$, orient each edge of
the complete graph on $E$ and assign it a color in $\{1,\ldots,n\}$.
The colors label coordinates, so adjacent edges may have the same
color. Let $K_n(E)$ be the least $K\ge1$ for which some assignment
satisfies
\begin{equation}\label{eq:cycle}
 \sum_{i=1}^k d(p_i,q_i)\le K\sum_{i=1}^k d(q_i,p_{i+1}),
 \qquad p_{k+1}=p_1,
\end{equation}
for every ordered list of $1\le k\le |E|$ directed edges
$(p_i,q_i)$ of a single color. Repetitions are allowed, and the
connecting pairs $(q_i,p_{i+1})$ carry no restrictions on color
or direction.

\begin{figure}[!htb]
\centering
\begin{tikzpicture}[font=\small,scale=.96, line join=round,line cap=round,
 active/.style={PathInk,line width=1.1pt,-{Stealth[length=5pt,width=4pt]},shorten >=2.1pt},
 jump/.style={BallInk,line width=.7pt,dash pattern=on 3pt off 2pt,-{Stealth[length=4pt,width=3pt]},shorten >=2.2pt},
 vertexdot/.style={circle,fill=PathInk,inner sep=1.7pt}]
 \foreach \i in {0,1}{
 \begin{scope}[xshift=\i*7.65cm]
 \coordinate (p) at (0,1.35); \coordinate (q) at (5,1.35);
 \coordinate (s) at (5*\i,0); \coordinate (t) at (5-5*\i,0);
 \draw[jump] (q)--(s); \draw[jump] (t)--(p);
 \draw[active] (p)--(q) node[midway,above] {$L$};
 \draw[active] (s)--(t);
 \node[vertexdot,label=above left:$p_1$] at(p) {};
 \node[vertexdot,label=above right:$q_1$] at(q) {};
 \node[vertexdot,label=below:$p_2$] at(s) {};
 \node[vertexdot,label=below:$q_2$] at(t) {};
 \ifnum\i=1
 \node[text=BallInk] at(5.33,.675) {$h$};
 \node at(2.5,-.63) {$L/h$};
 \else
 \node at(2.5,-.63) {$L/\sqrt{L^2+h^2}$};
 \fi
 \end{scope}}
\end{tikzpicture}
\caption{Two edges of the same color form opposite sides of a
rectangle of width $L$ and height $h$. The dashed segments join
$q_i$ to $p_{i+1}$ cyclically. The numbers below the diagrams are
the ratios of the two sums in \eqref{eq:cycle} for this list of
two edges. Reversing the lower edge changes the total connecting
length from $2\sqrt{L^2+h^2}$ to $2h$.}\label{fig:pair}
\end{figure}
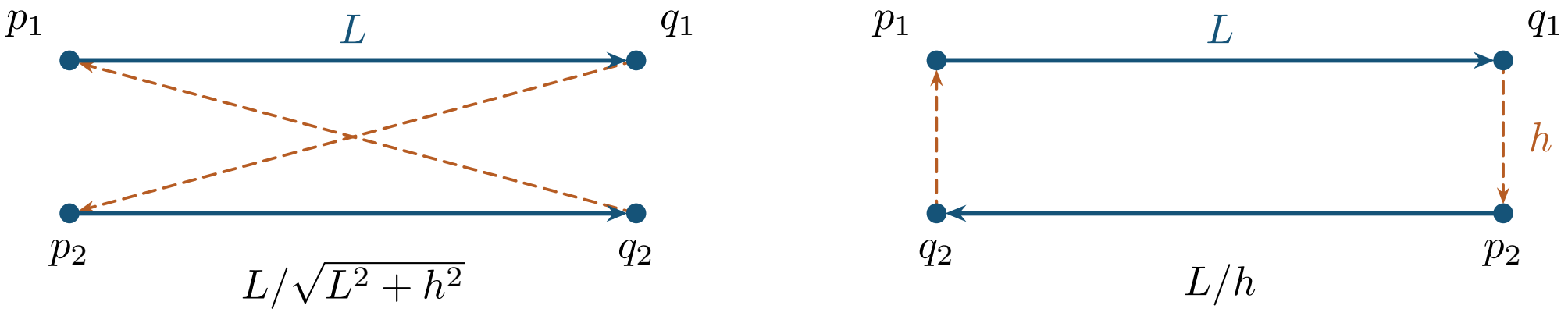

To see that some finite $K$ works, take a $1$-Lipschitz injection
$u:E\to\R$, orient every edge in the direction of increase and
give all edges the same color. Apply Lemma~\ref{lem:potential}
with $w=d/K$, where $K=\Lip(u^{-1})$. Since there are finitely
many assignments and each yields finitely many closed inequalities
in $K$, the least admissible value is attained. Put
\[
 K_n(X)=\sup_{\substack{E\subset X\\2\le |E|<\infty}}K_n(E).
\]
Figure~\ref{fig:pair} illustrates the role of the orientation in
\eqref{eq:cycle}.

\begin{theorem}\label{th:main}
For every finite metric space $E$ with at least two points,
$K_n(E)$ is the minimum of $\Lip(f)\Lip(f^{-1})$ over injections
$f:E\to\ell_\infty^n$. For $X$ as above, $K_n(X)$ is the infimum
of the same product over bi-Lipschitz homeomorphisms of $X$ onto
$\ell_\infty^n$, and
\begin{equation}\label{eq:comparison}
 \frac{K_n(X)}{\sqrt n}\le D(X)^2\le\sqrt n\,K_n(X).
\end{equation}
In particular, a family of such spaces admits a uniform bi-Lipschitz
bound for parametrizations by $\R^n$ if and only if a common $K$
works in \eqref{eq:cycle} on all finite subsets. The assignments
may be chosen separately on each subset.
\end{theorem}

\begin{proof}
Given an injection $f:E\to\ell_\infty^n$, rescale it to have
Lipschitz constant one and let $K$ be the Lipschitz constant of
its inverse after rescaling. For each pair, choose a coordinate
$j$ attaining the maximum absolute difference and orient the pair
in the direction of increase of $f_j$. On every edge $(p,q)$ of
color $j$ we have
\[
 f_j(q)-f_j(p)=\|f(q)-f(p)\|_\infty\ge d(p,q)/K .
\]
Applying Lemma~\ref{lem:potential} to each coordinate gives
\eqref{eq:cycle}, so $K_n(E)\le K$.

Conversely, suppose an assignment satisfies \eqref{eq:cycle} for
some $K\ge1$. Apply Lemma~\ref{lem:potential} on $E$ to each color
with $w(p,q)=d(p,q)/K$. All the resulting coordinates are
$1$-Lipschitz, and the assigned coordinate gives the lower bound
for each pair. Thus the map $f_E$ formed by these coordinates
satisfies
\begin{equation}\label{eq:finite}
 K^{-1}d(x,y)\le\|f_E(x)-f_E(y)\|_\infty\le d(x,y)
 \qquad(x,y\in E).
\end{equation}
Taking $K=K_n(E)$ proves the finite assertion.

Restricting a global parametrization to finite subsets gives
$K_n(X)\le\Lip(f)\Lip(f^{-1})$. Conversely, if $K=K_n(X)<\infty$,
then \eqref{eq:finite} holds on each finite subset. The proof of
Lemma~\ref{lem:compact} applies verbatim to $\ell_\infty^n$, since
its closed bounded balls are compact and its topology is Euclidean.
It gives a homeomorphism onto $\ell_\infty^n$ with the same bounds.
Finally,
\[
 \|v\|_\infty\le |v|\le\sqrt n\,\|v\|_\infty
 \qquad(v\in\R^n).
\]
Changing the target norm in either direction therefore increases
the product of the Lipschitz constants by at most a factor of
$\sqrt n$. Equation~\eqref{eq:balanced-distortion} now gives
\eqref{eq:comparison}.
\end{proof}

\Needspace{8\baselineskip}
\subsection{A sparse finite test}\label{subsec:sparse}

We construct the graph in Theorem~\ref{th:sparse-test} for any
finite set $E\subset\R^{n+1}$ with $N=|E|\ge2$. We use the chord
distance throughout this subsection.

\step{Construction of the graph.}Choose $x_1\in E$ arbitrarily.
For $i\ge2$, choose $x_i$ among the remaining points to maximize
the distance to $\{x_1,\ldots,x_{i-1}\}$, breaking ties arbitrarily.
Set
\[
 \lambda_1=\infty,\qquad
 \lambda_i=\dist(x_i,\{x_1,\ldots,x_{i-1}\})\quad(2\le i\le N).
\]
For $0<\rho\le1/16$, join $x_i$ to $x_j$ with $j<i$ whenever
\[
 |x_i-x_j|\le(\rho^{-1}+2)\lambda_i.
\]
Denote the resulting graph by $G_\rho(E)$. Its construction uses
only the distances in $E$. Every $x_i$ with $i\ge2$ is joined to
a nearest earlier point, so the graph is connected.

The choice of $x_i$ makes the sequence $(\lambda_i)$ nonincreasing.
If $j<k<i$, then $|x_j-x_k|\ge\lambda_k\ge\lambda_i$. Hence the
open balls of radius $\lambda_i/2$ centered at the earlier
neighbors of $x_i$ are disjoint and lie in
$B(x_i,(\rho^{-1}+5/2)\lambda_i)$. Comparing volumes in
$\R^{n+1}$ bounds the number of these neighbors by
$(2/\rho+5)^{n+1}$. Counting each edge at its later endpoint gives
at most $(2/\rho+5)^{n+1}N$ edges.

\step{From edges to all pairs.}Let $K\ge1$, $0<\tau\le1$ and
$\rho=\tau/(16K)$. Suppose that a map $f$ from $E$ into a normed
space satisfies
\[
 K^{-1}|x-y|\le\|f(x)-f(y)\|\le |x-y|
 \qquad(xy\in G_\rho(E)).
\]
We claim that
\begin{equation}\label{eq:sparse-transfer}
 \frac{|x-y|}{K(1+\tau)}\le\|f(x)-f(y)\|\le(1+\tau)|x-y|
 \qquad(x,y\in E).
\end{equation}

Fix distinct $x,y\in E$ and put $r=|x-y|$. Let $i$ be the largest
index with $\lambda_i\ge\rho r$. If $i<N$, the maximum distance
from a point of $E$ to $\{x_1,\ldots,x_i\}$ is
$\lambda_{i+1}<\rho r$. If $i=N$, this distance is zero. Thus
we can choose $x',y'$ in this initial segment with
$|x-x'|,|y-y'|\le\rho r$. Then
\[
 0<(1-2\rho)r\le |x'-y'|\le (1+2\rho)r=(\rho^{-1}+2)\rho r.
\]
The later of $x'$ and $y'$ has insertion distance at least
$\rho r$, so $x'y'$ is an edge of $G_\rho(E)$.

Let $L$ be the maximum of $\|f(x)-f(y)\|/|x-y|$ over all distinct
pairs in $E$. Applying the edge bound to $x'y'$ and the definition
of $L$ to the two remaining pairs gives
\[
 \|f(x)-f(y)\|\le L\bigl(|x-x'|+|y-y'|\bigr)+|x'-y'|
 \le (2\rho L+1+2\rho)r.
\]
Taking the maximum and using $\rho\le\tau/16$ yields
\[
 L\le\frac{1+2\rho}{1-2\rho}\le 1+\tau\le2.
\]
For the lower bound, the reverse triangle inequality gives
\[
 \begin{aligned}
 \frac{\|f(x)-f(y)\|}{r}
 &\ge\frac{1-2\rho}{K}-2\rho L
 \ge\frac{1-6K\rho}{K}\\
 &=\frac{1-3\tau/8}{K}\ge\frac1{K(1+\tau)} .
 \end{aligned}
\]
The last step follows from $(1-3\tau/8)(1+\tau)\ge1$ for
$0<\tau\le1$. This proves \eqref{eq:sparse-transfer}.

\begin{proof}[Proof of Theorem~\ref{th:sparse-test}]
For each finite $E\subset\Gamma$ with $|E|\ge2$, take
$G_{H,\tau}(E)=G_{\tau/(16H^2)}(E)$. The preceding count gives at
most $(32H^2/\tau+5)^{n+1}|E|$ edges. If $D(\Gamma)\le H$, the
attainment argument following \eqref{eq:finite-product} gives an
$H$-bi-Lipschitz homeomorphism from $\Gamma$ onto $\R^n$.
Its restrictions satisfy \eqref{eq:edge-test}.

Conversely, suppose that \eqref{eq:edge-test} holds on each graph.
The map $f=g_E/H$ has distance ratios between $H^{-2}$ and $1$
on the edges. Applying \eqref{eq:sparse-transfer} with $K=H^2$
and multiplying by $H$ gives
\[
 \frac{|x-y|}{(1+\tau)H}\le |g_E(x)-g_E(y)|
 \le (1+\tau)H|x-y|\qquad(x,y\in E).
\]
Lemma~\ref{lem:compact} gives a global parametrization with the
same bounds.
\end{proof}

We now combine the graph construction with the cyclic criterion.
Fix $K\ge1$ and orient and color the edges of $G_{1/(16K)}(E)$
as in Section~\ref{sec:cycle}. Write $d_e=|x-y|$ for $e=xy$.
For a simple cycle $C$ with a chosen direction of traversal, let
$C_j^+$ be the set of edges of color $j$ traversed in their
assigned direction.

\begin{proposition}\label{pr:sparse}
Let $\mathcal F$ be a nonempty family of sets $X\subset\R^{n+1}$
that satisfy the assumptions of Section~\ref{subsec:compact}
with the chord distance. Then $\sup_{X\in\mathcal F}D(X)<\infty$
if and only if there exists $K\ge1$ such that for every
$X\in\mathcal F$ and every finite $E\subset X$ with $|E|\ge2$,
the edges of $G_{1/(16K)}(E)$ can be oriented and assigned colors
in $\{1,\ldots,n\}$ so that
\begin{equation}\label{eq:sparse}
 \sum_{e\in C_j^+}d_e\le K\sum_{e\in C\setminus C_j^+}d_e
\end{equation}
for every color $j$ and both directions of traversal of each
simple cycle $C$. Each graph has at most $(32K+5)^{n+1}|E|$
edges, and the condition implies $D(X)^2\le4\sqrt n\,K$ for
all $X\in\mathcal F$.
\end{proposition}

\begin{proof}
Suppose first that $D(X)\le H$ for all $X\in\mathcal F$. Take
$K=\sqrt n\,H^2$. By Theorem~\ref{th:main}, $K_n(E)\le K_n(X)\le K$.
Choose $f_E$ as in \eqref{eq:finite}. Color each graph edge by
a coordinate attaining the maximum absolute difference and orient
it in the direction of increase of that coordinate. Along a
traversal of $C$, the $j$th coordinate increases by at least
$d_e/K$ on each edge of $C_j^+$ and changes by at least $-d_e$
on each remaining edge. Its total increment is zero, proving
\eqref{eq:sparse}.

Conversely, fix an assignment satisfying \eqref{eq:sparse}.
For each color $j$, allow both directions of every graph edge
$e=xy$ and give the step $x\to y$ weight
\[
 w_j(x,y)=
 \begin{cases}
 d_e/K,&\text{if $e$ has color $j$ and is oriented from $x$ to $y$},\\
 -d_e,&\text{otherwise}.
 \end{cases}
\]
By \eqref{eq:sparse}, each traversal of a simple cycle has
nonpositive weight. An immediate reversal also has nonpositive
weight since $K\ge1$. Decomposing a closed walk at repeated
vertices therefore shows that every closed walk has nonpositive
weight.

Fix a vertex $o$. As in Lemma~\ref{lem:potential}, let $u_j(x)$
be the supremum of the weights of walks from $o$ to $x$, now
using only graph edges. Connectivity gives a walk to $x$ and
a fixed return walk to $o$. Appending the latter bounds the
weight of every walk to $x$ from above, so $u_j(x)$ is finite.
On each edge $e=xy$, appending one step in either direction gives
\[
 w_j(x,y)\le u_j(y)-u_j(x)\le -w_j(y,x).
\]
Thus each coordinate changes by at most $d_e$ in absolute value,
and the assigned coordinate changes by at least $d_e/K$.
Consequently $f=(u_1,\ldots,u_n)$ satisfies
\[
 d_e/K\le\|f(x)-f(y)\|_\infty\le d_e
 \qquad(e=xy\in G_{1/(16K)}(E)).
\]
Apply \eqref{eq:sparse-transfer} with $\tau=1$ in the maximum norm.
Passing to the Euclidean norm gives
\[
 \frac{|x-y|}{2K}\le |f(x)-f(y)|\le2\sqrt n\,|x-y|
 \qquad(x,y\in E).
\]
Lemma~\ref{lem:compact} yields $D(X)^2\le4\sqrt n\,K$.
The edge count follows from the construction with $\rho=1/(16K)$.
\end{proof}

For a fixed orientation and coloring, checking \eqref{eq:sparse}
amounts to excluding positive cycles in the $n$ weighted directed
graphs above. A graph with $m$ edges has $(2n)^m$ possible
assignments.

\section{Geometric consequences and limits of quantitative tests}\label{sec:geometric-refinements}

In this section we prove Theorems~\ref{th:separation}
and~\ref{th:normal-integral}. For the hypersurfaces in
Theorem~\ref{thm:main-obstruction}\textup{(i)}, we show that the
area ratios and the ratios of intrinsic to chord distances are
uniformly close to one, independently of the number of layers.
Together with Theorem~\ref{th:size}, these estimates allow us to
control the distortion on all subsets of any prescribed cardinality
while the optimal global constant tends to infinity. We then
construct smooth graphs for
which the optimal constant tends to one and the square integral
of the normal oscillation at the origin tends to infinity.

\Needspace{8\baselineskip}
\subsection{Area ratios and intrinsic distances}\label{subsec:uniform-area-ratio}

Let $F_m$ be as in Proposition~\ref{prop:induction} and write
$\Gamma_m=F_m(\R^n)$ and $\sigma_m=\HH^n|_{\Gamma_m}$.
All estimates in this subsection are uniform in $m$ and in the
admissible choices of grid generations. We take $0<\eps\le\eps_n$,
decreasing $\eps_n$ in terms of $n$ when necessary.

\begin{proposition}\label{prop:uniform-area-ratio}
For all $m\ge1$, $p\in\Gamma_m$ and $R>0$,
\begin{equation}\label{eq:uniform-area-ratio}
 (1-C_n\eps^2)\omega_nR^n
 \le \sigma_m(B_{\Gamma_m}(p,R))
 \le (1+C_n\eps^2)\omega_nR^n.
\end{equation}
\end{proposition}

\begin{proof}
\step{Distances on a parameter ball.}For any $x\in\R^n$ and $r>0$,
take $j,i,A,s$ as in Lemma~\ref{lem:parameter-affine-comparison}.
Thus $i=\min\{j,m\}$, $A=DF_{j-1}(x)$ and $s^2=w_{j-1}(x)\ge1$.
We first show that
\begin{equation}\label{eq:area-radius-comparison}
 \bigl||F_m(y)-F_m(x)|-s|y-x|\bigr|
 \le C_n\eps^2 r\qquad (y\in\overline B(x,r)).
\end{equation}
Two features of the supports will be useful. First,
$[0,1]^{n-1}\times\{0\}\subset E_\infty$ by
\eqref{eq:persistent-boundaries}. Hence $V_a$ contains the slab
$[0,1]^{n-1}\times(0,\ell_{\kappa_a})$. By
\eqref{eq:layer-support-choice} and
Proposition~\ref{prop:induction}\textup{(iii)}, for $a\ge2$ we have
\[
 \rho_a\le\ell_{\kappa_a}\le\LL^n(V_a)
 \le\eps^2 2^{-a}\min\{1,\rho_{a-1}\}^n
 \le\eps^2 2^{-a}\rho_{a-1}.
\]
Second, on $\overline B(x,r)$ we have
\[
 |w_{j-1}(y)-s^2|\le2\eps^2.
\]
Indeed, let $a$ be the largest index in $\{1,\ldots,j-1\}$
for which $V_a$ meets $\overline B(x,r)$. If there is no such
index, then $w_{j-1}=1$ throughout the ball. If $a=1$, only
$\theta_1$ can contribute. For $a\ge2$, we have
$r<\rho_{j-1}\le\ell_{\kappa_{j-1}}\le\ell_{\kappa_a}$, so for
every $y\in\overline B(x,r)$,
\[
 \dist(y,E_\infty)
 \le 2r+4\sqrt n\,\ell_{\kappa_a}
 <4\sqrt n\,\ell_{\kappa_{a-1}},
\]
where $\ell_{\kappa_{a-1}}\ge42\ell_{\kappa_a}$ by
\eqref{eq:grid-parameters}. Thus $\overline B(x,r)\subset V_{a-1}$.
By \eqref{eq:nested-supports} and
Proposition~\ref{prop:induction}\textup{(i)}, the cutoffs with
indices at most $a-2$ equal one throughout the ball. Those with
indices from $a+1$ to $j-1$ vanish there.
Only $\theta_{a-1}$ and $\theta_a$ can vary in $w_{j-1}$.

Since $0\le w_i-w_{j-1}\le\eps^2$, \eqref{eq:layer-global-metric}
and \eqref{eq:current-layer-affine-derivative} give, on this ball,
\[
 \|(DF_i)^TDF_i-s^2I\|\le4\eps^2,\qquad
 \|DF_i-A\|\le C_n\eps.
\]
For $v=y-x$, put $b(t)=DF_i(x+tv)v$ and
$\bar b=\int_0^1 b(t)\,dt=F_i(y)-F_i(x)$. The variance identity gives
\[
 0\le \int_0^1|b(t)|^2\,dt-|\bar b|^2
 =\int_0^1|b(t)-\bar b|^2\,dt
 \le\int_0^1|b(t)-Av|^2\,dt
 \le C_n\eps^2|v|^2.
\]
It follows that $\bigl||\bar b|^2-s^2|v|^2\bigr|\le C_n\eps^2|v|^2$,
and hence $\bigl||\bar b|-s|v|\bigr|\le C_n\eps^2|v|$ since $s\ge1$.
If $i<m$, then $i=j$, $\rho_j\le r$ and the slab estimate above
together with \eqref{eq:tail-displacement} gives
\[
 \|F_m-F_i\|_\infty
 \le\eps\,2^{-j}\ell_{\kappa_{j+1}}
 \le\eps^3\rho_j\le\eps^3r.
\]
For $i=m$ this difference vanishes. Applying the bound at both
endpoints proves \eqref{eq:area-radius-comparison}.

\step{Area of a surface ball.}Now let $p=F_m(x)$ and choose $r$
by \eqref{eq:ambient-preimage-radius}. As in the proof of
Lemma~\ref{lem:ambient}, a maximizing point has image at distance
$R$ from $p$. Thus \eqref{eq:area-radius-comparison} gives
$|R-sr|\le C_n\eps^2r$. Applying the same estimate throughout
$\overline B(x,r)$ yields
\begin{equation}\label{eq:area-improved-preimage-inclusions}
 B\bigl(x,(1-C_n\eps^2/s)r\bigr)
 \subset F_m^{-1}(B(p,R))
 \subset\overline B(x,r).
\end{equation}
For the inner inclusion we take the constant in the radius larger
than twice the constant in \eqref{eq:area-radius-comparison} and
reduce $\eps_n$ so that the radius is positive.

Since $w_m\ge w_{j-1}\ge s^2-2\eps^2$ on $\overline B(x,r)$,
\eqref{eq:layer-global-metric} implies
\begin{equation}\label{eq:area-pointwise-lower-singular-value}
 \sigma_{\min}(DF_m(y))\ge\sqrt{s^2-3\eps^2}\ge s-C_n\eps^2
 \qquad(y\in\overline B(x,r)).
\end{equation}
With $U$ as in Lemma~\ref{lem:ambient}, we have $DF_m=DF_i$
off $U$. The metric bound for $DF_i$ gives
\begin{equation}\label{eq:area-good-set-upper-singular-value}
 \|DF_m(y)\|\le\sqrt{s^2+4\eps^2}\le s+C_n\eps^2
 \qquad(y\in\overline B(x,r)\setminus U).
\end{equation}
By \eqref{eq:exception-area}, $\int_U J_m\,dy\le\eps^2r^n$.
The area formula and \eqref{eq:area-improved-preimage-inclusions}--%
\eqref{eq:area-good-set-upper-singular-value} now give
\[
 \begin{aligned}
 \omega_n(1-C_n\eps^2/s)^n r^n(s-C_n\eps^2)^n
 &\le \sigma_m(B_{\Gamma_m}(p,R))\le \omega_nr^n(s+C_n\eps^2)^n+\eps^2r^n.
 \end{aligned}
\]
Dividing by $\omega_nR^n$ and using $R/(sr)=1+O_n(\eps^2/s)$
and $s\ge1$ proves \eqref{eq:uniform-area-ratio}.
\end{proof}

We next compare the intrinsic distance with the chord distance.
The image of a straight segment may pass through many later
supports. We control their contribution by averaging over paths
with two segments and a common intermediate vertex.

\begin{proposition}\label{prop:intrinsic-distance-comparison}
For every $m\ge0$ and all $p,q\in\Gamma_m$,
\begin{equation}\label{eq:intrinsic-distance-comparison}
 |p-q|\le d_{\Gamma_m}(p,q)\le(1+C_n\eps^2)|p-q|.
\end{equation}
\end{proposition}

\begin{proof}
The lower bound follows from the definition of length. For the
upper bound assume $m\ge1$ and $p\ne q$, since the other cases are
immediate. Write $p=F_m(x)$, $q=F_m(y)$ and $r=|x-y|$.
With $j,s$ chosen at $(x,r)$ as in
Lemma~\ref{lem:parameter-affine-comparison},
\eqref{eq:area-radius-comparison} gives
\begin{equation}\label{eq:intrinsic-endpoint-chord}
 |p-q|\ge(s-C_n\eps^2)r,\qquad s\ge1.
\end{equation}
To estimate the speed along a path, count only the supports
starting at layer $j+2$. Put
\[
 g(w)=\sum_{a=j+2}^m\mathbf 1_{V_a}(w),
\]
with an empty sum interpreted as zero. On $\overline B(x,r)$ the
preceding proof gives $w_{j-1}\le s^2+2\eps^2$. The layers $j$
and $j+1$, when present, add at most $2\eps^2$ in total to this
weight. By \eqref{eq:layer-global-metric},
\begin{equation}\label{eq:intrinsic-good-bad-derivative}
 \|DF_m(w)\|\le\sqrt{s^2+\eps^2(5+g(w))}
 \le s+C_n\eps^2(1+g(w))
 \qquad(w\in\overline B(x,r)).
\end{equation}

If $j+2\le m$, the slab estimate in the proof of
Proposition~\ref{prop:uniform-area-ratio} gives
$\rho_{j+1}\le\eps^2\rho_j\le\eps^2r$. For $a\ge j+2$ we have
$\rho_{a-1}\le\rho_{j+1}$. Minkowski's inequality and
\eqref{eq:layer-support-choice} therefore yield
\[
 \begin{aligned}
 \|g\|_{L^{n+1}(\R^n)}
 &\le\sum_{a=j+2}^m\LL^n(V_a)^{1/(n+1)}\\
 &\le\eps^{2/(n+1)}\rho_{j+1}^{n/(n+1)}
            \sum_{a=j+2}^m 2^{-a/(n+1)}
 \le C_n\eps^2r^{n/(n+1)}.
 \end{aligned}
\]
The last bound also holds when $g=0$. In particular,
$\|g\|_{L^{n+1}(\R^n)}\le C_n(\eps r)^{n/(n+1)}$ for $\eps\le1$.

Take $\eps_n\le1/4$ and choose $z$ uniformly in
$B((x+y)/2,\eps r)$. Both segments $[x,z]$ and $[z,y]$ lie in
$\overline B(x,r)$. Their projections onto the direction of $y-x$
have lengths at least $r/4$ and sum to $r$. The transverse
components have lengths at most $\eps r$. Applying
$\sqrt{u^2+v^2}\le u+v^2/(2u)$ to each segment gives
\begin{equation}\label{eq:intrinsic-broken-line-euclidean-length}
 |x-z|+|z-y|\le(1+4\eps^2)r.
\end{equation}

For $0<t\le1$, the point $x+t(z-x)$ is uniformly distributed in
$B(x+t(y-x)/2,t\eps r)$. By Tonelli's theorem and H\"older's
inequality,
\[
 \begin{aligned}
 \mathbb E_z\int_{[x,z]}g\,ds
 &\le r\int_0^1\fint_{B(x+t(y-x)/2,t\eps r)}g(w)\,dw\,dt\\
 &\le C_nr\|g\|_{L^{n+1}(\R^n)}
        (\eps r)^{-n/(n+1)}\int_0^1t^{-n/(n+1)}\,dt
 \le C_nr .
 \end{aligned}
\]
The same estimate holds for $[y,z]$. Averaging the sum gives a
single $z$ such that
\begin{equation}\label{eq:intrinsic-two-segment-exception}
 \int_{[x,z]}g\,ds+\int_{[z,y]}g\,ds\le C_nr.
\end{equation}
Applying $F_m$ to this path and using
\eqref{eq:intrinsic-good-bad-derivative}--%
\eqref{eq:intrinsic-two-segment-exception}, we obtain
\[
 d_{\Gamma_m}(p,q)
 \le(s+C_n\eps^2)(1+4\eps^2)r+C_n\eps^2r
 \le (1+C_n\eps^2)sr.
\]
Since $s\ge1$, division by the lower bound in
\eqref{eq:intrinsic-endpoint-chord} proves
\eqref{eq:intrinsic-distance-comparison} for sufficiently small $\eps_n$.
\end{proof}

For a bi-Lipschitz homeomorphism $f:\Gamma_m\to\R^n$, replacing
the chord distance by the intrinsic distance leaves the Lipschitz
constant of $f^{-1}$ unchanged. This gives the following comparison.

\begin{corollary}\label{cor:intrinsic-parametrization-obstruction}
Let
$\Lambda_\eps=1+C_n\eps^2$,
where $C_n$ is the constant in Proposition~\ref{prop:intrinsic-distance-comparison}.
Then
\begin{equation}\label{eq:intrinsic-optimal-constant-comparison}
 \Lambda_\eps^{-1/2}D(\Gamma_m)
 \le D_{\mathrm{in}}(\Gamma_m)
 \le D(\Gamma_m).
\end{equation}
In particular, the family in Theorem~\ref{thm:main-obstruction}\textup{(i)} satisfies
\begin{equation}\label{eq:intrinsic-optimal-constant-growth}
 c_n(1+m\eps^2)^{1/4}
 \le D_{\mathrm{in}}(\Gamma_{\eps,m})
 \le C_n(1+m\eps^2)^{1/4}.
\end{equation}
\end{corollary}

\begin{proof}
Write $\Lip_{\mathrm{in}}$ for the Lipschitz constant when
$\Gamma_m$ carries the intrinsic distance. By
\eqref{eq:intrinsic-distance-comparison}, both metrics give the
same class of bi-Lipschitz homeomorphisms $f:\Gamma_m\to\R^n$.
For each such $f$, we have
\[
 \Lambda_\eps^{-1}\Lip(f)\le\Lip_{\mathrm{in}}(f)\le\Lip(f).
\]
For $u,v\in\R^n$, the curve $\alpha(t)=f^{-1}(u+t(v-u))$,
$0\le t\le1$, joins the two preimages. Its Euclidean length
satisfies
\[
 |f^{-1}(u)-f^{-1}(v)|
 \le d_{\Gamma_m}(f^{-1}(u),f^{-1}(v))
 \le\len(\alpha)\le\Lip(f^{-1})|u-v|.
\]
Taking the supremum over $u\ne v$ after division by $|u-v|$ gives
\[
 \Lip_{\mathrm{in}}(f^{-1})=\Lip(f^{-1}).
\]
Consequently,
\[
 \Lambda_\eps^{-1}\Lip(f)\Lip(f^{-1})
 \le\Lip_{\mathrm{in}}(f)\Lip_{\mathrm{in}}(f^{-1})
 \le\Lip(f)\Lip(f^{-1}).
\]
Taking infima over $f$ and applying
\eqref{eq:balanced-distortion} to both metrics gives
\eqref{eq:intrinsic-optimal-constant-comparison} after taking
square roots. Since $\Lambda_\eps$ is bounded in terms of $n$
alone, \eqref{eq:intrinsic-optimal-constant-growth} follows from
\eqref{eq:main-sharp-growth}.
\end{proof}

\Needspace{8\baselineskip}
\subsection{The threshold for the corrugated family}\label{subsec:joint}

We now return to the family $\Gamma_{\eps,m}$ in
Theorem~\ref{thm:main-obstruction}\textup{(i)}. Equations
\eqref{eq:main-sharp-growth}, \eqref{eq:exact} and
\eqref{eq:comparison} give
\[
 K_n(\Gamma_{\eps,m})\asymp_n(1+m\eps^2)^{1/2},\qquad
 1-\beta_n(\Gamma_{\eps,m})
 =\frac{2}{1+D(\Gamma_{\eps,m})^2}
 \asymp_n(1+m\eps^2)^{-1/2}.
\]
In particular, for every nonempty
$I\subset(0,\eps_n]\times\{1,2,\ldots\}$,
\begin{equation}\label{eq:threshold}
 \sup_{(\eps,m)\in I}D(\Gamma_{\eps,m})<\infty
 \quad\Longleftrightarrow\quad
 \sup_{(\eps,m)\in I}m\eps^2<\infty .
\end{equation}
By \eqref{eq:intrinsic-optimal-constant-comparison}, the same
equivalence holds with $D_{\mathrm{in}}$ in place of $D$.

\begin{proof}[Proof of Theorem~\ref{th:separation}]
Fix $N\ge2$ and $0<\delta<1$. Denote the constants in
\eqref{eq:main-small-chordarc}, \eqref{eq:uniform-area-ratio},
\eqref{eq:intrinsic-distance-comparison} and
Theorem~\ref{th:size} by $C_0,C_1,C_2,C_3$, respectively.
Choose $0<\eps\le\eps_n$ so small that
\[
 \begin{aligned}
 C_0\eps&\le\min\{\gamma_n,\delta\},&
 C_1\eps^2&\le\delta,\\
 C_2\eps^2&\le\delta/2,&
 C_3C_0^2\eps^2\log N&\le\delta/2.
 \end{aligned}
\]
This choice is independent of $m$. For $\Gamma=\Gamma_{\eps,m}$,
the first three bounds imply $\gamma(\Gamma)\le\delta$ and
\eqref{eq:near-geometry}. If $E\subset\Gamma$ has $2\le|E|\le N$,
then $C_3\gamma(\Gamma)^2\log |E|\le\delta/2$. Since
$d_\Gamma(x,y)\le(1+\delta/2)|x-y|$, the map furnished by
Theorem~\ref{th:size} satisfies
\[
 \frac{1-\delta/2}{1+\delta/2}\,d_\Gamma(x,y)
 \le (1-\delta/2)|x-y|
 \le |g(x)-g(y)|\le(1+\delta/2)|x-y|.
\]
Since $(1-\delta/2)/(1+\delta/2)\ge1-\delta$, this proves
\eqref{eq:two-distances}. With $\eps$ fixed,
\eqref{eq:main-sharp-growth} and
\eqref{eq:intrinsic-optimal-constant-growth} give the asserted
growth of both global constants as $m\to\infty$.
\end{proof}

The number of points may also grow as $\eps\downarrow0$.
The choice $m=\lceil\eps^{-4}\rceil$ gives explicit rates for
the global constants and the relative distance errors.

\begin{namedcor}\label{cor:joint}
For $0<\eps\le\eps_n$, put $m(\eps)=\lceil\eps^{-4}\rceil$ and
let
\[
 \Gamma_\eps=\Gamma_{\eps,m(\eps)},\qquad
 \sigma_\eps=\HH^n|_{\Gamma_\eps}.
\]
As $\eps\downarrow0$, the optimal constants for the chord and intrinsic distances satisfy
\begin{equation}\label{eq:joint-global}
 D(\Gamma_\eps)\asymp_n D_{\mathrm{in}}(\Gamma_\eps)
 \asymp_n\eps^{-1/2}\longrightarrow\infty .
\end{equation}
On the same family, $\gamma(\Gamma_\eps)\to0$ and
\begin{equation}\label{eq:joint-geometry}
 \begin{aligned}
 \sup_{\substack{p\in\Gamma_\eps\\R>0}}
 \left|\frac{\sigma_\eps(B_{\Gamma_\eps}(p,R))}{\omega_nR^n}-1\right|
 &\longrightarrow0,\qquad
 \sup_{\substack{p,q\in\Gamma_\eps\\p\ne q}}
 \left(\frac{d_{\Gamma_\eps}(p,q)}{|p-q|}-1\right)&\longrightarrow0.
 \end{aligned}
\end{equation}
For every integer-valued function $N(\eps)\ge2$ with $\eps^2\log N(\eps)\to0$, we have
\begin{equation}\label{eq:joint-finite}
 \sup_{\substack{E\subset\Gamma_\eps\\2\le |E|\le N(\eps)}}
 \beta_n(E)\longrightarrow0,\qquad
 1-\beta_n(\Gamma_\eps)\asymp_n\eps.
\end{equation}
\end{namedcor}

\begin{proof}
Since $\eps^{-2}\le m(\eps)\eps^2<\eps^{-2}+\eps^2$,
\eqref{eq:main-sharp-growth} and
\eqref{eq:intrinsic-optimal-constant-growth} give
\eqref{eq:joint-global}. By \eqref{eq:main-small-chordarc},
$\gamma(\Gamma_\eps)\le C_0\eps$ for a dimensional constant $C_0$.
The bound $C_n\eps^2$ for both suprema in
\eqref{eq:joint-geometry} follows from
Propositions~\ref{prop:uniform-area-ratio}
and~\ref{prop:intrinsic-distance-comparison}.

For $\eps$ small enough that $C_0\eps\le\gamma_n$, the estimate
\eqref{eq:size} in the proof of Theorem~\ref{th:size} gives
\[
 \sup_{\substack{E\subset\Gamma_\eps\\2\le|E|\le N(\eps)}}\beta_n(E)
 \le C_n C_0^2\eps^2\log N(\eps)\longrightarrow0 .
\]
For the supremum over all finite subsets,
\eqref{eq:exact} and \eqref{eq:joint-global} yield
\[
 1-\beta_n(\Gamma_\eps)=\frac{2}{1+D(\Gamma_\eps)^2}
 \asymp_n\eps.\qedhere
\]
\end{proof}

Fix $H>1$ and let $C_0$ be the constant in
\eqref{eq:main-small-chordarc}.
For all sufficiently small $\eps$, we have $D(\Gamma_\eps)>H$ by
\eqref{eq:joint-global} and
$\gamma(\Gamma_\eps)\le C_0\eps\le\gamma_n$.
By Lemma~\ref{lem:compact}, some finite subset of $\Gamma_\eps$
admits no $H$-bi-Lipschitz embedding into $\R^n$.
For every such subset $E$, \eqref{eq:detect} and
\eqref{eq:size} give
\[
 \frac{H^2-1}{H^2+1}
 <\beta_n(E)
 \le C_n C_0^2\eps^2\log |E|.
\]
Thus $|E|>\exp\!\bigl(c_{n,H}/(C_0^2\eps^2)\bigr)$,
with $c_{n,H}$ as in the introduction.

\Needspace{8\baselineskip}
\subsection{Uniform bi-Lipschitz bounds do not control normal square integrals}\label{subsec:cone}

For the family in \eqref{eq:threshold}, the quantity $m\eps^2$
determines whether the optimal parametrization constants remain
bounded. We now construct a different family in which the normal
oscillates by order $\eps$ on $m-2$ dyadic scales at the origin,
even though the optimal constants approach one as $\eps\downarrow0$.
For $p=1,2$, put
\begin{equation}\label{eq:energy}
 \mathcal S_p(\Gamma)=\sup_{z\in\Gamma}\int_0^\infty
 \left(\fint_{B_\Gamma(z,r)}|\nu-\av_{z,r}|^p\dd\sigma\right)^{2/p}
 \frac{dr}{r}.
\end{equation}

\begin{proposition}\label{pr:cone}
For each integer $m\ge4$ and each $0<\eps\le\eps_n$ there is a
smooth graph $\Sigma_{\eps,m}$ through the origin, equal to $\Pi$
outside $B(0,3)$, such that
\begin{equation}\label{eq:cone}
 \begin{aligned}
 \gamma(\Sigma_{\eps,m})&\le C_n\eps,\qquad
 D(\Sigma_{\eps,m})\le(1+C_n\eps^2)^{1/4},\\
 c_n m\eps^2 &\le \mathcal S_1(\Sigma_{\eps,m})\le
 \mathcal S_2(\Sigma_{\eps,m})\le C_n m\eps^2 .
 \end{aligned}
\end{equation}
The lower bound holds already for the integral centered at the
origin and restricted to $0<r<1$.
\end{proposition}
\begin{proof}
Fix smooth cutoffs $\chi,\eta:[0,\infty)\to[0,1]$ with
$\chi=0$ on $[0,1/2]$, $\chi=1$ on $[1,\infty)$, $\eta=1$ on
$[0,1]$ and $\eta=0$ on $[2,\infty)$. Let
$\Sigma=\Sigma_{\eps,m}$ be the graph of
\[
 h(x)=\eps |x|\,\chi(2^m|x|)\,\eta(|x|).
\]
The function $h$ vanishes on $|x|\le2^{-m-1}$ and on $|x|\ge2$.
In particular it is smooth at the origin, and the graph agrees
with $\Pi$ outside $B(0,3)$ for $\eps\le1/2$.
On the inner transition region $2^{-m-1}\le |x|\le2^{-m}$,
the first two derivatives of $\chi(2^m|x|)$ have size at most
$C2^m$ and $C2^{2m}$, respectively. Differentiating $h$ there
and on the remaining regions gives
\[
 \|\nabla h\|_\infty\le C\eps,\qquad
 \|\nabla^2 h\|_\infty\le C2^m\eps .
\]
The graph map $x\mapsto(x,h(x))$ is $(1+C\eps^2)^{1/2}$-Lipschitz,
and its inverse is $1$-Lipschitz. The bound on $D(\Sigma)$ follows
from \eqref{eq:balanced-distortion}. The slope bound also gives
$|\nu-e_{n+1}|\le C\eps$ for the upward unit normal and
$|z_{n+1}-w_{n+1}|\le C\eps|z-w|$ for $z,w\in\Sigma$.
By \eqref{eq:normal-oscillation} and \eqref{eq:chord-flatness},
$\gamma(\Sigma)\le C_n\eps$.

\begin{figure}[!htb]
\centering
\begin{tikzpicture}[font=\small,scale=.91, line cap=round,line join=round]
 \draw[GuideInk!75,line width=.45pt] (-5.65,0)--(5.65,0);
 \draw[GuideInk!65,line width=.45pt,densely dashed] (0,0)--(0,1.82);
 \foreach \s in {-1,1}{
   \begin{scope}[xscale=\s]
   \fill[PathInk!9] (1.25,0)--(1.25,.4)--(2.5,.8)--(2.5,0)--cycle;
   \draw[GuideInk!70,densely dashed] (1.25,0)--(1.25,.4) (2.5,0)--(2.5,.8);
   \draw[PathInk,line width=.9pt] (0,0)--(.29,0) .. controls (.51,0) and (.51,.1632) .. (.78,.2496)--(5.32,1.7024);
   \draw[PathInk,line width=2.05pt] (1.25,.4)--(2.5,.8);
   \draw[BallInk,line width=.93pt,-{Stealth[length=5pt,width=4pt]}] (1.875,.6)--(1.555,1.6);
   \draw[GuideInk,line width=.55pt] (5,.07)--(5,-.07);
   \end{scope}}
 \fill[PathInk] (0,0) circle(1.45pt);
 \node[below] at (0,0) {$0$};
 \node[below] at (1.25,0) {$r/4$};
 \node[below] at (2.5,0) {$r/2$};
 \node[below] at (5,0) {$r$};
 \node[below] at (-5,0) {$-r$};
 \node[BallInk,left] at (-1.555,1.68) {$\nu_-$};
 \node[BallInk,right] at (1.555,1.68) {$\nu_+$};
 \node[PathInk,above,rotate=17.74] at (4.13,1.32) {$h=\eps |x|$};
\end{tikzpicture}
\caption{An axial section of $\Sigma_{\eps,m}$ at an intermediate
scale. The highlighted portions lie over $r/4\le |x|\le r/2$.
At opposite points the horizontal components of the normals cancel
in the average, while their absolute values contribute to the
mean oscillation.}\label{fig:cone}
\end{figure}
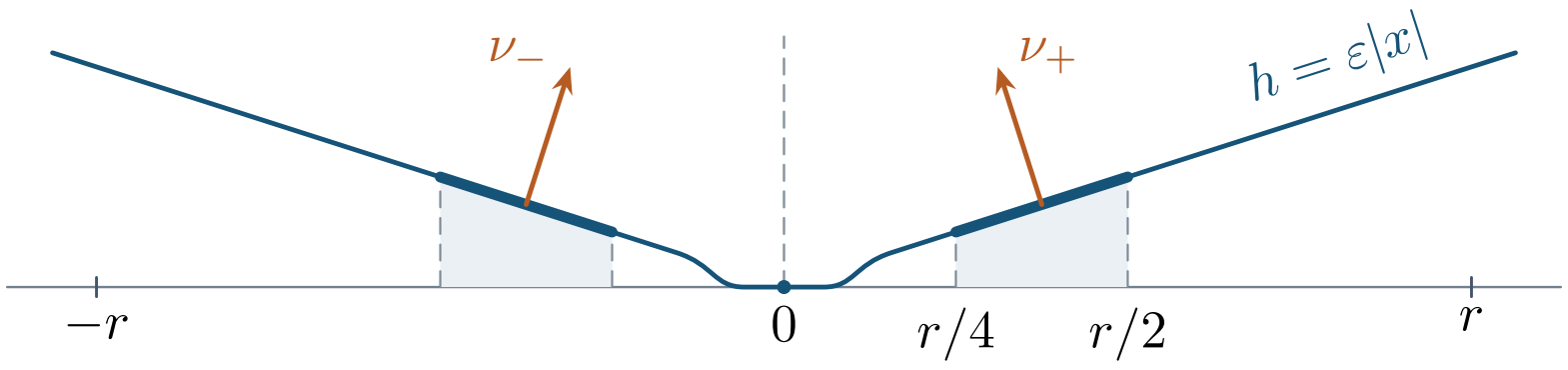

\step{Lower bound at the origin.}Write $\sigma=\HH^n|_\Sigma$.
The slope bound and the area formula give
$\sigma(B_\Sigma(z,r))\asymp_n r^n$ uniformly in $z,r$.
For $4\cdot2^{-m}\le r\le1$, rotational symmetry makes
$\bar\nu_{0,r}$ vertical. On $r/4\le|x|\le r/2$ both cutoffs
equal one and $h(x)=\eps|x|$ (Figure~\ref{fig:cone}). Since
\[
 |(x,h(x))|=\sqrt{1+\eps^2}\,|x|<r,
\]
this part of the graph lies in $B_\Sigma(0,r)$. Its area is at
least $\omega_n(2^{-n}-4^{-n})r^n$, a fixed fraction of the ball
area. On it,
\[
 \nu(x,h(x))=\frac{(-\eps x/|x|,1)}{\sqrt{1+\eps^2}},
 \qquad
 |\nu(x,h(x))-\bar\nu_{0,r}|
 \ge\frac{\eps}{\sqrt{1+\eps^2}}.
\]
Consequently,
\begin{equation}\label{eq:annular-integral}
 \begin{aligned}
 \mathcal S_1(\Sigma_{\eps,m})
 &\ge\int_0^1
 \left(\fint_{B_{\Sigma_{\eps,m}}(0,r)}
     |\nu-\bar\nu_{0,r}|\,d\sigma\right)^2\frac{dr}{r}\ge c_n\eps^2\int_{4\cdot2^{-m}}^1\frac{dr}{r}
 =c_n\eps^2(m-2)\log 2 .
 \end{aligned}
\end{equation}
Since $m-2\ge m/2$, this gives the required lower bound.

\step{Upper bound at every center.}On a ball of radius $r<2^{-m}$,
the Hessian bound gives an oscillation of at most $C2^m\eps r$
for the normal. For $2^{-m}\le r\le1$ we use the slope bound.
For $r>1$ the average normal minimizes the mean squared distance
to a constant vector. Comparing it with $e_{n+1}$ and using
$\nu=e_{n+1}$ over $|x|\ge2$, we obtain
\[
 \int_{B_\Sigma(z,r)}|\nu-\bar\nu_{z,r}|^2\,d\sigma
 \le\int_{B_\Sigma(z,r)}|\nu-e_{n+1}|^2\,d\sigma\le C_n\eps^2.
\]
Dividing by the ball area and combining the three estimates gives,
uniformly for $z\in\Sigma$,
\[
 \fint_{B_\Sigma(z,r)}|\nu-\bar\nu_{z,r}|^2\,d\sigma
 \le C_n\eps^2
 \begin{cases}
  2^{2m}r^2,&0<r<2^{-m},\\
  1,&2^{-m}\le r\le1,\\
  r^{-n},&r>1.
 \end{cases}
\]
Integrating with respect to $dr/r$ gives
\[
 \mathcal S_2(\Sigma)
 \le C_n\eps^2\left(\frac12+m\log 2+\frac1n\right)
 \le C_nm\eps^2.
\]
Finally, $\mathcal S_1(\Sigma)\le\mathcal S_2(\Sigma)$ by
Cauchy--Schwarz on each surface ball.
\end{proof}
\begin{proof}[Proof of Theorem~\ref{th:normal-integral}]
Choose $0<\eps\le\eps_n$ so that the bounds in \eqref{eq:cone}
give $C_n\eps\le\delta$ and $(1+C_n\eps^2)^{1/4}\le1+\delta$.
Then choose an integer
\[
 m>\max\left\{3,\ 2+\frac{M}{c_n\eps^2\log 2}\right\},
\]
where $c_n$ is the constant in \eqref{eq:annular-integral}.
For $\Sigma=\Sigma_{\eps,m}$ the integral in
\eqref{eq:center-integral} exceeds $M$ by
\eqref{eq:annular-integral} and is finite by \eqref{eq:cone}.
The remaining assertions follow from Proposition~\ref{pr:cone}.
\end{proof}

In particular, choosing $m=\lceil\eps^{-4}\rceil$ in \eqref{eq:cone} gives
\[
 \mathcal S_p(\Sigma_{\eps,m})\asymp_n\eps^{-2}\longrightarrow\infty
 \quad(p=1,2),\qquad D(\Sigma_{\eps,m})\longrightarrow1 .
\]
By \eqref{eq:annular-integral}, the growth of order $\eps^{-2}$
already occurs at the origin for radii less than one.

\section*{Acknowledgements}

This work was supported by the National Natural Science
Foundation of China (Grant No. 12471198).

\Needspace{8\baselineskip}

\end{document}